\documentclass[11pt]{amsart}
\usepackage[T1]{fontenc}
\usepackage{lmodern,amsmath,amssymb,amsthm,mathtools}
\usepackage[a4paper,margin=28mm]{geometry}
\usepackage{xcolor,enumitem,array,longtable,booktabs}
\usepackage{tikz-cd}
\definecolor{refblue}{HTML}{002FA7}
\definecolor{eqbrown}{HTML}{6B542E}
\definecolor{citered}{HTML}{800020}
\definecolor{urlblue}{HTML}{304C68}
\usepackage[colorlinks=true,linkcolor=refblue,citecolor=citered,
  urlcolor=urlblue,pdfborder={0 0 0},linktoc=page]{hyperref}
\makeatletter
\renewcommand{\tagform@}[1]{\maketag@@@{\color{eqbrown}\hypersetup{linkcolor=eqbrown}%
  (\ignorespaces#1\unskip\@@italiccorr)}}
\makeatother
\newcommand{\C}{\mathbb C}
\newcommand{\Q}{\mathbb Q}
\newcommand{\R}{\mathbb R}
\newcommand{\Z}{\mathbb Z}
\newcommand{\PP}{\mathbb P}
\newcommand{\cO}{\mathcal O}

\newcommand{\bM}{\mathbf M}
\newcommand{\vol}{\operatorname{vol}}
\newcommand{\Supp}{\operatorname{Supp}}
\newcommand{\ord}{\operatorname{ord}}
\newcommand{\coeff}{\operatorname{coeff}}

\newcommand{\Sym}{\operatorname{Sym}}

\newcommand{\lcm}{\operatorname{lcm}}

\newcommand{\N}{\mathbb N}

\newcommand{\Div}{\operatorname{div}}

\newcommand{\tors}{\mathrm{tors}}

\newcommand{\dimthm}[2]{\ref{#1}\ensuremath{{}_{#2}}}
\newtheorem{theorem}{Theorem}[section]
\newtheorem{proposition}[theorem]{Proposition}
\newtheorem{lemma}[theorem]{Lemma}
\newtheorem{corollary}[theorem]{Corollary}
\theoremstyle{definition}

\newtheorem{remark}[theorem]{Remark}
\title{Uniform indices and effective Iitaka fibrations}
\author{Zhengyu Hu}
\address[Zhengyu Hu]{Mathematical Sciences Research Center, Chongqing University of Technology,
Chongqing 400054, China}
\email{zhengyuhu16@gmail.com}
\author{Kefeng Liu}
\address[Kefeng Liu]{Mathematical Sciences Research Center, Chongqing University of Technology,
Chongqing 400054, China}
\email{kefengliu@cqut.edu.cn}
\author{Yang Shen}
\address[Yang Shen]{Mathematical Sciences Research Center, Chongqing University of Technology,
Chongqing 400054, China}
\email{syliuguang2007@163.com}
\date{15 December 2026}
\hypersetup{
  pdftitle={Uniform indices and effective Iitaka fibrations},
  pdfauthor={Zhengyu Hu, Kefeng Liu and Yang Shen},
  pdfsubject={MSC 2020: 14E30, 14C30, 14D06},
  pdfkeywords={Effective Iitaka fibrations, Hodge structures, canonical bundle formula,
    log canonical pairs, effective nonvanishing},
  bookmarksdepth=1,bookmarksnumbered=true,bookmarksopen=true,bookmarksopenlevel=2
}
\begin{document}
\begin{abstract}
For a complex projective canonical variety $Y$ with $K_Y\sim0$,
we bound in terms of $\dim Y$ the rank of the rational Hodge
substructure generated by the top form on a smooth projective resolution.
The induction does not use uniform Iitaka degrees in lower dimensions.

Let $f:(X,B)\to Z$ be a contraction whose geometric generic pair
is effective log canonical (lc). Fix a degree-$m$ presentation
$K_X+B+m^{-1}\Div\psi=f^*D_Z$ with moduli b-divisor $\bM_f$.
We prove that $p\bM_f$ is b-Cartier for some $p>0$ depending only
on $m$ and the dimension of a minimal source. If $X$ and $Z$ are
projective, then $p\bM_f\sim0$ whenever $\bM_f$ is numerically
trivial or a minimal source is a point.

For projective lc pairs with pseudo-effective log canonical divisor
and coefficients in a fixed rational set satisfying the descending
chain condition (DCC), we prove effective nonvanishing, uniform Iitaka
degrees and the DCC for Iitaka volumes in fixed dimension. Over $\C$
it suffices to bound the dimension of a stratum dominating the Iitaka
base on a good divisorial log terminal minimal model.

In fixed dimension, with boundary and polarization coefficients in
a fixed rational DCC set, we bound the indices of projective
semi-log-canonical (slc) log Calabi--Yau pairs and prove Birkar's
boundedness conjecture for slc stable minimal models with fixed volume
polynomial.
\end{abstract}
\maketitle
\tableofcontents
\section{Introduction}
The effective Iitaka fibration conjecture asks for a uniform
pluricanonical degree in each dimension for smooth projective varieties
of nonnegative Kodaira dimension \cite[Conjecture~1.1]{BZ}.
OpenAI proved the conjecture \cite[Theorem~1.1]{OAIitaka} and bounded
the index of normal log canonical (lc) pairs with $K_X+B\sim_\Q0$ in
fixed dimension for a fixed rational DCC set of coefficients
\cite[Theorem~1.2]{OAIitaka}.
We first bound the Hodge rank without assuming the effective Iitaka
fibration theorem in lower dimensions. We then deduce the uniform
Iitaka degree by the canonical bundle formula. We use the good minimal
model theorem (GMM) for lc pairs over $\C$, proved by OpenAI
\cite[Theorem~11.1]{OAIAb} and Hu, Ji and Liu \cite[Theorem~1.1]{HJLGMM}.
\newpage

Let $Y$ be a complex projective canonical variety of
dimension $n$ with $K_Y\sim0$, and let $\widetilde Y\to Y$ be a smooth
projective resolution. We write $T(Y)$ for the smallest rational Hodge
substructure of $H^n(\widetilde Y,\Q)$ whose complexification contains
$H^{n,0}(\widetilde Y)$, and set $r_{\mathrm H}(Y)=\dim_\Q T(Y)$
(Subsection~\ref{subsec:hodge-index}).

\begin{theorem}[Hodge ranks and pluricanonical Iitaka fibrations]\label{intro:rank-iitaka}\label{thm:ind-normal}\label{thm:intro-iitaka}
For each $n>0$ there are positive integers $B_n$ and $m_n$ satisfying
the following conclusions.
\begin{enumerate}[label=\textup{(\roman*)}]
\item If $Y$ is a complex projective canonical variety of dimension $n$
with $K_Y\sim0$, then $r_{\mathrm H}(Y)\le B_n$.
\item If $X$ is a smooth projective variety of dimension $n$ with
pseudo-effective $K_X$, then $|mK_X|$ defines the Iitaka fibration
for every positive multiple $m$ of $m_n$.
\end{enumerate}
\end{theorem}

To relate the two bounds, let $F$ be a very general smooth Iitaka fibre of $X$.
The canonical index $r$ of a good minimal model of $F$ divides every
degree defining the fibration. On the index-one cover $Y$ of that
model, a generator of the Galois group acts on the top form by a primitive $r$th root
of unity, so $\varphi(r)\le r_{\mathrm H}(Y)$.
For $0<\kappa(X)<\dim X$, residues on minimal strata of special
fibres bound the moduli denominator through the inertia
characters. The discriminant coefficients then belong to a fixed DCC
set. Effective birationality on the base and pullback of section
ratios give a uniform Iitaka degree.

Fujino and Mori use the middle Betti number of a cyclic cover of the
general fibre to control the moduli denominator
\cite[Theorem~3.1 and Corollary~6.2]{FM}. Birkar and Zhang bound the Iitaka
degree in terms of the dimension, that Betti number and the least degree
with a nonzero pluricanonical section on the fibre \cite[Theorem~1.2]{BZ}.
OpenAI bounded the canonical index using estimates on diagonal
products and chains of covering curves \cite[Sections~7--9]{OAIitaka}.
OpenAI subsequently used the uniform Iitaka degree to bound the Hodge
rank of the terminal varieties in Theorem~\ref{thm:ind-rank}\textup{(i)}
\cite[Section~2.2 and Theorem~5.1]{OAIndex}.

\subsection*{Applications}
Let $f:(X,B)\to Z$ be the Iitaka contraction on a good divisorial
log terminal (dlt) minimal model over $\C$, and let $(F,B_F)$ be
the geometric generic pair.
A minimal source $S$ is the adjoint pair on a smallest lc centre of
a crepant dlt model of $(F,B_F)$, or the pair itself in the Kawamata
log terminal (klt) case.

A stratum of dimension at most $s$ dominating $Z$ cuts out strata of
dimension at most $s-\dim Z$ on $F$. Thus $\dim Z+\dim S\le s$
even when the total dimension is unbounded.
For coefficients in a fixed rational DCC set, we can choose one
degree $m$ depending only on $\dim S$ and the set such that
$m(K_F+B_F)\sim0$ and $m\bM_f$ is b-Cartier for any degree-$m$
presentation (Corollary~\ref{cor:standard-source-bounds} and the
proof of Corollary~\ref{cor:liv-bounded-source}).
For an arbitrary presentation the bound also depends on its degree
(Theorem~\ref{intro:moduli-part}). For the Iitaka volume
$\operatorname{Ivol}(D)$ see \eqref{eq:log-iitaka-volume}.

\begin{corollary}[Log Iitaka fibrations and volumes, Corollaries~\ref{cor:liv-lc} and~\ref{cor:liv-bounded-source}]\label{intro:lc-iitaka}
Let $\Phi\subset[0,1]$ be a rational DCC set. Consider projective lc
pairs $(X,B)$ with $\coeff B\subset\Phi$ and pseudo-effective $D=K_X+B$
in either of the following classes.
\begin{enumerate}[label=\textup{(\alph*)}]
\item $\dim X=n>0$ is fixed and the ground field is algebraically
closed of characteristic zero.
\item Over $\C$, a stratum of dimension at most a fixed integer $s\ge1$
on some good dlt minimal model dominates the Iitaka base. We count
the model itself as a stratum.
\end{enumerate}
Then there is an integer $N>0$, depending only on $n,\Phi$ in \textup{(a)}
and on $s,\Phi$ in \textup{(b)}, such that the following hold.
\begin{enumerate}[label=\textup{(\roman*)}]
\item For every positive multiple $m$ of $N$, the complete system
$|\lfloor mD\rfloor|$ is nonempty and defines the Iitaka fibration of $D$.
\item In each class the Iitaka volumes satisfy the DCC and
$\operatorname{Ivol}(D)\ge N^{-\kappa(D)}$.
\end{enumerate}
\end{corollary}

For finite coefficient sets, OpenAI bounded the Iitaka degree for
$n=4$ over $\C$ with $D$ pseudo-effective \cite[Theorem~1.2]{OAFourfold}
and for $n\ge5$ with $\kappa(D)\ge0$ \cite[Theorem~1.1]{OALogIitaka}.
Once the normal index is bounded, the weight and restriction arguments
in \cite[Theorem~4.2 and Lemma~7.3]{OALogIitaka} extend to DCC coefficients.

For a semi-log-canonical (slc) stable minimal model, the volume DCC
on the normalized components gives a uniform perturbation by the
polarization \cite[Proposition~5.3]{BirMod}. We thus prove Birkar's
conjecture \cite[Conjecture~11.14]{BirMod} without the restriction in
\cite[Theorem~1.12]{BirMod} on the polarization volume of a general
Iitaka fibre.

\begin{corollary}[Boundedness of stable minimal models, Corollary~\ref{cor:stable-model-boundedness}]\label{intro:stable-models}
Let $n>0$, let $\Phi\subset\Q_{\ge0}$ be a DCC set, and let
$\sigma\in\Q[t]$. Then the $n$-dimensional slc stable minimal models
$(X,B),A$ with $\coeff B,\coeff A\subset\Phi$ and
$\vol(K_X+B+tA)=\sigma(t)$ for $0<t\ll1$ form a bounded family
with $B$ and $A$ separately marked.
\end{corollary}

The uniform bound $B_n$ also controls deformations and, in dimension
three, the third Betti number.
\begin{corollary}[Deformations and the third Betti number, Proposition~\ref{prop:cy-deformations}]\label{intro:deformations}
Let $X$ be a smooth connected complex projective variety of dimension
$n\ge3$ with $K_X\equiv0$. Then
$$
     h^1(X,T_X)\le B_n/2-1+\binom n2 .
$$
If $\omega_X\simeq\cO_X$ and $H^2(X,\cO_X)=0$, then
$2+2h^1(X,T_X)\le B_n$. For $n=3$ we have $b_3(X)\le B_3$
without either additional hypothesis.
\end{corollary}

To control the fibre index and the moduli denominator, we study
the action on pluricanonical forms. A birational map of pairs is
B-birational if the log canonical divisors have equal pullbacks on
a common resolution.

\begin{corollary}[Pluricanonical characters and slc indices, Corollary~\ref{cor:ind-character-slc}]\label{intro:slc-index}
Let $n>0$ be an integer. Then the following hold.
\begin{enumerate}[label=\textup{(\roman*)}]
\item For each integer $m>0$ there is an integer $L_{\mathrm{lc}}(n,m)>0$
such that, for every projective lc pair $(X,B)$ of dimension $n$ with
$m(K_X+B)\sim0$, every B-birational self-map acts on
$H^0(X,m(K_X+B))$ by a root of unity of order dividing
$L_{\mathrm{lc}}(n,m)$.
\item For each rational DCC set $\Phi\subset[0,1]$ there is an integer
$a=a(n,\Phi)>0$ such that $a(K_X+B)\sim0$ for every projective slc
pair $(X,B)$ of pure dimension $n$ with $\coeff B\subset\Phi$ and
$K_X+B\sim_\Q0$.
\end{enumerate}
\end{corollary}

OpenAI proved \textup{(i)} for klt pairs
\cite[Theorem~6.1]{OAIndex}. In the non-klt case, residues in even degree
on a minimal centre of a dlt model reduce
the character bound to the lower-dimensional klt case. For finite
coefficient sets, \textup{(ii)} is due to Jiang and Liu in dimensions
at most three \cite[Corollary~1.6]{JiangLiu} and to OpenAI in higher
dimensions \cite[Theorem~1.1]{OAIndex}. Global ACC on the normalized
components reduces the DCC case to the finite case.

OpenAI bounded moduli denominators via weights over curves
\cite[Theorems~4.2 and~7.2]{OALogIitaka}. A b-divisor is b-Cartier
if it is determined by a Cartier divisor on some birational model.

\begin{theorem}[Moduli denominators and torsion, Theorems~\ref{thm:logcbf-lc-denominator} and~\ref{thm:glcbf-uniform-torsion}]\label{intro:moduli-part}
Let $f:X\to Z$ be a contraction of relative dimension $d$ and $B$ a
$\Q$-divisor on $X$ such that the geometric generic pair is effective lc.
Fix a degree-$m$ presentation $K_X+B+\tfrac1m\Div\psi=f^*D_Z$
as in \eqref{eq:logcbf-lc-presentation}, with moduli b-divisor $\bM_f$.
Let $c\ge0$ be an integer bounding the dimension of a minimal source.
Then there is an integer $p=p(c,m)>0$ with the following properties.
\begin{enumerate}[label=\textup{(\roman*)}]
\item $p\bM_f$ is b-Cartier.
\item If $X$ and $Z$ are projective, then $p\bM_f\sim0$ whenever
$\bM_f$ is numerically trivial on a smooth projective model where it
descends or a minimal source is a point.
\end{enumerate}
\end{theorem}
For an explicit $p$ see \eqref{eq:logcbf-source-multiple}. One can take
$p=\lcm(m,2)$ if $c=0$, and $p=m$ if $d=0$.

In Corollary~\ref{intro:lc-iitaka}, suppose the coefficients are standard,
$D$ is semiample, $\kappa(D)=1$ and a minimal source is a point.
Then the Iitaka degree $42$ and the volume bound $1/42$ are sharp
in each positive relative dimension (Corollary~\ref{cor:source-curve-degree-42}).

\subsection*{The induction on dimension}

Subscripts in theorem references denote the dimension. For the rank
bounds $B_s$ in Theorem~\ref{thm:ind-rank}\textup{(ii)}, we write
\begin{equation}\label{eq:canonical-moduli-denominators}
 a_s=\lcm\{e\in\Z_{>0}:\varphi(e)\le B_s\},\qquad
 Q_d=\lcm(2,a_1,\ldots,a_d),
\end{equation}
where $\varphi$ is Euler's totient function and $Q_0=2$.

\begin{theorem}[Moduli denominators and comparison bases]\label{thm:ind-cbf}
Fix $n>0$.
\begin{enumerate}[label=\textup{(\roman*)}]
\item Let $f:X\to Z$ be a contraction with $X$ klt, $\dim X=n$,
$\dim Z>0$ and
$K_X\sim_{\Q,Z}0$. Set $d=\dim X-\dim Z$. Let $\bM_f$ be the moduli
b-divisor for a presentation of degree $p_0$. Then $p\bM_f$ is
b-Cartier, where
$$
 p=\begin{cases}
 \lcm(p_0,Q_d)&\text{if }d>0,\\
 p_0&\text{if }d=0.
 \end{cases}
$$
One can take $p_0=a_d$ if $d>0$ and $p_0=1$ if $d=0$.
\item Let $h:V\to Y$ be a contraction of projective varieties with $V$ canonical,
$\dim V=n$, $K_V\sim0$ and $0<b=\dim Y<n$. Suppose that a smooth
projective resolution of $Y$ is rationally connected. Then there is
a normal projective variety $\widehat Y$ isomorphic to $Y$ in
codimension one, with a very ample Cartier divisor $H$ satisfying
$$
 1\le H^b\le N_0,\qquad |K_{\widehat Y}\cdot H^{b-1}|\le N_0 ,
$$
where $N_0$ depends only on $n$.
\end{enumerate}
\end{theorem}

\begin{theorem}[Hodge ranks and canonical indices]\label{thm:ind-rank}
Fix $n>0$.
\begin{enumerate}[label=\textup{(\roman*)}]
\item For $n\ge2$, there is a constant $R_n$ such that
$r_{\mathrm H}(T)\le R_n$ for every projective $\Q$-factorial
terminal variety $T$ of dimension $n$ satisfying the following
conditions.
\begin{itemize}
\item $K_T\sim0$ and $q(T)=h^1(T,\mathcal O_T)=0$.
\item If $T\dashrightarrow Z$ is a dominant rational map to a projective
variety with $0<\dim Z<n$, then $Z$ is rationally connected.
\end{itemize}
\item There is a constant $B_n$ such that $r_{\mathrm H}(Y)\le B_n$
for every projective canonical variety $Y$ of dimension $n$ with
$K_Y\sim0$. For this $B_n$, the integer $a_n$ in
\eqref{eq:canonical-moduli-denominators} satisfies $a_nK_X\sim0$
for every projective klt variety $X$ of dimension $n$ with
$K_X\sim_{\Q}0$.
\end{enumerate}
\end{theorem}

Starting with $B_1=2$, we deduce Theorem~\dimthm{thm:ind-cbf}{n}
from the rank bounds below dimension $n$. Part~\textup{(ii)} uses only
$B_s$ for $s\le n-2$ and bounds the bases of the contractions used to
prove Theorem~\dimthm{thm:ind-rank}{n}\textup{(i)}. Product and index-one
covers then yield Theorem~\dimthm{thm:ind-rank}{n}\textup{(ii)}.

For the rank estimate we follow \cite[Sections~3--5]{OAIndex}.
On a small crepant model we take a contraction onto a base $Y$ of maximal
dimension less than $n$. If the ranks tend to infinity, the diagonal
estimate in Proposition~\ref{prop:diagonal-rank} forces the Seshadri
constants of the ample divisors $P$ in Section~\ref{sec:global-rank}
with $1<P^n<2$ to tend to zero. In Lemma~\ref{lem:hr-low-orders}
the divisors of high multiplicity in \cite[Proposition~5.5]{HJLGMM}
single out a unique subvariety of least degree in its dimension
through a very general point. We thus obtain a rational fibration
onto $M$ whose very general fibre closure $G$ is not of general type. If $G$ had positive-dimensional image on $Y$,
powers of a pulled-back hyperplane section would yield nonzero sections
of $mP|_G$ vanishing to order at least $m$ at a very general point.
But by \eqref{eq:hr-low-orders} the maximal normalized vanishing order
on $G$ tends to zero.
Hence $\C(Y)\subseteq\C(M)$. By Lemma~\ref{lem:hr-realization},
$\dim M\le\dim Y$, so connectedness of the fibres of the contraction
implies $\C(Y)=\C(M)$. Since the $P$-degree of $G$ tends to zero,
the section count in Lemma~\ref{lem:hr-count} now contradicts $P^n>1$.

In Lemma~\ref{lem:hr-calibration} we use integral approximation and
Birkar's volume bound \cite[Corollary~1.4]{BirkarPolarised23}
in place of the MMP with fixed support in \cite[Lemma~5.7]{OAIndex}.

\paragraph*{\textbf{AI disclosure.}}
An earlier draft of this paper was completed on 14 November 2026.
The authors guided the choice of models, index covers and proofs,
and reviewed and revised parts of the arguments.
AI tools helped develop arguments, draft proofs, write and revise
most of the manuscript, and check calculations and references.

\section{Preliminaries}\label{sec:preliminaries}
We work over an uncountable algebraically closed field $k$ of
characteristic zero, and over $\C$ for Hodge theory. Varieties are
integral and quasi-projective. By a component of a scheme or a closed subset we mean
an irreducible component. A contraction $f:X\to Z$ is a projective surjective
morphism of normal varieties with $f_*\cO_X=\cO_Z$. A rational
fibration is a dominant rational map with geometrically integral generic fibre.
For singularities of pairs we follow Koll\'ar and Mori
\cite[Chapter~2]{KollarMori}. A pair $(X,B)$ consists of a normal
variety and an effective $\R$-divisor $B$ with $K_X+B$ $\R$-Cartier.
For a generalized pair (g-pair) $(X,B,\bM)$ we add a nef
b-divisor determined on a birational model and require
$K_X+B+M_X$ to be $\R$-Cartier. On a model $p:Y\to X$ we write
$$
 K_Y+B_Y+M_Y=p^*(K_X+B+M_X),\qquad
 a(E,X,B,\bM)=1-\coeff_E B_Y
$$
for a prime $E$ on $Y$. The pair is lc (resp. klt) if all log
discrepancies are nonnegative (resp. positive). We omit $\bM$
when it is zero. We write $\N=\Z_{>0}$.

For an $\R$-divisor $D$ on a normal projective variety $X$ of dimension $n$ and
an integer $m>0$, we regard
$V_m(D)=H^0(X,\cO_X(\lfloor mD\rfloor))$ as a subspace of $k(X)$. Thus
$$
 \begin{aligned}
 V_m(D)&=\{u\in k(X)^*:\Div u+mD\ge0\}\cup\{0\},\\
 \vol(D)&=\limsup_{m\to\infty}n!\,\dim V_m(D)/m^n .
 \end{aligned}
$$
For an ample $\Q$-divisor $P$, its Seshadri constant $\epsilon(P)$
at a very general smooth point $x$ is the infimum of
$P\cdot C/\operatorname{mult}_x C$ over integral curves $C$ through $x$.

For the passage from $\C$ to $k$, we descend the data
to the algebraic closure of a finitely generated field over $\Q$.
The Cartier property descends under faithfully flat base change, while
section spaces and fields of section ratios commute with algebraically
closed field extensions.
Pseudo-effectivity of a $\Q$-Cartier divisor also persists in both
directions, since bigness after adding any positive rational multiple
of an ample divisor is determined by section dimensions. We apply
GMM over $\C$ and then pass the bounds to $k$.

\subsection{Effective birationality and global ACC}
We use effective birationality on Iitaka bases to bound pluricanonical
degrees, and global ACC to reduce DCC coefficient sets to finite sets
in the index arguments.

\begin{theorem}[Effective birationality]\label{thm:pre-effective-birationality}
Let $d,p>0$ be integers and let $\Phi\subset[0,1]$ be a DCC set.
There is a positive integer $m=m(d,p,\Phi)$ with the following property.
Let $(Z,B_Z,\bM)$ be a projective generalized lc pair of dimension $d$
with $\coeff B_Z\subset\Phi$. Suppose that $p\bM$ is determined by
a nef Cartier divisor on a birational model and $D_Z=K_Z+B_Z+M_Z$ is big. Then
$|\lfloor kD_Z\rfloor|$ is birational for every positive multiple $k$ of $m$.
\end{theorem}

\begin{proof}
On a log resolution $\tau:Y\to Z$ determining $\bM$, let $\Gamma$ be
the strict transform of $B_Z$ plus the reduced exceptional divisor.
Since $(Z,B_Z,\bM)$ is generalized lc, we have
$$
 K_Y+\Gamma+M_Y=\tau^*D_Z+E,\qquad E\ge0\ \text{exceptional over }Z.
$$
By pullback and pushforward, $V_k(K_Y+\Gamma+M_Y)=V_k(D_Z)$.
On $Y$ the coefficients of $\Gamma$
belong to $\Phi\cup\{1\}$ and $pM_Y$ is nef Cartier, so the conclusion
follows from Birkar and Zhang \cite[Theorem~1.3]{BZ}.
\end{proof}

\begin{theorem}[{\cite[Theorem~1.5]{HMXACC}}]\label{thm:pre-global-acc}
Let $d>0$ and let $\Phi\subset[0,1]$ be a DCC set. Then there is a finite
subset $\Phi_0\subset\Phi$ such that $\coeff B\subset\Phi_0$ for every
projective lc pair $(X,B)$ of dimension $d$ with $\coeff B\subset\Phi$
and $K_X+B\equiv0$.
\end{theorem}

\subsection{Descent of sections}
Let $f:X\to Z$ be a contraction of projective varieties. Suppose
$D+m^{-1}\Div\psi=f^*D_Z$, where $D_Z$ is $\Q$-Cartier, $m>0$
is an integer and $\psi\in k(X)^*$. For every positive multiple $j$ of $m$,
\begin{equation}\label{eq:liv-exact-sections}
 V_j(D)=\psi^{j/m} f^*V_j(D_Z).
\end{equation}
Indeed, $u/\psi^{j/m}$ is regular on the generic fibre for $0\ne u\in V_j(D)$,
so it descends to $v\in k(Z)$, and $f^*(\Div v+jD_Z)\ge0$ exactly when $\Div v+jD_Z\ge0$.

\subsection{Cotangent quotients}
We use the following theorem to bound the poles of determinants
of sections over the function field of the base.

\begin{theorem}[{\cite[Theorem~1.3]{CPFol}}]\label{thm:cotangent-quotients}
Let $X$ be a smooth projective variety with $K_X$ pseudo-effective. Then every
torsion-free quotient of $(\Omega_X^1)^{\otimes m}$, $m>0$, has
pseudo-effective determinant.
\end{theorem}

\subsection{The top-form Hodge structure}
\label{subsec:hodge-index}
We use the Hodge structure generated by top forms to bound canonical
indices and pluricanonical characters.
We work with rational Hodge structures, and for their polarizations
and morphisms we follow Voisin \cite[Sections~7.1 and~7.3]{Voisin}.
Let $U$ be a smooth projective variety of dimension $n$. We write
$$
 T(U)\subseteq H^n(U,\Q),\qquad r_{\mathrm H}(U)=\dim_{\Q}T(U),
$$
where $T(U)$ denotes the smallest Hodge substructure whose
complexification contains $H^{n,0}(U)$. This is the transcendental
Hodge structure of \cite[Definition~2.1]{NaranjoPirola}. For a nonzero
$\eta\in H^0(U,\omega_U)$, let $T(U,\eta)$ be the smallest Hodge
substructure whose complexification contains $\eta$.
If $h^{n,0}(U)=1$, then $T(U,\eta)=T(U)$.

\begin{lemma}\label{lem:hi-finite-pullback}\label{ch:pullback}
Let $f:W\to U$ be a dominant generically finite morphism of smooth
projective varieties of dimension $n$. For every $0\ne\eta\in H^0(U,\omega_U)$,
$$
 T(W,f^*\eta)=f^*T(U,\eta),
$$
and pullback induces an isomorphism between these Hodge structures. If
$f^*H^{n,0}(U)=H^{n,0}(W)$, then also $T(W)=f^*T(U)$.
\end{lemma}
\begin{proof}
Since $f_*f^*=\deg f$, pullback is injective. By minimality
$T(W,f^*\eta)\subset f^*T(U,\eta)$, and its pushforward contains
$T(U,\eta)$. This proves equality. Argue in the same way for the
top-form spaces, which are birationally invariant.
\end{proof}

By Lemma~\ref{lem:hi-finite-pullback} we can define
$r_{\mathrm H}(Y)$ on any smooth projective resolution of a normal
projective variety $Y$.

For a K\"ahler form $\omega$ on $U$, a class $u\in H^n(U,\C)$ is
primitive if $[\omega]\smile u=0$.
For every $a\in H^2(U,\Q)\cap H^{1,1}(U)$, we have
$$
 a\smile T(U)=0.
$$
Indeed, the kernel of
$a\smile-:H^n(U,\Q)\to H^{n+2}(U,\Q)(1)$ is a Hodge
substructure. Since $H^{n+1,1}(U)=0$, its complexification contains $H^{n,0}(U)$.
Thus $T(U)$ and $T(U,\eta)$ consist of primitive classes for every
ample $\Q$-divisor class.
Similarly, if $f:Z\to U$ is a morphism from a smooth
projective variety with $\dim f(Z)<n$, then $f^*$ kills top forms.
By minimality applied to $\ker f^*$, we have
$$
 f^*T(U)=0.
$$

\begin{lemma}\label{ch:eigenvalue}
Let $V$ be a smooth projective variety of dimension $n$, let
$0\ne\eta\in H^0(V,\omega_V)$, and let $h:V\dashrightarrow V$
be birational with $h^*\eta=\alpha\eta$. Then $\alpha$ is a root
of unity and
$$
 \varphi(\operatorname{ord}\alpha)
 \le \dim_{\Q}T(V,\eta),
$$
where Euler's totient function $\varphi(m)$ counts the integers
$1\le k\le m$ coprime to $m$.
\end{lemma}
\begin{proof}
On a resolution $p,q:W\to V$ of the graph we have
$q^*\eta=\alpha p^*\eta$. By Lemma~\ref{ch:pullback},
$p^*T=q^*T$ for $T=T(V,\eta)$. The pullbacks $p^*,q^*$ are defined
over $\Z$ and have integral left inverses $p_*,q_*$ since $p,q$ have
degree one. Hence $A=p_*q^*$ and $q_*p^*$ induce inverse automorphisms
of the lattice $T\cap(H^n(V,\Z)/\tors)$. Both pullbacks preserve the
intersection pairing by the projection formula. Thus $A$ preserves the
pairing and the Hodge decomposition on $T$, hence its positive Hodge
metric by primitivity.
Each lattice basis vector has only finitely many possible images of the
same norm, so $A$ has finite order. Its characteristic polynomial
$\chi_A\in\Q[x]$ has degree $\dim_{\Q}T$. Since $A\eta=\alpha\eta$,
$\alpha$ is a root of unity and $\chi_A(\alpha)=0$.
Let $m$ be the order of $\alpha$. The roots of the $m$th cyclotomic polynomial
$\Phi_m$ are the $\varphi(m)$ primitive $m$th roots of unity.
It is irreducible over $\Q$, so it is the minimal polynomial of $\alpha$
and divides $\chi_A$. Hence
$$
 \varphi(m)=\deg\Phi_m\le\deg\chi_A=\dim_{\Q}T.
$$
\end{proof}

\begin{lemma}\label{lem:hi-one-form}
Let $Y$ be a projective variety of dimension $n$ with canonical singularities
and $K_Y\sim0$. Then for every smooth projective resolution $u:U\to Y$
we have $H^0(U,\omega_U)=H^0(Y,\omega_Y)\simeq\C$, so $h^{n,0}(U)=1$.
\end{lemma}
\begin{proof}
Since $Y$ is canonical, $u_*\omega_U=\omega_Y\simeq\cO_Y$.
\end{proof}

\subsection{Harmonic norms for the diagonal estimate}\label{subsec:harmonic-norms}
In Proposition~\ref{prop:diagonal-rank}, we vary the ample class
$[\omega_R]=[\omega]+R[\eta]$ on a manifold $M$ of complex dimension $2n$, where
$\eta$ is pulled back from an $n$-dimensional base. The fibre polarization
stays fixed, and the total volume grows like $R^n$ since $[\eta]^{n+1}=0$ and
$\int_M[\omega]^n\smile[\eta]^n>0$. By Lemma~\ref{lem:diag-norm}\textup{(ii)},
the growth is slower for the squared norm of a middle class whose integral on a general fibre is zero.
The estimates below combine classical Lefschetz theory and fibre
integration with the quantitative Hodge-norm bound of
\cite[Lemma~3.2]{OAIndex}, as in its diagonal argument
\cite[Lemma~4.1]{OAIndex}. For a fixed K\"ahler form $\omega$ on $M$,
write $\gamma_u$ for the harmonic representative of a class $u$, and set
$dV_\omega=\omega^d/d!$ in complex dimension $d$. The Hodge inner product is
$$
 \langle u,v\rangle=(\gamma_u,\gamma_v)_{L^2}
 =\int_M(\gamma_u,\gamma_v)_x\,dV_\omega,
$$
where $(\gamma_u,\gamma_v)_x$ is the pointwise inner product. We write
$\|u\|_\omega=\|\gamma_u\|_{L^2}$. The harmonic representative minimizes
the $L^2$-norm among closed representatives. The Hodge star gives
$L^2$ duality for the integration pairing. Wedging with $\omega$ preserves
harmonicity, so in middle degree $[\omega]\smile u=0$ if and only if
$\omega\wedge\gamma_u=0$ \cite[Sections~5.3 and~6.1--6.3]{Voisin}.

\begin{lemma}\label{lem:diag-norm}\label{lem:diag-fibre-norm}
Let $\omega$ be a K\"ahler form on a compact connected manifold $M$
of complex dimension $2n$, $n\ge1$. Let $\eta$ be a smooth closed semipositive
$(1,1)$-form of rank at most $n$. Set $\omega_R=\omega+R\eta$ for $R\ge1$
and $N_n=\binom{2n}{n}$.
\begin{enumerate}[label=\textup{(\roman*)}]
\item For every $u\in H^{n,n}(M)$,
$$
 \|u\|_\omega^2\le (-1)^n\int_M u\smile\overline u+\|[\omega]\smile u\|_\omega^2 .
$$
\item If $z\in H^{n,n}(M)$ satisfies $\int_M[\eta]^n\smile z=0$, set
$E_z(R)=R^{-n}\|z\|_{\omega_R}^2$. Then
$$
 E_z(sR)\le s^{-1/N_n}E_z(R)\qquad(s\ge1).
$$
\item Suppose $\eta=f^*\alpha$ for a surjective holomorphic map
$f:M\to B$ to a compact complex manifold of dimension $n$ and a smooth closed
semipositive $(1,1)$-form $\alpha$ on $B$. Write $M_x=f^{-1}(x)$
and $\omega_x=\omega|_{M_x}$. If $e\in H^{1,1}(M,\R)$ satisfies
$\|e|_{M_x}\|_{\omega_x}^2\le K$ outside a proper analytic subset of $B$
containing the critical values of $f$, then
$$
 \|e\smile[\eta]^n\|_{\omega_R}^2
 \le \frac{(2n)!}{n!}\left(\int_B\alpha^n\right)K R^{-n}.
$$
\end{enumerate}
\end{lemma}

\begin{proof}
\emph{(i)} Write $L=[\omega]\smile-$. The primitive part $u_0\in\ker L$
and the remaining part $u_1$ are orthogonal for the Hodge inner product
and the intersection pairing.
Hodge--Riemann gives
$(-1)^n\int_M u_0\smile\overline u_0=\|u_0\|_\omega^2$.
On a nonprimitive summand $L^jv$ of middle degree, $L$ multiplies the
squared norm by $j(j+1)\ge2$. Hence $\|Lu\|_\omega^2\ge2\|u_1\|_\omega^2$,
while $|\int_M u_1\smile\overline u_1|\le\|u_1\|_\omega^2$.

\smallskip\noindent
\emph{(ii)} Take the harmonic representative $\gamma_z$ for $\omega_R$.
In an $\omega_R$-unitary coframe diagonalizing $R\eta$, let $\beta_i$
be the unit area form in direction $i$.
Then $\omega_R=\sum_{i=1}^{2n}\beta_i$ and $R\eta=\sum_{i=1}^n b_i\beta_i$
with $0\le b_i\le1$. Let $a$ be the coefficient of
$\beta_{n+1}\wedge\cdots\wedge\beta_{2n}$ in $\gamma_z$, and set
$p=\prod_{i=1}^n b_i$. The top forms
$$
 \frac{\omega_R^n\wedge\gamma_z}{n!}=\tau\,dV_{\omega_R},\qquad
 \frac{(R\eta)^n\wedge\gamma_z}{n!}=pa\,dV_{\omega_R}
$$
give a constant $\tau$ (the first form is harmonic) and
$\int_M pa\,dV_{\omega_R}=0$. Since $\tau-a$ is the sum of the other
$N_n-1$ diagonal coefficients, Cauchy--Schwarz gives, with measure $dV_{\omega_R}$,
$$
 \int_M p|a|^2\le\int_M p|a-\tau|^2
 \le (N_n-1)\int_M p\bigl(|\gamma_z|_{\omega_R}^2-|a|^2\bigr).
$$
Thus $\int_M p|a|^2\,dV_{\omega_R}\le(1-1/N_n)\|z\|_{\omega_R}^2$.

At scale $qR$, $q\ge1$, the first $n$ metric coefficients are multiplied
by $1-b_i+qb_i$. Every term of $\gamma_z$ other than the one with coefficient
$a$ uses at least one of these directions, cancelling its volume factor. Its squared-norm density
therefore grows by at most $q^{n-1}$. For $a$ the factor is
$\prod_i(1-b_i+qb_i)\le q^{n-1}(1+(q-1)p)$ by expansion.
Testing the norm at $qR$ with $\gamma_z$ gives
$$
 E_z(qR)\le\left(1-\frac{1-q^{-1}}{N_n}\right)E_z(R).
$$
Iteration with $q=s^{1/k}$ and passage to the limit as $k\to\infty$
give (ii).

\smallskip\noindent
\emph{(iii)} For $u\in H^{n-1,n-1}(M)$ take its $\omega_R$-harmonic
representative $\gamma_u$. On a smooth fibre, $\omega_R$ restricts to
$\omega_x$, so the pointwise norm of $\gamma_u|_{M_x}$ is at most
$|\gamma_u|_{\omega_R}$. Fibre integration and
$\eta^n\wedge\omega_R^n\le R^{-n}\omega_R^{2n}$ give
$$
 \int_B\|\gamma_u|_{M_x}\|_{L^2(\omega_x)}^2\,\alpha^n
 \le \frac{(2n)!}{n!}R^{-n}\|u\|_{\omega_R}^2 .
$$
Choose a closed representative $\beta$ of $e$. Off the exceptional subset
of $B$, which has measure zero, replacing $\beta|_{M_x}$ by its harmonic
representative gives
$|\int_{M_x}\beta\wedge\gamma_u|^2\le K\|\gamma_u|_{M_x}\|_{L^2(\omega_x)}^2$.
Since
$$
 \int_M e\smile[\eta]^n\smile u
 =\int_M\beta\wedge\eta^n\wedge\gamma_u
 =\int_B\left(\int_{M_x}\beta\wedge\gamma_u\right)\alpha^n,
$$
Cauchy--Schwarz on $B$ and duality on $M$ prove (iii).
\end{proof}

If a $(1,1)$-form satisfies $0\le\beta\le\omega_1$, its eigenvalues are at most one,
so $|\beta^n|_{\omega_1}\le n!\sqrt{N_n}$. On a connected smooth fibre of
dimension $n\ge2$, the primitive decomposition of a real
$(1,1)$-class $e_x$ gives the following formula in intersection numbers.
\begin{equation}\label{eq:fibre-divisor-norm}
 \|e_x\|_{\omega_x}^2
 =-\frac{e_x^2[\omega_x]^{n-2}}{(n-2)!}
  +\frac{n(e_x[\omega_x]^{n-1})^2}{(n-1)!\,[\omega_x]^n}.
\end{equation}

\subsection{Variation of the top form}\label{subsec:period-map}
Contraction with the top form relates the period differential to
infinitesimal deformations.
\begin{lemma}\label{lem:top-period}
Let $\pi:\mathcal X\to S$ be a smooth projective family of relative
dimension $n\ge3$ over a complex ball $S$ centred at $0$.
Write $X_s=\pi^{-1}(s)$ and suppose that $h^{n,0}(X_s)=1$.
Let $\eta_0$ generate $H^{n,0}(X_0)$. If $r_{\mathrm H}(X_s)\le B$
for every $s$, then
$$
 2+2\operatorname{rank}\bigl(T_0S\longrightarrow H^{n-1,1}(X_0),
       \ v\longmapsto\operatorname{KS}(v)\mathbin{\lrcorner}\eta_0\bigr)\le B ,
$$
where $\operatorname{KS}$ is the Kodaira--Spencer map.
\end{lemma}
\begin{proof}
In a flat trivialization of $R^n\pi_*\Q$, the closed analytic sets
$\{s:H^{n,0}(X_s)\subset W_\C\}$, indexed by the countably many rational
subspaces $W$ of dimension at most $B$, cover $S$. By Baire and analytic
continuation one such $W_\C$ contains the top-form line throughout $S$.
For a local generator $\eta$ extending $\eta_0$, $W_\C$ also
contains the derivatives $\nabla_v\eta|_0$. By Griffiths'
period formula \cite[Theorem~(1.23)]{GriffithsPeriodsII},
$$
 \nabla_v\eta|_0\bmod F^n_0
 =\operatorname{KS}(v)\mathbin{\lrcorner}\eta_0\in H^{n-1,1}(X_0).
$$
Thus $\eta_0$ and its derivatives span a subspace of $F^{n-1}_0$
of dimension one plus the rank of the contraction map. The conjugate
subspace is also contained in $W_\C$, and the intersection is zero for $n\ge3$.
\end{proof}

For a smooth projective variety $X$ with $\omega_X\simeq\cO_X$, its local
deformation space is smooth with tangent space $H^1(X,T_X)$ by
Bogomolov--Tian--Todorov \cite[Corollary~6.5]{IaconoManetti}.
Nearby fibres are K\"ahler. The Hodge numbers $h^{p,q}$ with $p+q=n$
are upper semicontinuous and sum to the constant Betti number $b_n$,
so each is locally constant. In particular $h^{n,0}(X_s)=1$.
Also $c_1(\omega_{X_s})=0$ by topological invariance. A nonzero top form
on $X_s$ has no zeros since its zero divisor has degree zero against
a K\"ahler class.

\section{Covering families, section orders and volumes}\label{sec:covering-volumes}
\subsection{Volumes of integral divisors}
In Lemma~\ref{lem:hr-calibration} we use Birkar's volume bound for a
big integral divisor which need not be effective.

\begin{proposition}[{\cite[Corollary~1.4]{BirkarPolarised23}}]\label{prop:volume-gap}
For each $n>0$ there is an integer $m_{\rm bir}(n)\ge2$ with the
following property. Let $X$ be a projective klt variety of dimension
$n$ with $K_X\sim_\Q0$, and let $N$ be a big Weil divisor
on $X$. Then $|m_{\rm bir}(n)N|$ is birational and
$$
                 \vol(N)\ge m_{\rm bir}(n)^{-n}.
$$
\end{proposition}

\subsection{Section orders}\label{subsec:section-orders}
Let $V$ be a projective variety of dimension $n$ and let $P$ be a
big $\Q$-Cartier divisor on $V$. At a very general smooth point $x$ set
$$
 \gamma(P;V)=\sup_{m,s}\frac{\ord_x s}{m},\qquad
 m\in\N,\quad mP\ \text{Cartier},\quad
 0\ne s\in H^0(V,mP).
$$
For fixed $m$ and $j$ the locus where some such $s$ has order
at least $j$ is closed in $V_{\rm reg}$ by jet evaluation.
Thus the value is independent of the very general point, and by
taking powers we may restrict $m$ to multiples of any
positive integer. If $P$ is ample, both $\gamma$ and $\epsilon$ are
homogeneous and
\begin{equation}\label{eq:gamma-volume}
 0<\epsilon(P)\le (P^n)^{1/n}\le\gamma(P;V).
\end{equation}
Indeed, on the blowup $\beta$ at $x$ with exceptional divisor $E$
the divisor $\beta^*P-\epsilon(P)E$ is nef, so its top
self-intersection is nonnegative. For $0<a<(P^n)^{1/n}$ and large divisible $m$,
vanishing to order $\lfloor ma\rfloor$ at $x$ costs at most
$\binom{n+\lfloor ma\rfloor-1}{n}<h^0(V,mP)$ conditions.

\begin{lemma}\label{lem:hr-low-orders}
For each integer $n\ge2$ there is a constant $C_n\ge1$ with the following
property. Let $V$ be a projective canonical variety of dimension $n$
with $K_V\sim_\Q0$ and let $P$ be an ample $\Q$-divisor on $V$.
If $\gamma(P;V)>C_n\epsilon(P)$, then there is a rational fibration
$V\dashrightarrow M$ with $0<\dim M<n$. The closure $F$ of a
very general fibre is not of general type and satisfies
\begin{equation}\label{eq:hr-low-orders}
 P^f\cdot F\le C_n\epsilon(P)^f,\qquad
 \gamma(P|_F;F)\le C_n\epsilon(P),\qquad f=\dim F .
\end{equation}
If a finite group $G$ acts on $V$ and $g^*P\equiv P$ for all
$g\in G$, the fibration can be taken to be $G$-equivariant.
\end{lemma}

\begin{proof}
Suppose the conclusion fails for $C_n=i$ and let $i\to\infty$.
We omit the index $i$. Take a positive rational multiple $Q$ of
$P$ such that $1\le\epsilon(Q)\le2$. Then $\gamma(Q;V)\to\infty$.

Apply \cite[Proposition~5.5]{HJLGMM} to the sequence $(V,Q)$ with
$\Delta=0$ and $\lambda=0$. The invariant $\tau(Q)$ there equals
$\gamma(Q;V)$, since the effective $\Q$-divisors $\Q$-linearly
equivalent to $Q$ are precisely the divisors $\frac{1}{k}\Div_V s$
for $k>0$ with $kQ$ Cartier and $0\ne s\in H^0(V,kQ)$.
On a subsequence we obtain covering families whose very general
members $F$ are not of general type, with $0<f=\dim F<n$ fixed
and $Q^f\cdot F$ bounded. For each such $F$ there are finitely many
effective $\Q$-divisors $D_j\sim_\Q Q$ such that $F$ is an irreducible
component of $\bigcap_j\operatorname{Supp}D_j$ and
$\operatorname{mult}_F D_j\ge a$ for all $j$, where $a\to\infty$.

Take a very general point $y$ of a very general member $F$.
We can assume that $y$ is very general in $V$, that $\operatorname{mult}_yD_j\ge a$ for all $j$
and that no other component of $\bigcap_j\Supp D_j$ contains $y$.
On the blowup $\beta$ of $V$ at $y$ let $E$ be the exceptional divisor.
For a nonzero section $s$ of $kQ|_F$, intersecting the strict transform
of $\Div_F s$ with $(\beta^*Q-\epsilon(Q)E)^{f-1}$ yields
\begin{equation}\label{eq:fibre-section-order}
 \epsilon(Q)^{f-1}\ord_y s
 \le Q^{f-1}\cdot\Div_F s=kQ^f\cdot F .
\end{equation}
For $f=1$ we use the degree of $\Div_F s$.

Let $W$ be any integral subvariety of dimension $f$ through $y$,
possibly singular at $y$.
If $W\not\subset\Supp D_j$ for some $j$, then on the blowup we have
$$
 \begin{aligned}
 0&\le \widetilde D_j\cdot(\beta^*Q-\epsilon(Q)E)^{f-1}\cdot\widetilde W\\
  &= Q^f\cdot W-\operatorname{mult}_y D_j\,
       \epsilon(Q)^{f-1}\operatorname{mult}_y W .
 \end{aligned}
$$
Here tildes denote strict transforms. The equality follows from the
projection formula and $E^f\cdot\widetilde W=(-1)^{f-1}\operatorname{mult}_yW$.
Hence $Q^f\cdot W\ge a>Q^f\cdot F$ for large $i$.
If $W\subset\bigcap_j\Supp D_j$, then $W=F$ by the choice of $y$.
So $F$ is the unique subvariety of least $Q$-degree among integral
subvarieties of dimension $f$ through $y$.

On the Chow image of the family the degree is constant. Hence the
incidence map to $V$ is generically one-to-one and therefore
birational in characteristic zero. The projection
to the Chow image defines a rational fibration. Since $G$ preserves
$Q$-degrees, uniqueness makes the closure of the Chow image $G$-invariant
and the fibration $G$-equivariant. By \eqref{eq:fibre-section-order},
$\gamma(Q|_F;F)$ is bounded. Rescaling both bounds from $Q$ to $P$,
we obtain \eqref{eq:hr-low-orders} for large $i$, a contradiction.
\end{proof}

\section{Hodge structures and the diagonal estimate}\label{sec:hodge-diagonal}

\subsection{Product covers and the nonabelian factors}

To bound the Hodge rank of a projective canonical variety with
trivial canonical divisor, we pass to the following product cover.
A finite surjective morphism $\pi:Y'\to Y$ of normal varieties is
\emph{quasi-\'etale} if $\pi^{-1}(U)\to U$ is \'etale for some open
$U\subset Y$ with $\operatorname{codim}_Y(Y\setminus U)\ge2$.

\begin{lemma}[{H\"oring--Peternell \cite[Definition~1.4 and Theorem~1.5]{HP}}]\label{lem:hi-decomposition}
Let $Y$ be a projective klt variety with $K_Y\sim_\Q0$. Then there
is a finite quasi-\'etale cover
$$
 Y'=A\times P_1\times\cdots\times P_t\longrightarrow Y,
$$
where $A$ is an abelian variety and each $P_i$ is Calabi--Yau or
irreducible symplectic. In particular, each $P_i$ is canonical of
dimension at least two and $K_{P_i}\sim0$.
\end{lemma}

To apply the terminal rank bound of Theorem~\ref{thm:ind-rank}\textup{(i)}
to the factors $P_i$, we use the following two properties.

\begin{proposition}\label{prop:hi-block-geometry}
Let $P$ be one of the factors $P_i$ in Lemma~\ref{lem:hi-decomposition}.
\begin{enumerate}[label=\textup{(\roman*)}]
\item $q(P)=0$.
\item If $P\dashrightarrow Z$ is a dominant rational map to a smooth
projective variety with $0<\dim Z<\dim P$, then $Z$ is rationally
connected.
\end{enumerate}
\end{proposition}
\begin{proof}
Let $U\to P$ be a smooth projective resolution. Since $P$ has rational
singularities, $q(P)=q(U)$. For the inclusion $j:P_{\rm reg}\hookrightarrow P$, we write
$\Omega_P^{[p]}=(\Omega_P^p)^{**}=j_*\Omega^p_{P_{\rm reg}}$
\cite[Definition~2.1]{GKP}. Since $U\to P$ is an isomorphism over the
codimension-one points of $P$, a one-form on $U$ induces a section of
$\Omega_P^{[1]}$. By definition, global reflexive forms of intermediate
degree vanish in the Calabi--Yau case, and the algebra of global reflexive
forms is generated by a two-form in the irreducible symplectic case. Hence by
Hodge symmetry
$$
 q(U)=h^0(U,\Omega_U^1)\le h^0(P,\Omega_P^{[1]})=0 .
$$
Part \textup{(ii)} is the theorem of Lazi\'c and Peternell
\cite[Theorem~3.2]{LPMaps}.
\end{proof}

\begin{proposition}[$\mathrm{B}_n$: canonical Hodge ranks]\label{prop:hi-all-canonical-rank}\label{prop:hi-product-cover}
Let $Y$ be a projective canonical variety with $K_Y\sim0$. For every
finite quasi-\'etale cover $Y'=A\times\prod_i P_i\to Y$ with $A$
an abelian variety of dimension $a$ and each $P_i$ projective
canonical with $K_{P_i}\sim0$, we have
$$
 r_{\mathrm H}(Y)=r_{\mathrm H}(Y')
 \leq \binom{2a}{a}\prod_i r_{\mathrm H}(P_i).
$$
If $n=\dim Y>0$ and the terminal rank bounds $R_d$ of
Theorem~\dimthm{thm:ind-rank}{d}\textup{(i)} hold for $2\le d\le n$,
then $r_{\mathrm H}(Y)\le B_n$ for a constant $B_n$ depending only on $n$.
\end{proposition}
\begin{proof}
The cover induces a generically finite morphism between suitable smooth
projective resolutions of $Y'$ and $Y$. Their top-form spaces are
one-dimensional by Lemma~\ref{lem:hi-one-form}, so
Lemma~\ref{lem:hi-finite-pullback} gives $r_{\mathrm H}(Y)=r_{\mathrm H}(Y')$.
For smooth projective resolutions $U_i\to P_i$, the K\"unneth formula
embeds $H^a(A,\Q)\otimes\bigotimes_i T(U_i)$ as a rational Hodge
substructure whose complexification contains the top form of
$A\times\prod_i U_i$. Its dimension gives the product bound.

For the cover of Lemma~\ref{lem:hi-decomposition}, let $d_i=\dim P_i$.
Choose a projective birational morphism $f_i:V_i\to P_i$ with $V_i$
$\Q$-factorial terminal and $K_{V_i}=f_i^*K_{P_i}$.
By Proposition~\ref{prop:hi-block-geometry},
$V_i$ satisfies the hypotheses of
Theorem~\dimthm{thm:ind-rank}{d_i}\textup{(i)}, so
$r_{\mathrm H}(P_i)=r_{\mathrm H}(V_i)\le R_{d_i}$.
Since $a+\sum_i d_i=n$, only finitely many tuples of dimensions occur,
so the product bound is uniform in dimension $n$.
\end{proof}

\subsection{The exact canonical index}

The index cover realizes the exact canonical index as the order of a
character on the top-form line.

\begin{lemma}\label{lem:hi-index-cover}
Let $X$ be a normal projective klt variety with $K_X\sim_{\Q}0$, and let
$$
 r=\min\{m\in\Z_{>0}:mK_X\sim0\}.
$$
Then there is a connected cyclic quasi-\'etale cover $\pi:Y\to X$ of
degree $r$ such that $Y$ is canonical and $K_Y\sim0$. A generator of
$\operatorname{Gal}(Y/X)$ acts on $H^0(Y,\omega_Y)$ by a primitive $r$th root of unity.
\end{lemma}
\begin{proof}
We write $K_X=\Div\alpha$ for a nonzero rational canonical form $\alpha$ and
$rK_X=\Div h$. Let $Y$ be the normalization of $X$ in
$\C(X)(\sqrt[r]{h})$. Minimality of $r$ gives a connected cyclic
cover of degree $r$. Since $\Div h=rK_X$, the cover is \'{e}tale in
codimension one.

The form $\pi^*\alpha/\sqrt[r]{h}$ has divisor zero, so $K_Y\sim0$.
For a primitive $r$th root of unity $\zeta_r$, the generator sending
$\sqrt[r]{h}$ to $\zeta_r\sqrt[r]{h}$ acts on this form by $\zeta_r^{-1}$.
Quasi-\'etale covers preserve klt singularities, so $Y$ is klt.
Since $K_Y$ is Cartier, $Y$ is canonical.
\end{proof}

\begin{corollary}[$\mathrm{A}_n$: canonical indices]\label{prop:hi-rank-to-index}
Fix $n>0$. Suppose that $r_{\mathrm H}(Y)\le B_n$ for every normal
projective canonical variety $Y$ of dimension $n$ with $K_Y\sim0$.
Then the following hold.
\begin{enumerate}[label=\textup{(\roman*)}]
\item For every normal projective klt variety $X$ of dimension $n$ with
$K_X\sim_{\Q}0$, its exact canonical index $r$ satisfies
$$
 \varphi(r)\le B_n,\qquad r\le 2B_n^2.
$$
\item The integer
$$
 a_n=\operatorname{lcm}\{e\in\Z_{>0}:\varphi(e)\le B_n\}
$$
is finite and satisfies $a_nK_X\sim0$ for every such $X$.
\end{enumerate}
\end{corollary}
\begin{proof}
Let $Y\to X$ be the index cover. On a smooth projective resolution of
$Y$, the deck generator induces a birational self-map acting on the
top-form line by a primitive $r$th root of unity. By
Lemma~\ref{ch:eigenvalue}, we have $\varphi(r)\le r_{\mathrm H}(Y)\le B_n$.
For every positive integer $e$ we have
$$
 \frac{\varphi(e)^2}{e}
 =\prod_{p^v\parallel e}p^{v-2}(p-1)^2\ge\frac12 .
$$
Only the factor for $p=2$ and $v=1$ can be less than one. Hence
$e\le 2B_n^2$ for every $e$ in the defining set of $a_n$, and $r\mid a_n$.
\end{proof}


\subsection{The diagonal estimate and positivity on the blowup}
\label{subsec:diagonal}
The diagonal estimate bounds the Hodge rank when the Seshadri constant
is bounded below \cite[Lemmas~4.1 and~3.2]{OAIndex}. In
Section~\ref{sec:global-rank} this reduces the remaining case to
polarizations with arbitrarily small Seshadri constants.

\begin{proposition}\label{prop:diagonal-rank}
Fix $n\ge2$ and $c>0$. Let $X$ be a projective canonical variety
of dimension $n$ with $K_X\sim0$. Suppose that $X$ has an ample
$\Q$-divisor $h$ such that
$$
 1\le h^n\le2,\qquad
 \epsilon(h;x)>c \quad\text{at very general smooth points }x\in X.
$$
Then $\dim_{\Q}T(U)\le C(n,c)$ for every smooth projective resolution
$U\to X$, where $C(n,c)$ depends only on $n$ and $c$.
\end{proposition}

To apply the norm estimates of Lemma~\ref{lem:diag-norm}, we construct
an ample divisor on a model of the blowup of the diagonal in $U\times U$.
The exceptional divisor of the diagonal must occur with a fixed
coefficient, while the other correction divisors must have at least
one nondominant projection to $U$.

By birational invariance of the Hodge rank, we take a projective
resolution $\rho:U\to X$ which is an isomorphism over $X_{\mathrm{reg}}$
and has an effective exceptional divisor $N$ with $-N$ relatively ample.
The canonical generator gives an effective exceptional divisor $K_U$.
Let
$$
 H=\rho^*h,\quad \ell=H^n,\quad
 Y=U\times U,\quad \pi:P=\operatorname{Bl}_{\Delta}Y\to Y,
$$
where $\Delta$ is the diagonal. We denote by $E$ the exceptional divisor
and by $H_i,N_i$ the pullbacks of $H,N$ from the $i$-th factor.
A normalized Fubini--Study form from a very ample multiple of $h$
pulls back, after rescaling, to a semipositive form $\alpha$ representing $c_1(H)$.
Let $\eta_i$ be its pullbacks to $Y$ and to the models over $Y$.
A subvariety of a model over $Y$ is double dominant if both its
projections to $U$ are dominant.

Fix $t=1/4$ and an integer $a>(n+1)t/c$ depending only on $n,c$.

For the order of vanishing of the two-point jet determinant along the
diagonal, see also \cite[Lemma~16.2]{KaiXu26}.

\begin{lemma}\label{lem:diag-positive}
There is a smooth projective model $\sigma:M\to P$ with an ample
$\Q$-divisor $D$ of the form
$$
 D=(a+1)(H_1+H_2)-tF-Z,\qquad
 D^{2n}\le V_*:=4\binom{2n}{n}(a+1)^{2n},
$$
where $F$ is the strict transform of $E$ and $Z$ is an effective
$\Q$-divisor whose components are smooth and each have a nondominant
projection to $U$. The class $c_1(D)$ has a K\"ahler representative
$\omega\ge\eta_1+\eta_2$.

For a general fibre $M_x$ of the first projection $M\to U$, let
$F_x=F|_{M_x}$ and $D_x=D|_{M_x}$. Then $M_x$ is smooth and birational
to $U$, and
$$
 \begin{gathered}
 F_x\simeq\PP^{n-1},\qquad \cO(F_x)|_{F_x}\simeq\cO(-1),\\
 c_1(D|_{F_x})=t\,c_1(\cO(1)),\qquad D_x^n\ge\ell .
 \end{gathered}
$$
\end{lemma}
\begin{proof}
\emph{Step 1. Evaluation at two points.}
We show that the stable base locus of
$$
                 A(H_1+H_2)-uE
$$
has no double dominant component for positive rational numbers
$A,u$ with $u/A<c/(n+1)$. Fix $\eta\in\Q$ with
$(n+1)u/(2A)<\eta<c/2$. For sufficiently divisible $k$ write
$$
 L=kH,\qquad l=k\eta-1,\qquad R=\binom{n+l}{n},\qquad
 C=\binom{n+l}{n+1}=\frac{lR}{n+1}.
$$
Evaluate $2R$ sections of $L$ to order $l$ at both points of
$Y=U\times U$. Their determinant is a section
\begin{equation}\label{eq:det-two-jets}
       \sigma_0\in H^0(Y,kR(H_1+H_2)+C K_Y).
\end{equation}
Indeed, the graded pieces of the jet bundle are
$\cO_U(L)\otimes\Sym^i\Omega_U^1$, $0\le i\le l$. In the monomials
of degree at most $l$ the sum of the exponents of each variable is $C$.

Take distinct points $x,y$ over $X_{\rm reg}$ at which the two
Seshadri constants exceed $2\eta$. On the blowup $\beta$ of $X$
at their images, $\beta^*h-\eta(E_x+E_y)$ is ample. It is half
the sum of the pullbacks of the two ample classes on the individual
blowups with exceptional coefficient $2\eta$, and the simultaneous
blowup is their fibre product over $X$. Serre vanishing gives
surjectivity of the two jet evaluations together for large divisible
$k$. Thus we can make $\sigma_0(x,y)\ne0$.

\smallskip\noindent
\emph{Step 2. The leading coefficient on the diagonal.}
We claim that $\sigma_0$ vanishes along $\Delta$ to order at least
$b=R+2C$. Fix $x\in U$ and a tangent direction at $x$. In local
coordinates $(z_1,z')$ take this direction to be the first axis.
Trivialize $L$ and write $D_{i,\alpha}(x)$ for the row of Taylor
coefficients of $z_1^i(z')^\alpha$ centred at $x$. Moving the second
point along this axis gives
$$
 D_{i,\alpha}(x+v e_1)=
   \sum_{j\ge i}\binom ji v^{j-i}D_{j,\alpha}(x).
$$
For $|\alpha|\le l$ write $h_\alpha=l-|\alpha|+1$. The first point
already contributes the rows with $0\le i<h_\alpha$. In any nonzero
term the second point must contribute $h_\alpha$ distinct rows with
$j\ge h_\alpha$. The least sum of the exponents $j-i$ is
$h_\alpha^2$, attained for $h_\alpha\le j<2h_\alpha$. Hence the order
in any direction is at least
$$
 \sum_\alpha h_\alpha^2
 =\sum_\alpha h_\alpha+2\sum_\alpha\binom{h_\alpha}{2}=R+2C .
$$
This proves the claim since $x$ and the direction were arbitrary.

Up to sign, the coefficient of $v^b$ is the determinant of the rows
$D_{j,\alpha}(x)$ with $0\le j<2h_\alpha$. Indeed, for $h'=h_\alpha$
the coefficient matrix has determinant
$$
              \det\left(\binom{h'+j}{i}\right)_{0\le i,j<h'}=1
$$
by taking finite differences of the columns. All these rows have
order at most $2l+1$. If $\epsilon(h;\rho(x))>2\eta$ and
$\rho(x)\in X_{\rm reg}$, then $|L|$ separates $(2l+1)$-jets at
$x$ for large divisible $k$, by Serre vanishing on the blowup at
$\rho(x)$. Thus for any given point of $E$ over $(x,x)$ we can make
the leading coefficient nonzero.

The divisor $K_Y$ in \eqref{eq:det-two-jets} is effective and
exceptional over the normal variety $X\times X$. By pushforward
and pullback we may divide $\sigma_0$ by its fixed factor of divisor
$CK_Y$. The order along $\Delta$ is still at least $b$ since
$K_Y$ misses the generic point of $\Delta$. Neither of the nonzero
values above is affected. We have constructed sections of
$kR(H_1+H_2)-bE$ and
$$
 \frac{b}{kR}=\frac{2\eta}{n+1}+\frac{n-1}{(n+1)k}>\frac uA.
$$
Multiplying this divisor by $u/b$ leaves a positive multiple of
the semiample divisor $H_1+H_2$ to add. A very general point of
any double dominant subvariety has both projections very general
in $U$. The evaluations off $\Delta$ and the leading coefficients
on $E$ exclude such a point from the stable base locus.

\smallskip\noindent
\emph{Step 3. The ample divisor.}
Take an ample $\Q$-divisor $J=m'(H_1+H_2)-N_1-N_2-\lambda E$
on $P$, with $m'$ sufficiently large and $\lambda>0$ sufficiently
small. For small rational $\delta>0$,
$$
 a(H_1+H_2)-tE-\delta J
 =(a-\delta m')(H_1+H_2)-(t-\delta\lambda)E+\delta(N_1+N_2).
$$
The ratio $(t-\delta\lambda)/(a-\delta m')$ is still less than
$c/(n+1)$. By Steps~1 and~2 and the support of $N_1+N_2$ there
is no double dominant stable base component. By Noetherianity
and passage to powers a single multiple has this base locus.
On a log resolution $\sigma:M\to P$ of the base ideal which is
an isomorphism off the base locus, write
$$
 \sigma^*\bigl(a(H_1+H_2)-tE-\delta J\bigr)=M_0+F_{\rm fix}
$$
with $M_0$ semiample and $F_{\rm fix}\ge0$. Take an effective
$\sigma$-exceptional divisor $T$ with $-T$ relatively ample,
supported on the exceptional locus. For small rational $u>0$
the divisor $M_0+\delta\sigma^*J-uT$ is ample. Set
$$
 \begin{gathered}
 D=M_0+\delta\sigma^*J-uT+H_1+H_2
   =(a+1)(H_1+H_2)-tF-Z,\\
 Z=t(\sigma^*E-F)+F_{\rm fix}+uT\ge0.
 \end{gathered}
$$
Each component of $Z$ is smooth and maps into the stable base locus,
so has a nondominant projection. Volume monotonicity gives
$$
 D^{2n}\le\binom{2n}{n}(a+1)^{2n}\ell^2\le V_* .
$$
Adding $\eta_1+\eta_2$ to a K\"ahler representative of $c_1(D-H_1-H_2)$
gives $\omega\ge\eta_1+\eta_2$. For general $x$, the fibre $M_x$ is
smooth and birational to $U$. Since the centres of $\sigma$ have a
nondominant projection, $\sigma$ is an isomorphism near the fibre
of $E$ over $(x,x)$. Thus $F_x$ is the exceptional divisor of the
blowup at $x$ and $D|_{F_x}$ has class $t\,c_1(\cO(1))$.
Finally, $\omega|_{M_x}\ge\eta_2|_{M_x}$ gives $D_x^n\ge\ell$.
\end{proof}

\subsection{The diagonal class and the rank bound}

\begin{proof}[Proof of Proposition~\ref{prop:diagonal-rank}]
\emph{Step 1. The diagonal class.}
Let $r=\dim_{\Q}T(U)$, and let $p_i:M\to U$ be the projections from
the model of Lemma~\ref{lem:diag-positive}. The intersection pairing
on $T(U)$ is nondegenerate by primitivity. For a rational basis
$(u_i)$ and its intersection-dual basis $(u_i^\vee)$, we set
$$
 v=\frac{\ell}{r}\sum_i p_1^*u_i\smile p_2^*u_i^\vee
 \in H^{n,n}(M).
$$
The class has type $(n,n)$ since the pairing is a Hodge pairing.
Before pullback to $M$, its restriction to the diagonal has integral
$\frac{\ell}{r}\sum_i\int_U u_i\smile u_i^\vee=\ell$, so that
restriction is $[\alpha]^n$. Duality and the sign from interchanging
the middle factors give the self-intersection below. The other
equalities follow because divisor classes annihilate $T(U)$.
$$
 (-1)^n\int_M v\smile v=\frac{\ell^2}{r},
 \qquad [\eta_1]\smile v=[\eta_2]\smile v=0 .
$$
In particular $v|_F=[\eta_1]^n|_F$. On each component of $Z$, a
nondominant projection kills $T(U)$ on pullback, so $v|_Z$ vanishes
on each component. Since $[\omega]=c_1(D)$, we have
$$
 [\omega]\smile v=-t\xi,\qquad
 \xi=[F]\smile[\eta_1]^n .
$$
Integrating along the fibres of $p_1$ gives
$$
 \int_M v\smile[\omega]^n
 =-t\int_F [\eta_1]^n\smile[\omega]^{n-1}
 =-t\ell(F_xD_x^{n-1})=-t^n\ell .
$$

\smallskip\noindent
\emph{Step 2. The rank bound.}
Set $\omega_R=\omega+R\eta_1$. On a general fibre $M_x$ of $p_1$,
the integral of $[\eta_2]^n$ is $\ell$. To make the fibre integral vanish, we set
$$
 z=[\omega]^n-c'[\eta_2]^n,\qquad
 c'=\frac{D_x^n}{\ell}
    =\frac{\int_M[\eta_1]^n\smile[\omega]^n}{\ell^2}.
$$
Then $\int_M[\eta_1]^n\smile z=0$ by fibre integration. Also
$0\le c'\le V_*$ since $\eta_1\le\omega$ and $\ell\ge1$.
The bounds $\omega,\eta_2\le\omega_1$ and
$\int_M\omega_1^{2n}\le 2^{2n}V_*$ bound the $L^2$-norm of the
representative $\omega^n-c'\eta_2^n$, and hence $\|z\|_{\omega_1}$.

On $M_x$, we have
$$
 F_x^2D_x^{n-2}=-t^{n-2},\qquad
 F_xD_x^{n-1}=t^{n-1},\qquad D_x^n\ge\ell\ge1 .
$$
By \eqref{eq:fibre-divisor-norm}, these numbers bound
$\|[F_x]\|_{\omega|_{M_x}}$ in terms of $n$. Since $\eta_1=p_1^*\alpha$
and $\int_U\alpha^n=\ell\le2$, Lemma~\ref{lem:diag-norm}(ii) and (iii)
give
$$
 R^{-n}\|z\|_{\omega_R}^2\le C(n,c)R^{-1/N_n},
 \qquad R^n\|\xi\|_{\omega_R}^2\le C(n).
$$
Since $[\eta_i]\smile v=0$, we have $[\omega_R]\smile v=-t\xi$ and
$|\int_M v\smile z|=t^n\ell$. By Lemma~\ref{lem:diag-norm}(i) and
Cauchy--Schwarz,
$$
 4^{-2n}
 \le \bigl(\ell^2/r+t^2\|\xi\|_{\omega_R}^2\bigr)\|z\|_{\omega_R}^2
 \le C(n,c)(1+R^n/r)R^{-1/N_n}.
$$
Taking $R=r^{1/n}$ gives $4^{-2n}\le 2C(n,c)r^{-1/(nN_n)}$.
\end{proof}


\section{Canonical bundle formula and comparison bases}\label{sec:cbf-comparison}

Following \cite[Section~3]{FM}, we realize inertia characters on
residues along minimal central strata to control moduli denominators.
The Hodge rank bounds then give bounded representatives for the bases
in Section~\ref{sec:global-rank}.

On a normal variety $X$, a rational $m$-canonical form is a nonzero
rational section of $\omega_X^{[m]}$. Such a form $\theta$ is a log generator
of degree $m$ on $(X,B)$ if $\Div\theta=-mB$.
We call $m$ a principal degree of $(X,B)$ if such a generator exists,
equivalently if $m(K_X+B)\sim0$.
A birational map $\tau:S\dashrightarrow T$ between pairs is
B-birational if their log canonical divisors have equal pullbacks on a
common resolution. For projective pairs with log generators
$\theta_S,\theta_T$ of the same degree, this is equivalent to
$\tau^*\theta_T=c\theta_S$ for some $c\in\C^*$.


\subsection{Residues on minimal strata}\label{slc:residues}

Residues will reduce the character bounds for lc pairs to those for
klt pairs.

Let $(Y,\Gamma)$ be a dlt pair with
$\Gamma\ge0$ and let $m>0$ be even. Let $\theta$ be a rational
$m$-canonical form such that
\begin{equation}\label{slc:trivial-form}
 \Div_Y(\theta)=-m\Gamma.
\end{equation}
By a stratum we mean $Y$ itself or an lc centre. Minimality is with
respect to inclusion, so a klt pair has $Y$ as its only stratum.
By iterated adjunction, we obtain a
dlt pair on each stratum and a klt pair on each minimal stratum.

At the generic point of a codimension-$k$ stratum $W$, the pair is
simple normal crossing. Let $x_1,\ldots,x_k$ be boundary
parameters,
and let $y_1,\ldots,y_{\dim W}$ be functions whose restrictions form a
separating transcendence basis of $\C(W)/\C$.
We write
$$
 \theta=f\left(
  \frac{dx_1}{x_1}\wedge\cdots\wedge\frac{dx_k}{x_k}
       \wedge dy_1\wedge\cdots\wedge dy_{\dim W}
 \right)^{\otimes m}.
$$
The coefficient $f$ is a unit at the generic point of $W$, and the
residue is
$$
 \theta_W=f|_W(dy_1\wedge\cdots\wedge dy_{\dim W})^{\otimes m}.
$$
Since $m$ is even, the sign from permuting the boundary parameters disappears.
Let $\Gamma_W$ be the boundary obtained by iterated adjunction, so that
$(K_Y+\Gamma)|_W=K_W+\Gamma_W$. In this degree we have
\begin{equation}\label{slc:residue-divisor}
 \Div_W(\theta_W)=-m\Gamma_W.
\end{equation}
Indeed, apply adjunction in a sufficiently divisible degree and use
compatibility of residues with tensor powers to recover the equality
in degree $m$. In particular
$m\Gamma_W$ is integral.

\begin{lemma}\label{slc:birational-residue}
Let $(S,\Delta_S)$ and $(T,\Delta_T)$ be dlt pairs projective over
a variety $B$, and let $b\in B$ be a closed point. We also allow
a smooth variety with a subboundary of simple normal crossing support on
either side. Suppose that some stratum of $S$ maps to $b$.
Let $\theta_S,\theta_T$ be rational $m$-canonical forms satisfying
\eqref{slc:trivial-form} near the fibres over $b$, with $m$ even.
Suppose a dominant generically finite rational map $\tau:S\dashrightarrow T$
over an automorphism of $(B,b)$ satisfies
$$
                \tau^*\theta_T=c\theta_S,\qquad c\in\C^* .
$$
Then the largest codimensions of strata mapping to $b$ on the two
models are equal. For any such stratum $A$ of largest codimension
on $S$ there are a stratum $A'$ of the same codimension on $T$
mapping to $b$, a dominant generically finite rational map
$\psi:A\dashrightarrow A'$ and an integer $e>0$ such that
$$
                   e^m\psi^*\theta_{A'}=c\theta_A .
$$
If $\tau$ is birational, then $\psi$ is B-birational and $e=1$.
\end{lemma}

\begin{proof}
Near $b$ resolve the map by $p:W\to S$ and $q:W\to T$, with $p$
birational. We may assume that the inverse images of the two
boundary supports, the exceptional divisors and the divisorial
ramification locus of $q$ together have simple normal crossings.
We call their components the marked divisors.
Write $\Delta_W=-\Div_W(p^*\theta_S)/m$. For either map, a divisorial
valuation $v$ of $\C(W)$ restricting to $r v_0$ has log discrepancy
$r$ times that of $v_0$. Indeed $q^*\theta_T=c\,p^*\theta_S$
and the ramification divisor has coefficient $r-1$ at the valuation
on models where both valuations are divisors.

\smallskip\noindent
\emph{Step 1. Strata over $b$.}
The image of a proper stratum of $(W,\Delta_W)$ is a centre on
each side. To see this, use the valuation of the blowup of the
stratum at the generic point, or the stratum itself in codimension
one. Thus its codimension cannot decrease under either map.

Conversely let $D$ be a stratum of codimension $k>0$ over $b$ on
either side. At its generic point take parameters $x_1,\ldots,x_k$
of the coefficient-one components. Each tuple of relatively prime
positive integral weights defines a monomial divisorial valuation of
log discrepancy zero there. Extend it to $\C(W)$. Its centre $Z$
on $W$ dominates $D$ and is a stratum, since $\Delta_W$ has simple
normal crossings and coefficients at most one. At $\eta_Z$ we have
\begin{equation}\label{slc:monomial}
              x_i=u_i\prod_{j=1}^l z_j^{e_{ij}},
      \qquad l=\operatorname{codim}_W Z,\quad u_i\in\cO_{W,\eta_Z}^* ,
\end{equation}
where $z_j$ are the parameters of the coefficient-one components.
Indeed no other marked divisor contains $Z$. The weight tuple belongs
to the column space of $(e_{ij})$. There are only finitely many strata
and the tuples are Zariski dense in the space of directions. Thus
one such matrix has rank $k$, so $l\ge k$. Dominance gives $l\le k$.
This argument works on either side and proves equality of the largest
codimensions. If this codimension is zero both varieties map to $b$,
and the conclusion follows by taking $\psi=\tau$.

\smallskip\noindent
\emph{Step 2. The residue.}
Take $Z$ as above for $D=A$ of largest codimension $k$ on $S$.
Its image $A'$ on $T$ also has codimension $k$. Both maps of
strata are generically finite. In \eqref{slc:monomial} for either
map, the logarithmic Jacobian modulo the maximal ideal has the form
$$
                  \begin{pmatrix}E&*\\0&J\end{pmatrix},
$$
where $E=(e_{ij})$ and $J$ is the tangential Jacobian.
Its determinant is nonzero because the pulled-back log form has
unit coefficient. Thus $\det E\ne0$, and the residue of a pulled-back
form is the pullback of the residue multiplied by $(\det E)^m$.

For a birational map the matrix is unimodular and the map of strata
is birational. Indeed, give the $z_j$ positive rationally independent
monomial weights. In a regular local ring $R$ with parameters $t_i$
of rationally independent values we have
\begin{equation*}
       v(\operatorname{Frac}(R)^*)=\sum_i\Z v(t_i),\qquad
       \kappa(v)=\kappa(R).
\end{equation*}
A sufficiently long expansion modulo a power of the maximal ideal
has a unique term of least value. In a quotient of value zero the
leading exponents coincide and the residue is the coefficient ratio.
By \eqref{slc:monomial} the $x_i$ also have independent values.
For the same function field the two value groups and residue fields
coincide, proving both claims.

In particular $Z\to A$ is birational. Composing its inverse with
$Z\to A'$ and taking residues in $q^*\theta_T=c\,p^*\theta_S$ proves
the formula with $e=|\det E|$ for $q$. In the birational case
\eqref{slc:residue-divisor} proves crepancy.
\end{proof}

\begin{lemma}\label{lem:central-residue-character}
Let $\pi:(Y,\Delta)\to(S,s)$ be a contraction,
where $S$ is a point or a smooth pointed curve, and
$(Y,\Delta)$ is an effective dlt pair which is not klt. In the
curve case assume $\Supp\pi^*s\subset\lfloor\Delta\rfloor$.
Suppose an even
integer $a>0$ and a rational $a$-canonical form $\Theta$
satisfy $\Div\Theta=-a\Delta$ near $\pi^{-1}(s)$.
Let $\tau:Y\dashrightarrow Y$ be a birational selfmap covering an automorphism of
$(S,s)$, with $\tau^*\Theta=c\Theta$, $c\in\C^*$.
Then there is a minimal stratum $A\subset\pi^{-1}(s)$, of maximal
codimension among the lc centres in this fibre, and a B-birational selfmap $h$
of the effective klt adjoint pair $(A,\Delta_A)$, such that
$$
 \Div_A\Theta_A=-a\Delta_A,\qquad h^*\Theta_A=c\Theta_A.
$$
Here $\Theta_A$ is the degree-$a$ residue of $\Theta$.
\end{lemma}
\begin{proof}
Apply Lemma~\ref{slc:birational-residue} to $\tau$ with the given
base and form. We obtain minimal strata $A,A'$ and
$\psi:A\dashrightarrow A'$ with $\psi^*\Theta_{A'}=c\Theta_A$.
Near $s$, $\Theta$ trivializes $\omega_Y^{[a]}(a\Delta)$, so the relative
comparison \cite[Definition~13 and Proposition~14]{KollarSources}
gives $\alpha:A\dashrightarrow A'$ with $\alpha^*\Theta_{A'}=\Theta_A$.
Take $h=\alpha^{-1}\psi$. Adjunction on the projective minimal stratum
gives the klt pair and divisor.
\end{proof}
If $\Div\xi=-\Delta$ in degree one, an ordering of the boundary
components defines a residue $\eta_A$. Applying adjunction to an
even power gives $\Div_A\eta_A=-\Delta_A$. Since $\Delta_A$ is
integral and the adjoint pair is effective klt, $\Delta_A=0$.
Hence $K_A$ is principal and $A$ is canonical. The square
$\eta_A^{\otimes2}$ is independent of the ordering.

\subsection{A dlt model over a curve}

We follow Fujino and Gongyo \cite[Section~4]{FG}
with the exceptional divisors treated as in
\cite[Lemmas~2.18 and~2.19]{Hu20}. We allow multiple fibres.

\begin{lemma}\label{lem:semistable-threshold-model}
Let $C$ be a smooth complex curve and $\Sigma\subset C$ a finite set.
Let $(V,B_V)$ be a geometrically integral normal projective pair
over $\C(C)$, geometrically lc with $B_V\ge0$. Suppose that
$\Div_V\phi=-mB_V$ for a rational $m$-canonical form $\phi$ on $V$.
Tensor $\phi$ with a nonzero rational $m$-canonical form on $C$
to get an absolute form $\Omega$. Then there is a contraction $f:N\to C$
with generic fibre birational to $V$ and a horizontal boundary $H_N$
such that, writing $T_N=\sum_{P\in\Sigma}(f^*P)_{\rm red}$, we have
$$
 (N,H_N+T_N)\ \text{ $\Q$-factorial dlt},\qquad
 \tfrac1m\Div_N\Omega+H_N+T_N=f^*D
$$
for a $\Q$-divisor $D$ on $C$. For a parameter $u$ at $P\in\Sigma$,
\begin{equation}\label{eq:threshold-model}
 \coeff_P D=\min_{E\mapsto P}
       \frac{\ord_E\Omega/m+1}{\ord_E u},
\end{equation}
where $E$ runs through the divisorial valuations over $P$.
The map from a given crepant dlt modification of $(V,B_V)$ to
$N_\eta$ can be taken to be an isomorphism at the generic point
of any given stratum.
\end{lemma}

\begin{proof}
Spread out the dlt modification over an open subset of $C$.
Take a projective resolution $g:W\to C$ preserving the generic
points of the horizontal strata. We may assume that the horizontal
support of $\Div_W\Omega$ and the marked fibres have simple normal
crossings together. Let $H$ be the positive part of the horizontal
part of $-\Div_W\Omega/m$. Its coefficients are at most one. Set
$$
 T=\sum_{P\in\Sigma}(g^*P)_{\rm red},\qquad
 A=\tfrac1m\Div_W\Omega+H+T .
$$
For $g^*P=\sum_i n_i F_i$ set
$$
 d_P=\min_i\frac{\coeff_{F_i} A}{n_i},\qquad
 D=\sum_{P\in C}d_P P,\qquad E=A-g^*D.
$$
Only finitely many $d_P$ are nonzero. The horizontal part $E^h$ is
effective and exceptional on the generic fibre over $V$ since
$B_V\ge0$. The vertical part $E^v$ is effective and omits a component
of each fibre, so it is very exceptional over $C$.

Since $K_W+H+T\sim_{\Q,C}E\ge0$, a minimal model over $C$ exists by
GMM. We run a $(K_W+H+T)$-MMP over $C$ with ample scaling
\cite[Corollary~1.2 and Theorem~1.9(ii),(iii)]{BirFlip}.
In an infinite sequence, (ii) excludes a positive scaling limit
and (iii) excludes a zero limit since all scaling numbers are positive.
On the final model $f:N\to C$, the adjoint is nef over $C$, hence
semiample over $C$ by GMM.

For sufficiently divisible $k>0$ we have
$$
            g_*\cO_W(kE)=\cO_C .
$$
A local section is a rational function from $C$, since $E^h$
is exceptional over the normal variety $V$. Such a function has
no pole at any $P$, because some component of $g^*P$ is absent from $E$.
The MMP preserves these direct images for the transforms of $kE$.
On $N$ a multiple of the transform is generated over $C$
by its defining section, so the transform is zero.
The generic point of each marked horizontal stratum is outside
$\Supp E$ by normal crossings. All steps are isomorphisms there,
since the negative curves are in the support of the transform of $E$.
Pushing forward $A=g^*D+E$ proves the divisor equality. For any
valuation over a marked point,
$$
 \ord_E\Omega/m+1=d_P\ord_E u+a(E,N,H_N+T_N).
$$
The log discrepancy is nonnegative and vanishes on each component
of $f^*P$. This proves \eqref{eq:threshold-model}.
\end{proof}

If $\Div_W\Omega/m+B_W=g^*D_C$, the marked coefficient is
$\coeff_P D_C+t_P$, where $t_P$ is the sub-lc threshold of $g^*P$.
The number $t_P$ can be negative. If the marked fibres on $W$ are
reduced, so are those on $N$. No step extracts a prime divisor, and
the Cartier fibres on the Cohen--Macaulay variety $N$ have no embedded
components.

The same proof works near the generic point of a prime divisor on
a smooth base. After resolving, discard from the base the images of
vertical components mapping into codimension at least two. The
minimum defining $d_P$ then runs through the components dominating $P$.

\subsection{The inertia character of a central residue}
\label{sec:relative-cbf}\label{subsec:relative-residue-denominators}

A minimal source of an effective lc log Calabi--Yau pair is the adjoint
pair on a minimal lc centre of a crepant dlt model. We choose one of
smallest dimension. In the klt case, we take the pair itself. For a
fibration, we apply this convention to its geometric generic pair.

Keep the notation of Lemma~\ref{lem:semistable-threshold-model}.
For a closed point $P\in C$ and a uniformizer $u$, take
$$
 \Omega=\phi\otimes(du/u)^{\otimes m},\qquad
 w_u(\phi)=\min_{E\mapsto P}\frac{\ord_E\Omega/m+1}{\ord_E u}.
$$
We follow J.~Liu's inertia argument for finite quotients
\cite[\S6]{Liu}. Taking a root of $u$ clears the denominator of
the weight before we take residues.

\begin{proposition}\label{prop:inertia-weight}
Suppose an automorphism of $(C,P)$ of order $e$ sends $u$ to
$\zeta_e u$ for a primitive $e$-th root of unity $\zeta_e$, and
admits a birational lift preserving $\phi$. Suppose a minimal source
of the geometric generic pair is of dimension at most $c$.
Let $a=\lcm(m,2)$. For $0\le j\le c$ let $L(j,a)$ annihilate the
characters on degree-$a$ log generators of projective effective klt
pairs of dimension $j$ under B-birational selfmaps. Then
\begin{equation}\label{eq:rescbf-inertia}
 \frac{a w_u(\phi)}{e}\lcm_{0\le j\le c}L(j,a)\in\Z .
\end{equation}
For $m=1$, the Hodge rank bounds $B_j$ for $1\le j\le c$ alone give
$Q_c w_u(\phi)/e\in\Z$.
\end{proposition}

\begin{proof}
Write $w=w_u(\phi)$ and choose $\ell>0$ with $\ell w\in\Z$.
Adjoin $v$ with $v^\ell=u$. There is just one point over $P$.
Choose a primitive $e\ell$-th root $\lambda$ with
$\lambda^\ell=\zeta_e$. Such a root exists since a residue class prime
to $e$ has a representative prime to $e\ell$ by the Chinese remainder theorem.
The lift and $v\mapsto\lambda v$ define a birational map $\gamma$
after base change, since $V$ is geometrically integral.

Let $\Omega'$ be the pullback of $\Omega$. If a valuation $E'$
restricts to $r\ord_E$, then
$$
 \ord_{E'}\Omega'/m+1=r(\ord_E\Omega/m+1),\qquad
 \ell\ord_{E'}v=r\ord_E u.
$$
Each $E$ has an extension, so the new weight is $\ell w$.
Lemma~\ref{lem:semistable-threshold-model} yields a dlt model with
boundary $\Gamma$ containing the reduced central fibre. Near this
fibre
$$
 \Xi=v^{-a\ell w}(\Omega')^{\otimes a/m},\qquad
 \Div\Xi=-a\Gamma,\qquad \gamma^*\Xi=\lambda^{-a\ell w}\Xi .
$$
By Lemma~\ref{lem:central-residue-character} the multiplier occurs
on a minimal central stratum $A$ of smallest dimension $j$.

If the geometric generic pair is klt, $j\le\dim V\le c$.
Otherwise on a generic dlt modification take a stratum whose geometric components
have minimal dimension. This dimension is independent of the
modification by Lemma~\ref{slc:birational-residue} after taking an
even power. In constructing the model we keep the generic point of
this stratum. Its closure is a horizontal lc centre of dimension at
most $c+1$. By properness it intersects the
central fibre, and the intersection is a union of lc centres of
dimension at most $c$. Hence $j\le c$ in both cases, and $e\ell\mid a\ell wL(j,a)$, proving
\eqref{eq:rescbf-inertia}.

For $m=1$, the form $v^{-\ell w}\Omega'$ has divisor $-\Gamma$.
By adjunction in degree one after Lemma~\ref{lem:central-residue-character},
$A$ is canonical with $K_A\sim0$, and the residue of $\Xi$ is
$\eta_A^{\otimes2}$. If $j>0$ the character on $\eta_A$ is killed by
$a_j$ by Lemma~\ref{ch:eigenvalue} on a resolution. On its square we can thus take
$L_j=a_j/\gcd(a_j,2)$ and for $j=0$ take $L_0=1$. Now
$2\lcm_{0\le j\le c}L_j=Q_c$.
\end{proof}

Let $f:X\to Z$ be a contraction of relative dimension $d$ and
$B$ a $\Q$-divisor on $X$. Assume that the geometric generic pair
is effective lc. We allow negative vertical coefficients.
Fix a $\Q$-Cartier divisor $D_Z$ on $Z$ and a presentation
\begin{equation}\label{eq:logcbf-lc-presentation}
 K_X+B+\frac1m\Div\psi=f^*D_Z,\qquad m\in\Z_{>0},\quad\psi\in\C(X)^* .
\end{equation}
Let $\theta$ and $\eta$ be rational canonical forms with
$K_X=\Div\theta$ and $K_Z=\Div\eta$. We write $M_Z=D_Z-K_Z-B_Z$,
where $B_Z$ is the discriminant.
On higher models and generically finite covers of the base we use the
divisor of the pullback of $\eta$, including the ramification divisor.
Let $\bM_f$ be the moduli b-divisor for this presentation and
$a=\lcm(m,2)$. If $Z$ is a point, then $\bM_f=0$. If $d=0$,
then $f$ is birational. Writing $\theta=b f^*\eta$ for
$b\in\C(X)^*=\C(Z)^*$, we have $m\bM_f=\overline{\Div(b^m\psi)}$.

\emph{Choosing the presentation.}
Suppose $K_X+B\sim_\Q f^*D_0$ and $m$ is a principal degree on the
geometric generic fibre. Invertibility descends and base change for
sections gives a degree-$m$ log generator over $\C(Z)$. Tensoring
with the pullback of $\eta^{\otimes m}$, we obtain a form
$\theta^{\otimes m}\psi$ on $X$.

Let $q>0$ satisfy $q(K_X+B-f^*D_0)=\Div g$. The function
$g^m\psi^q$ has zero divisor on the proper normal generic fibre,
so $g^m\psi^q=f^*h$ for some $h\in\C(Z)^*$. Hence
\eqref{eq:logcbf-lc-presentation} holds with
$D_Z=D_0+(qm)^{-1}\Div h$. Multiplying the generic generator by
$b\in\C(Z)^*$ adds $m^{-1}\overline{\Div b}$ to $\bM_f$.

\emph{Reduction to a curve.}
Suppose $d,\dim Z>0$. The effective lc geometric generic pair
satisfies the rank-one condition. Let $W$ be a smooth determination
of $\bM_f$ \cite[Definition~3.2, Theorem~3.6 and Remark~3.9]{FG}
and $P$ a prime divisor on $W$. We can assume $\ord_P\eta=0$.
Indeed, multiplying $\eta$ and $\theta$ by the same function from
the base changes $K_W$ and the pullback of $D_Z$ by the same
principal divisor.

On a log resolution, a general curve $C$ transverse to $P$ at a
general point $0$ preserves the discrepancies and fibre multiplicities
computing the sub-lc threshold $t$ over $P$. For
Proposition~\ref{prop:inertia-weight} we take the generic fibre of
the original family over $C$. It is geometrically lc with effective
boundary.

Dividing $\theta^{\otimes m}\psi$ by the transverse differentials
in degree $m$ leaves $\phi\otimes(du)^{\otimes m}$ for a parameter
$u$ at $0$. Let $\alpha=\coeff_0 D_C$ for the base divisor $D_C$.
The minimum in \eqref{eq:threshold-model} is $\alpha+t$.
Replacing $du$ by $du/u$ lowers the order along $E$ by $m\ord_E u$
and each quotient by one. Since $\ord_P\eta=0$ and the discriminant
coefficient is $1-t$, we have
$$
 w_u(\phi)=\alpha-1+t=\coeff_P M_W .
$$
\begin{lemma}\label{lem:principal-one-moduli}
In \eqref{eq:logcbf-lc-presentation} suppose $m=1$. If the rank bounds
$B_s$ hold for $1\le s\le d$, then $Q_d\bM_f$ is b-Cartier.
For $d=0$ the denominator is one.
\end{lemma}
\begin{proof}
For $d,\dim Z>0$ use Proposition~\ref{prop:inertia-weight}
with $e=1$ and $c=d$ at each prime of $W$. Since $W$ is smooth,
$Q_dM_W$ is Cartier.
\end{proof}

\begin{proof}[Proof of Theorem~\dimthm{thm:ind-cbf}{n}\textup{(i)}]
For $d=0$ the contraction is birational and $p_0\bM_f$ is principal
by \eqref{eq:logcbf-lc-presentation}. We can absorb the principal term
in the divisor on $Z$ and take a presentation of degree one.
Suppose $d>0$ and assume Theorem~\dimthm{thm:ind-rank}{s}\textup{(ii)} for
$1\le s\le d<n$. By the index bound in dimension $d$, we can take
$m=a_d$ in \eqref{eq:logcbf-lc-presentation}. We write the given
presentation as
$$
 K_X+\frac1{p_0}\Div\psi_0=f^*D_0 .
$$
Take also a presentation $\psi_r,D_r$ in the least principal degree
$r\mid p_0$. The two generators differ by
$\psi_0/\psi_r^{p_0/r}=f^*b$ for $b\in k(Z)^*$. Thus
$D_0-D_r=p_0^{-1}\Div b$.

On the normalization $\pi:U\to X$ in $t^r=\psi_r$, the generic cover
is geometrically integral by minimality of $r$, as in
Lemma~\ref{lem:hi-index-cover}. Hence $h=f\pi$ is a contraction.
Over the generic fibre $\pi$ is quasi-\'etale. For the crepant
boundary $\Delta_U$ we have $K_U+\Delta_U+\Div t=h^*D_r$.
Finite crepant pullback multiplies the discrepancy and the fibre
multiplicity of each valuation by the same ramification index.
The two fibrations thus have the same discriminant and moduli
divisors for $D_r$. By
Lemma~\ref{lem:principal-one-moduli}, $Q_d\bM_r$ is b-Cartier.
Since $\bM_0-\bM_r=p_0^{-1}\overline{\Div b}$,
$\lcm(p_0,Q_d)$ works.
\end{proof}


\subsection{Moduli denominators and log discrepancies}\label{sec:comparison-bases}
We use the moduli denominator to control discrepancies and then bound
the bases, following \cite[Proposition~4.5]{OAIitaka} and
\cite[Proposition~2.4]{OAIndex}.
\begin{lemma}\label{lem:cb-cartier-discrepancy}
Let $(Z,B,\bM)$ be a klt g-pair.
Suppose that $p\bM$ is b-Cartier and
$p(K_Z+B+M_Z)$ is Cartier, for an integer $p>0$.
Then the pair is generalized $1/p$-lc.
\end{lemma}
\begin{proof}
On a smooth determination $u:W\to Z$ containing the valuation divisor $E$,
$pB_W=p\bigl(u^*(K_Z+B+M_Z)-K_W-M_W\bigr)$ is integral.
Thus $p\,a(E,Z,B,\bM)=p-p\coeff_EB_W$ is a positive integer.
\end{proof}

\begin{lemma}\label{lem:cb-discriminant-set}
Let $f:(X,B)\to Z$ be a contraction from a projective lc pair with
$B\ge0$. Consider a presentation as in \eqref{eq:logcbf-lc-presentation}
and write $D_Z=K_Z+B_Z+M_Z$. Let $p$ be a positive multiple of $m$ such that $pM_Z$ is integral.
For a prime divisor $P$ on $Z$, take any component $E$ of $f^*P$
dominating $P$, with multiplicity $e$, and set $\beta=\coeff_E B$.
Let $t=1-\coeff_P B_Z$. Then $0\le et\le1-\beta$ and
$j=p(1-\beta-et)\in\{0,\ldots,p\}$. In particular,
\begin{equation}\label{eq:liv-bounded-source-discriminant}
 \coeff_P B_Z=1-\frac{1-\beta-j/p}{e}.
\end{equation}

If for each $P$ one can take $E$ with $\beta$ in a fixed rational
DCC set $\Phi\subset[0,1]$, then the coefficients of $B_Z$ belong
to a rational DCC set depending only on $p$ and $\Phi$. If $(X,B)$
is klt and one can take $\beta=0$ for each $P$, this set can be taken
to be
$$
 \Phi_p=\{1-q/(pe):e\in\Z_{>0},\ q\in\{1,\ldots,p\}\}.
$$
\end{lemma}

\begin{proof}
Let $\alpha=\coeff_P D_Z$. Comparing coefficients at $E$ in
\eqref{eq:logcbf-lc-presentation} gives $p(e\alpha-\beta)\in\Z$.
Since $\alpha=\coeff_P K_Z+1-t+\coeff_P M_Z$ and $pM_Z$ is integral,
we have $p(et+\beta)\in\Z$. Log canonicity implies $t\ge0$.
At the threshold the coefficient of $E$ is $\beta+et\le1$, proving
\eqref{eq:liv-bounded-source-discriminant}.

In a strictly decreasing sequence of coefficients in
\eqref{eq:liv-bounded-source-discriminant}, the fractions on the right
strictly increase. Their numerators are at most one, so the
denominators $e$ are bounded. On a subsequence with $e$ and $j$ fixed,
the coefficients $\beta$ would strictly decrease in $\Phi$.
In the klt case with $\beta=0$, we have $t>0$ and
$q=pet\in\{1,\ldots,p\}$, as claimed.
\end{proof}

\begin{proof}[Proof of Theorem~\dimthm{thm:ind-cbf}{n}\textup{(ii)}]
For $b=1$ take $(\widehat Y,H)=(\PP^1,\cO(1))$. Suppose $b\ge2$,
so $d=n-b\le n-2$, and assume Theorem~\dimthm{thm:ind-rank}{s}\textup{(ii)}
for $1\le s\le n-2$. The presentation $K_V+\Div\psi=h^*0$ gives
\begin{equation}\label{eq:cb-principal-adjoint}
 K_Y+B_Y+M_Y=0.
\end{equation}
By Lemma~\ref{lem:principal-one-moduli} and
\cite[Theorem~0.2]{AmbroBoundary}, $p\bM$ is b-Cartier
and b-nef for $p=Q_{n-2}$. The discriminant is effective and the
generalized log discrepancies are positive, being thresholds on the
klt total space. By Lemma~\ref{lem:cb-cartier-discrepancy} the base
is generalized $1/p$-lc.

Since $Y$ is rationally connected, by \eqref{eq:cb-principal-adjoint}
and \cite[Theorem~1.7]{BirBeyond} there is a normal projective model
$\widehat Y$ from a bounded family, isomorphic to $Y$ in codimension
one. In a bounded embedding the Hilbert
polynomial bounds $H^b$ and the genus of a general complete intersection
curve $C$ of $b-1$ hyperplanes. Since $C$ avoids the singular locus,
$K_{\widehat Y}H^{b-1}=2g(C)-2-(b-1)H^b$.
\end{proof}


\section{Uniform Hodge ranks and Iitaka fibrations}\label{sec:global-rank}
\label{sec:hodge-rank}
We deduce Theorem~\dimthm{thm:ind-rank}{n}\textup{(i)} from
Theorem~\dimthm{thm:ind-cbf}{n}\textup{(ii)}. We use the
comparison base and the section count of \cite[Section~5]{OAIndex}.
The fibration in Lemma~\ref{lem:hr-low-orders} allows us to work
with a single contraction.

\subsection{A base of maximal dimension}

Let $T$ be a projective $\Q$-factorial terminal variety of dimension
$n$ with $K_T\equiv0$. By abundance $K_T\sim_\Q0$. Among contractions
$$
              h:T'\longrightarrow Y,\qquad \dim Y<n,
$$
where $T'$ is projective, $\Q$-factorial and terminal and
$T\dashrightarrow T'$ is small and crepant, take one with
$b=\dim Y$ maximal. We allow $Y$ to be a point.

\begin{lemma}\label{lem:hr-realization}
If $T\dashrightarrow M$ is a rational fibration whose
very general fibre is not of general type, then $\dim M\le b$.
\end{lemma}

\begin{proof}
We may assume that $M$ is smooth projective and $\dim M>0$.
Let $J$ be the closure on $T$ of the pullback of a general
hyperplane $H_M$ of $M$. On a resolution
$p:\widetilde T\to T$ of the map, with $g:\widetilde T\to M$, we have
$$
 p^*J=g^*H_M+E_M,\qquad E_M\ge0\ \text{exceptional over }T .
$$
Indeed, $H_M$ avoids the generic images of the exceptional divisors.
Write $K_{\widetilde T}=p^*K_T+R$. Since $T$ is terminal, $R\ge\delta E_M$
for some $\delta>0$. If $J$ were big, its pullback would restrict
to a big divisor on a very general smooth fibre $F$ of $g$. But
$$
       K_F\sim_\Q K_{\widetilde T}|_F
       \ \sim_\Q\ \delta p^*J|_F+(R-\delta E_M)|_F ,
$$
so $F$ would be of general type. Thus $\dim M\le\kappa(T,J)<n$,
where the first inequality follows from the hyperplane sections.

For sufficiently small rational $\varepsilon>0$, the klt pair
$(T,\varepsilon J)$ has a minimal model by GMM. An MMP with ample
scaling terminates by \cite[Theorem~1.9(ii),(iii)]{BirFlip}.
On the final $\Q$-factorial model the adjoint is nef, hence semiample
by GMM. Any divisor contracted by the MMP
would be a fixed component of $|mJ|$ for sufficiently divisible
$m$, whereas $J$ moves without fixed components. The map is small
and crepant for $K_T$, so the new variety is terminal. The semiample divisor
defines a contraction with base of dimension $\kappa(T,J)$.
Maximality gives $\kappa(T,J)\le b$.
\end{proof}

Suppose $b>0$ and write $s=n-b$. We take $T$ as in
Theorem~\dimthm{thm:ind-rank}{n}\textup{(i)}, so in particular
$K_T\sim0$. A smooth resolution of $Y$ is rationally connected. By
Theorem~\dimthm{thm:ind-cbf}{n}\textup{(ii)}, there are a normal
projective variety $\widehat Y$ isomorphic to $Y$ in codimension
one and a very ample Cartier divisor $H$ on $\widehat Y$ with
$$
             H^b\le N_0,\qquad |K_{\widehat Y}H^{b-1}|\le N_0 .
$$

Let $E_0$ be the sum of the prime divisors on $T'$ mapping into
codimension at least two in $Y$. There are finitely many, since
they are components of the locus where the fibre dimension exceeds
$s$. For small rational $\varepsilon>0$ the pair
$(T',\varepsilon E_0)$ is klt and
$K_{T'}+\varepsilon E_0\sim_\Q\varepsilon E_0$.
Since $E_0$ is very exceptional over $Y$,
\cite[Theorem~3.4]{BirFlip} contracts $E_0$ by an MMP over $Y$.
Every step is crepant for $K_{T'}$. The final model $h:X\to Y$ is
$\Q$-factorial and canonical with $K_X\sim0$. Each prime
divisor on $X$ dominates $Y$ or a prime divisor on $Y$.

\subsection{A big divisor for the section count}

For an $\R$-divisor $L$ on $\widehat Y$, write $h^*L$ for the
closure of the pullback over the common smooth open subset of $Y$
and $\widehat Y$ with complements of codimension at least two.
The last property of $h$ makes this independent of the open subset.
Represent $H$ by a general hyperplane and set $A=h^*H$. For a big
$\R$-divisor $D$ on $X$ write
$$
 \rho_H(D)=\sup\{LH^{b-1}:D-h^*L\ \text{is pseudo-effective}\}.
$$
We use the bigness of $D-A$ to construct sections with high vanishing
order and the bound on $\rho_H(D)$ to control the poles of the
determinants in Lemma~\ref{lem:hr-count}.

\begin{lemma}\label{lem:hr-calibration}
Let $X$ and $A=h^*H$ be as in the construction of the comparison base.
Then there is a big $\Q$-divisor $D$ on $X$ with
\begin{equation}\label{eq:hr-calibrated}
 1<\vol(D)<2,\qquad D-A\ \text{big},\qquad
 \rho_H(D)\le 2m_{\rm bir}(n)N_0+1 .
\end{equation}
\end{lemma}

\begin{proof}
Take a very ample Cartier divisor $Q$ on $X$. We first show that
$\rho_H(Q)$ is finite and attained. Let $d>0$ be the degree of
$Q^s$ on a general fibre and regard $R=h_*(Q^{s+1})/d$ as a divisor
class on $\widehat Y$. If $Q-h^*L$ is pseudo-effective, then
$(1+\delta)Q-h^*L$ is big for every $\delta>0$. Intersect an
effective representative with $s$ general members of $|Q|$ and
push down. By the projection formula,
$$
            (1+\delta)R-L\sim_\R B_\delta\ge0 .
$$
For a finite linear projection $\pi:\widehat Y\to\PP^b$ defined by
$H$, we have
$$
 B_\delta\le\pi^*\pi_*B_\delta
      \sim_\R(B_\delta H^{b-1})H .
$$
The inequality follows by comparing coefficients at prime divisors.
Pulling back and letting $\delta$ tend to zero shows that
$$
 LH^{b-1}\le RH^{b-1},\qquad
 h^*(R-L),\quad ((R-L)H^{b-1})A-h^*(R-L)
       \quad\text{are pseudo-effective}.
$$
Along a sequence approaching the supremum the classes $[h^*L]$
are bounded, since the closed pseudo-effective cone contains no line.
The pairs $([h^*L],LH^{b-1})$ form a linear subspace of
$N^1(X)_{\R}\times\R$ as $L$ varies, hence a closed subset.
A convergent subsequence now gives a maximizer $L_*$.

Let $D_0=Q-h^*L_*$ and $m=m_{\rm bir}(n)$. For each prime $P$ in
$\Supp L_*$ the sheaves $\cO_{\widehat Y}(\pm P)\otimes\cO_{\widehat Y}(lH)$
are globally generated for $l\gg0$. Hence $lH\pm P$ have effective
representatives, and $H+B$ is $\R$-linearly equivalent to an effective
divisor for $B$ supported on $\Supp L_*$ with sufficiently small coefficients.

By simultaneous approximation of the coefficients of $L_*$, take
an integer $k>0$ and a Weil divisor $J$ supported on
$\Supp L_*$ such that $R'=kL_*-J$ has sufficiently small coefficients
and $|R'H^{b-1}|<1/(2m)$. For $0<\delta\ll1$ we have
$$
 \begin{aligned}
 N&=A+kQ-h^*J\\
  &=\delta Q+(k-\delta)D_0+h^*(H+R'-\delta L_*).
 \end{aligned}
$$
The last summand is $\R$-linearly equivalent to an effective divisor
and $D_0$ is pseudo-effective. Thus $N$ is big. Since $h^*J$ has
integer coefficients, so does $N$. Hence
$\vol(N)\ge m^{-n}$ by Proposition~\ref{prop:volume-gap}.

For $D(t)=A+tN$ we have $\vol(D(0))=0$, since $A$ restricts
trivially to a general fibre, and
$$
 \vol(D(2m-1))\ge (2m-1)^n\vol(N)>1.
$$
By continuity take $t\in\Q$ with $0<t<2m-1$ and
$1<\vol(D(t))<2$. Then $D(t)-A=tN$ is big. Since
$L_*H^{b-1}=\rho_H(Q)$, we obtain
$$
 \begin{aligned}
 \rho_H(D(t))&=(1+t)H^b+t(k\rho_H(Q)-JH^{b-1})\\
             &=(1+t)H^b+tR'H^{b-1}\le 2mN_0+1 .
 \end{aligned}
$$
\end{proof}

\subsection{Counting sections over the function field}

Let $D$ be as in Lemma~\ref{lem:hr-calibration}. Take the ample
model $V$ of $D$ by applying \cite[Theorem~1.2]{BCHM} to
$(X,\varepsilon D')$ for an effective $D'\sim_\Q D$ and small
rational $\varepsilon>0$. The canonical generator has divisor zero
on $V$, so $V$ is canonical with $K_V\sim0$. On a common resolution
$p:W\to X$, $q:W\to V$ we have
\begin{equation}\label{eq:hr-ample-model}
 p^*D\sim_\Q q^*P+E,\qquad P\ \text{ample},\qquad
 E\ge0\ \text{$q$-exceptional},\qquad P^n=\vol(D).
\end{equation}
In divisible degrees multiplication by the section of $mE$
gives an isomorphism of the spaces of sections.

Let $F$ be the closure on $V$ of a very general fibre of
$V\dashrightarrow Y$. Write $\gamma=\gamma(P|_F;F)$.

\begin{lemma}\label{lem:hr-count}
Let $D$ satisfy \eqref{eq:hr-calibrated} and let $P$ be as in
\eqref{eq:hr-ample-model}. Set $C=\rho_H(D)+N_0\gamma$. Then
$$
       \vol(D)\le 2^{b+1}\binom ns C^b\,P^s\cdot F .
$$
\end{lemma}

\begin{proof}
\emph{Step 1. Sections over the generic point.}
For a sufficiently large divisible $m$ let
$V_m=H^0(X,mD)\subset\C(X)$ and $K=\C(Y)$. Write $r_m=\dim_K KV_m$.
On a dense open subset of $Y$, cohomology and base change and
constancy of rank show that the restriction of $V_m$ to a fibre
has rank $r_m$. By \eqref{eq:hr-ample-model}, on the common model
these sections restrict to a subsystem of $|m(P|_F)|$ times the
fixed section of $mE$, a unit at a very general point of the
fibre. We only use the upper bound
$$
                 r_m\le h^0(F,mP|_F),
$$
and the fact that jets of order $k=\lfloor m\gamma\rfloor$ at
such a point separate the restrictions by definition of $\gamma$.

To compare $K$-ranks and complex dimensions, let $U\subset V_m$ maximize
$\lambda=\dim_\C U/d$ among nonzero complex subspaces, where
$d=\dim_K KU$. Then $\dim_\C V_m\le\lambda r_m$ and
$\dim_\C U_l\le\lambda\dim_K KU_l$ for the kernel $U_l$ of jet
evaluation in Step~3. Let $s_1,\ldots,s_d$ in $U$ be a $K$-basis
of $KU$. For a tuple $I$ of $d$ elements
of $U$, let $f_I\in K$ be the determinant of their coordinates
in this basis. These functions include $1$ and span a
finite-dimensional complex vector space by multilinearity. Denote by
$B_m\ge0$ the divisor on $\widehat Y$ whose coefficient at each
prime is the largest pole order among them.

\smallskip\noindent
\emph{Step 2. The poles of the determinants.}
We show that
\begin{equation}\label{eq:hr-pole-bound}
                     B_mH^{b-1}\le dmC .
\end{equation}
Work on the smooth locus of $X$ over the common smooth open
subset of the bases. This includes all codimension-one points of $X$. For a local generator $\omega$ of $\omega_{\widehat Y}$
consider the derivation
$$
 u\longmapsto (h^*\omega\wedge du)\otimes h^*(\omega^{-1})
        \quad\text{with values in}\quad
 \mathcal B=\Omega_X^{b+1}\otimes\cO_X(-h^*K_{\widehat Y}).
$$
In the first factor we pull back a differential form, in the
second the dual generator of a line bundle. Thus there is no
division by the zeros of the differential along multiple fibres.
The derivation kills $K$, and its components span the vertical
tangent space wherever $h$ is smooth.

Trivialize $\cO_X(mD)$ and $\mathcal B$ locally and take the row
$(s_1,\ldots,s_d)$ and its derivatives of order at most $k$,
iterating components of this derivation. By Step~1 the matrix has
rank $d$ at the generic point. Choose $d$ rows giving a nonzero
determinant with the least total order $j\le kd$. Taking all
components for these row orders gives a nonzero section
$$
       \mathcal W\ \text{of}\quad
       \mathcal B^{\otimes j}\otimes\cO_X(dmD).
$$
Indeed, each term obtained by differentiating a transition
function contains a determinant of smaller total order, hence
vanishes. The remaining terms transform by the tensor product
of the transition matrices. Changing the columns to the tuple
$I$ replaces $\mathcal W$ by $f_I\mathcal W$, since the entries
of the change of columns belong to $K$.

Let $Q$ be a prime on $X$ dominating a prime $Q_0$ on the base.
Take $f_I$ with maximal pole order at $Q_0$. Regularity of
$f_I\mathcal W$ implies
$\ord_Q\mathcal W\ge\operatorname{mult}_Q h^*B_m$, including the
multiplicity of the fibre. Horizontal primes contribute nothing
to $h^*B_m$. We obtain a nonzero map in codimension one
$$
 \cO_X\bigl(h^*(B_m+jK_{\widehat Y})-dmD\bigr)
             \longrightarrow (\Omega_X^1)^{\otimes (b+1)j}.
$$
On a smooth projective resolution $Z\to X$, saturate the generic
image in the corresponding tensor power. For $j>0$ the quotient
has pseudo-effective determinant by
Theorem~\ref{thm:cotangent-quotients}, since $K_Z$ is effective.
The determinant of the tensor power is exceptional over $X$.
Taking determinants and pushing down to the $\Q$-factorial variety
$X$, we see that
$$
                dmD-h^*(B_m+jK_{\widehat Y})
                  \quad\text{is pseudo-effective}.
$$
Indeed, if $L$ is the saturation and $\mathcal Q$ the quotient,
then $[L]$ pushes down to
$h^*(B_m+jK_{\widehat Y})-dmD$ plus an effective divisor.
Thus $dmD-h^*(B_m+jK_{\widehat Y})$ is the sum of this effective
divisor and the pushforward of $\det\mathcal Q$. The latter is
pseudo-effective by pushing down effective approximations, since
on $N^1$ pushforward kills exceptional classes and is inverse to
pullback on the complementary subspace. For $j=0$ use the map
directly. The definition of $\rho_H$, the bound
$|K_{\widehat Y}H^{b-1}|\le N_0$ and $j\le dm\gamma$ prove
\eqref{eq:hr-pole-bound}.

\smallskip\noindent
\emph{Step 3. Counting at one point of the base.}
At a general smooth point $y\in\widehat Y$ outside $B_m$ all
coordinates of elements of $U$ are regular, by replacing one
basis vector at a time. Let $U_l$ consist of the elements whose
coordinates vanish at $y$ to order at least $l=\lfloor 2mC\rfloor+1$.
Write $d_l=\dim_K KU_l$. Complete $d_l$ independent elements of
$U_l$ to a $K$-basis of $KU$ using elements of $U$. The corresponding
nonzero $f_I$ vanishes to order at least $ld_l$. Intersecting the
effective divisor $B_m+\Div f_I$ with $b-1$ general hyperplanes
through $y$, we get
$$
              ld_l\le B_mH^{b-1}\le dmC,\qquad d_l<d/2.
$$
By the jet count at $y$ and maximality of $\lambda$,
$$
 \lambda d-d\binom{l+b-1}{b}
       \le\dim_\C U_l\le\lambda d_l.
$$
It follows that
$$
 h^0(X,mD)\le\lambda r_m\le
       2\binom{\lfloor2mC\rfloor+b}{b}\,h^0(F,mP|_F).
$$
Multiplying by $n!/m^n$ and letting $m$ tend to infinity proves
the lemma by asymptotic Riemann--Roch on $F$.
\end{proof}

\subsection{The Hodge rank bound}

\begin{proof}[Proof of Theorem~\dimthm{thm:ind-rank}{n}\textup{(i)}]
Suppose the ranks are unbounded. Take a sequence with ranks
tending to infinity and with the same maximal base dimension $b$.
If $b=0$, take $V=T$ and any ample $\Q$-divisor $P$ scaled so that
$1<P^n<2$. If $b>0$, use \eqref{eq:hr-calibrated} and
\eqref{eq:hr-ample-model}. In both cases $r_{\mathrm H}(V)=r_{\mathrm H}(T)$,
so $\epsilon(P)\to0$ by Proposition~\ref{prop:diagonal-rank}.

Since $\gamma(P;V)>1$ by \eqref{eq:gamma-volume},
Lemma~\ref{lem:hr-low-orders} gives a rational fibration
$V\dashrightarrow M$ with $0<\dim M<n$. The closure $G$ of a
very general fibre is not of general type. Applying
Lemma~\ref{lem:hr-realization} on $T$ yields
$$
                      0<\dim M\le b .
$$
In particular $b>0$.

We claim that $G$ maps to a point on $\widehat Y$. Otherwise,
for a very general $x\in G$ in the common open subset of $X$
and $V$, take a hyperplane through $h(x)$ not containing the
image of $G$. For large divisible $m$ a section of $m(D-A)$ is
nonzero at $x$, since $D-A$ is big. Multiply it by the $m$th
power of the pulled-back hyperplane section. After removing the
fixed part in \eqref{eq:hr-ample-model}, we get a nonzero section
of $mP|_G$ vanishing to order at least $m$ at $x$. This contradicts
$\gamma(P|_G;G)\le C_n\epsilon(P)\to0$.

Hence $\C(Y)\subseteq\C(M)\subset\C(T)$. The dimension inequality
makes the first extension algebraic, and $\C(Y)$ is algebraically
closed in $\C(T)$ since $h$ is a contraction. Thus $\C(Y)=\C(M)$
and $G$ is the fibre closure $F$ of Lemma~\ref{lem:hr-count}.
By \eqref{eq:hr-low-orders} we have $P^s\cdot F\to0$ and
$\gamma(P|_F;F)\to0$. But
$$
 1<\vol(D)\le
 2^{b+1}\binom ns
 \bigl(2m_{\rm bir}(n)N_0+1+N_0\gamma(P|_F;F)\bigr)^b\,P^s\cdot F
 \longrightarrow0 ,
$$
a contradiction.
\end{proof}

\begin{proof}[Proof of Theorem~\dimthm{thm:ind-rank}{n}\textup{(ii)}]
For $n=1$ we take $B_1=2$ since $Y$ is an elliptic curve. Let $n\ge2$.
We use $R_n$ from part \textup{(i)} and take $R_e=B_e$ from
Theorem~\dimthm{thm:ind-rank}{e}\textup{(ii)} for $2\le e<n$.
Proposition~\ref{prop:hi-all-canonical-rank} now gives $B_n$.
In any dimension the index bound follows from
Corollary~\ref{prop:hi-rank-to-index}.
\end{proof}


\subsection{Completion of the induction}\label{sec:induction}

\begin{proof}[Proof of Theorem~\ref{intro:rank-iitaka}]
\textup{(i)} Start with $B_1=2$. For $n\ge2$ the rank bounds in
dimensions below $n$ give Theorem~\dimthm{thm:ind-cbf}{n}.
Part~\textup{(ii)} of that theorem gives Theorem~\dimthm{thm:ind-rank}{n}\textup{(i)}
by the section count above. The product and index covers give
Theorem~\dimthm{thm:ind-rank}{n}\textup{(ii)}, completing the induction.

\smallskip\noindent
\textup{(ii)} Let $W$ be a smooth projective variety of dimension $n$
with $K_W$ pseudo-effective.
For $n=1$ we take $m_1=3$ by tricanonical very ampleness for curves
of genus at least two and $K_W\sim0$ for elliptic curves.

For $n\ge2$, let $f:X\to Z$ be the canonical
contraction on a good minimal model of $W$. The varieties $X$ and
$W$ have the same pluricanonical sections. If $\dim Z=0$, the index bound
$a_nK_X\sim0$ suffices. If $\dim Z=n$, we use
\cite[Theorem~1.3(3)]{HMXACC}. For $0<b=\dim Z<n$, let $d=n-b$.
By Theorem~\dimthm{thm:ind-cbf}{n}\textup{(i)} we can take a
presentation of degree $p_0=a_d$,
$$
 K_X+\tfrac1{p_0}\Div\psi=f^*D_Z,\qquad D_Z=K_Z+B_Z+M_Z,
$$
with $p\bM$ b-Cartier for $p=Q_d$. The base is generalized klt, $D_Z$ is big,
and the effective discriminant has coefficients in $\Phi_p$ by
Lemma~\ref{lem:cb-discriminant-set}. Since the moduli part is b-nef,
Theorem~\ref{thm:pre-effective-birationality} on the Iitaka base makes
$|\lfloor kD_Z\rfloor|$ birational in any positive multiple of a uniform
degree. For $p_0\mid k$, \eqref{eq:liv-exact-sections}
shows that pullback gives the section ratios of $|kK_X|$.
Taking a common multiple of $a_n$, the general-type degree and the
degrees just obtained for each possible $b$, including $p_0$, gives $m_n$.
\end{proof}

\section{Applications}\label{sec:main-results}
\subsection{Deformations and the third Betti number}\label{subsec:cy-threefold-scope}
The rank bounds control deformations that preserve a polarization.
For varieties with trivial canonical bundle the number of remaining
directions is bounded by Hodge symmetry and Serre duality.

\begin{proposition}\label{prop:cy-deformations}\label{prop:cy-threefold-betti}\label{cor:intro-deformations}\label{cor:intro-threefold-betti}
Let $X$ be a smooth connected complex projective variety of dimension
$n\ge3$ with $K_X\equiv0$. Let $B_n$ be as in
Theorem~\ref{intro:rank-iitaka}\textup{(i)}. If $\omega_X\simeq\cO_X$, then
$$
  2+2\bigl(h^1(X,T_X)-h^2(X,\cO_X)\bigr)\le B_n,\qquad
                  h^2(X,\cO_X)\le\binom n2 .
$$
In general
$$
         h^1(X,T_X)\le B_n/2-1+\binom n2 .
$$
In dimension three, $b_3(X)\le B_3$.
\end{proposition}

\begin{proof}
Suppose first that $\omega_X\simeq\cO_X$ and fix an ample class
$\alpha\in H^2(X,\Z)$. In the local deformation space of
Subsection~\ref{subsec:period-map}, the class is of type $(1,1)$
precisely where the image of $\alpha$ in $H^2/F^1$ vanishes.
The derivative of this section at the origin is contraction with $\alpha$,
$$
            H^1(X,T_X)\longrightarrow H^2(X,\cO_X).
$$
By the infinitesimal period formula and contraction with a generator
of $\omega_X$, this map is, up to sign, cup product with $\alpha$
from $H^{n-1,1}$ to $H^{n,2}$. It is surjective since cup product
with $\alpha^2$ maps $H^{n-2,0}$ isomorphically onto $H^{n,2}$
by hard Lefschetz. Thus the locus is smooth near the origin, of
dimension $h^1(X,T_X)-h^2(X,\cO_X)$.

On a small ball in this locus the class extends to a line bundle
by the exponential sequence and the Stein property of the ball.
It remains ample after shrinking. The fibres have trivial canonical
bundle by Subsection~\ref{subsec:period-map}. The Kodaira--Spencer
map on this ball is injective at the origin. Contraction with the
volume form is an isomorphism $T_X\simeq\Omega_X^{n-1}$, so
Lemma~\ref{lem:top-period} proves the first inequality.
By Serre duality and conjugation, wedge product gives a perfect pairing
$$
 H^0(X,\Omega_X^2)\times H^0(X,\Omega_X^{n-2})
                          \longrightarrow H^0(X,\omega_X).
$$
A nonzero top form vanishes nowhere. Hence evaluation of holomorphic
two-forms at any point is injective, proving the second inequality.

If $K_X\equiv0$, then by abundance we have
$K_X\sim_\Q0$. The index cover $\pi:Y\to X$ of
Lemma~\ref{lem:hi-index-cover} is finite \'etale since $K_X$ is Cartier.
We have $T_Y=\pi^*T_X$, and
$\operatorname{Tr}_\pi\circ\pi^*=(\deg\pi)\operatorname{id}$ on
$H^1(X,T_X)$ and $H^3(X,\Q)$. Thus pullback is injective for both groups,
which proves the deformation bound.

Suppose $n=3$. If $h^2(Y,\cO_Y)=0$, then
$b_3(Y)=2+2h^1(Y,T_Y)\le B_3$. Otherwise $q(Y)=h^2(Y,\cO_Y)>0$
by Serre duality. The cover in Lemma~\ref{lem:hi-decomposition}
is \'etale by purity. By Proposition~\ref{prop:hi-block-geometry}
it is an abelian variety or a product of an elliptic curve with
a K3 surface. Hence $b_3(Y)\le\max(20,2\cdot22)=44$ by K\"unneth.
To see that $B_3\ge44$, take a smooth quintic $Q\subset\PP^4$.
By adjunction and the restriction sequence, $\omega_Q\simeq\cO_Q$
and $h^2(Q,\cO_Q)=0$. By the normal and Euler sequences,
$$
 h^1(Q,T_Q)\ge h^0(Q,\cO_Q(5))-h^0(Q,T_{\PP^4}|_Q)=125-24.
$$
Hence $B_3\ge204$ by the first inequality and $b_3(X)\le b_3(Y)\le44<B_3$.
\end{proof}

The bounds for $h^1(X,T_X)$ and $b_3(X)$ extend to algebraically
closed fields of characteristic zero by coherent base change and
smooth proper base change in \'etale cohomology.

\begin{remark}
For the blowup $\widetilde X$ of a smooth projective complex variety
$X$ of dimension three along a smooth curve $C$, the blowup formula gives
$$
 H^3(\widetilde X,\Q)\simeq H^3(X,\Q)\oplus H^1(C,\Q)(-1).
$$
By Lemma~\ref{lem:hi-finite-pullback}, pullback gives an isomorphism
$T(X)\simeq T(\widetilde X)$. Thus the genus of the centre contributes
to $b_3(\widetilde X)$ but does not affect the rank in
Proposition~\ref{prop:diagonal-rank}.
\end{remark}

\begin{corollary}\label{cor:top-form-variation}
Let $f:\mathcal X\to U$ be a smooth projective morphism over a smooth
connected complex quasi-projective variety, with connected fibres $X_u$
of dimension $n>0$ and $\omega_{X_u}\simeq\cO_{X_u}$. Write
$\mathbb V_{\Z}=R^nf_*\Z/\mathrm{torsion}$ and
$\mathbb V_{\Q}=\mathbb V_{\Z}\otimes\Q$. Then there is a smallest rational
Hodge subvariation $\mathbb T\subseteq\mathbb V_{\Q}$ whose complexification
contains $F^n$, and $\operatorname{rk}\mathbb T\le B_n$. Each fibre
$\mathbb T_u$ contains $T(X_u)$, with equality locally off a countable union
of proper closed analytic subsets. At each $u$, the differentials of local
lifts of the period maps for $\mathbb T$ and $\mathbb V_{\Q}$ both have kernel
$\ker\operatorname{KS}_u$, where
$\operatorname{KS}_u:T_uU\to H^1(X_u,T_{X_u})$ is the Kodaira--Spencer map.
\end{corollary}

\begin{proof}
Trivialize $\mathbb V_{\Q}$ on the universal cover of $U$. A relative
ample class gives a flat polarization by the Lefschetz decomposition.
For each rational orthogonal projector, the locus where it preserves
all $F^p$ and fixes $F^n$ pointwise is closed analytic. There are
countably many projectors. By Baire, take $\tilde u_0$ outside the
proper loci. The projector onto $T(X_{u_0})$ then satisfies both
conditions throughout the cover. Every deck translate of the image
contains $T(X_{u_0})$ at $\tilde u_0$ and has the same rank, so the
image descends to $\mathbb T$. Any subvariation containing $F^n$
contains this image at $\tilde u_0$, hence everywhere by flatness.
At any $\tilde u$ outside the same loci, the projector onto $T(X_u)$
also defines a subvariation on the cover. It contains the pullback
of $\mathbb T$ by comparison at $\tilde u_0$, so $\mathbb T_u=T(X_u)$.
The exceptional loci restrict to proper closed analytic subsets on
each local sheet. Theorem~\ref{intro:rank-iitaka}\textup{(i)} bounds
the rank.

Griffiths' period formula \cite[Theorem~(1.23)]{GriffithsPeriodsII}
factors the period differential for $\mathbb V_{\Q}$ through
$\operatorname{KS}_u$. Restricting to $\mathbb T_u$ gives the other
differential. For both
maps, the component on $F^n_u$, viewed in $H^{n-1,1}(X_u)$, is contraction
of $\operatorname{KS}_u$ with a nowhere vanishing top form. Contraction
induces an isomorphism $H^1(X_u,T_{X_u})\simeq H^{n-1,1}(X_u)$, so both
kernels equal $\ker\operatorname{KS}_u$.
\end{proof}

The mod-$3$ monodromy of $\mathbb T\cap\mathbb V_{\Z}$ takes values in
$\operatorname{GL}_r(\mathbb F_3)\subseteq\operatorname{GL}_{B_n}(\mathbb F_3)$,
where $r=\operatorname{rk}\mathbb T$. By Riemann existence, the kernel
defines a connected finite \'etale cover of degree dividing
$|\operatorname{GL}_{B_n}(\mathbb F_3)|$.

\subsection{Pluricanonical characters and indices of slc log Calabi--Yau pairs}\label{sec:characters-indices}
We bound pluricanonical characters so that log generators on the
normalization of an slc pair descend in a uniform degree.

\begin{corollary}\label{cor:ind-character-slc}\label{thm:intro-index}
Fix positive integers $n,m,d$ and a rational DCC set $\Phi\subset[0,1]$.
Then the following hold.
\begin{enumerate}[label=\textup{(\roman*)}]
\item There is an integer $L_{\mathrm{lc}}(n,m)>0$
such that every B-birational self-map of a projective lc pair of
dimension $n$ with $m(K_X+B)\sim0$ acts trivially in degree
$mL_{\mathrm{lc}}(n,m)$.
\item There is an integer $c_{\mathrm{slc}}(d,\Phi)>0$
such that every projective slc pair of pure dimension $d$ with effective
boundary in $\Phi$ and rationally trivial adjoint satisfies
$$
 c_{\mathrm{slc}}(d,\Phi)(K_X+B)\sim0
$$
as a principal Cartier divisor on $X$.
\end{enumerate}
\end{corollary}

For $r\ge0$ and $m>0$, the character bound asserts that there is an
integer $L(r,m)>0$ such that, for every projective effective klt pair
$(A,\Delta_A)$ of dimension $r$ and every degree-$m$ log generator $\theta_A$,
\begin{equation}\label{slc:character}
 h^*\theta_A=\chi(h)\theta_A
 \quad\Longrightarrow\quad
 \chi(h)^{L(r,m)}=1
\end{equation}
for every B-birational selfmap $h$.

We take $L(0,m)=1$.


A cyclic cover defined by a log generator may have more than one
independent top form. We therefore use $T(V,\eta)$ from
Subsection~\ref{subsec:hodge-index} for the root form $\eta$.

\paragraph*{A fixed product cover}
\label{ch:product}

\begin{proposition}\label{ch:product-cover}
Let $(X,B)$ be a projective klt pair with $B\ge0$ and
$K_X+B\sim_{\Q}0$. Then there is a finite
quasi-\'etale morphism of pairs
$$
 (F,H)\times Z\longrightarrow (X,B),
$$
where $(F,H)$ is a projective rationally connected klt pair, $H\ge0$,
$K_F+H\sim_{\Q}0$, and $Z$ is a projective canonical variety with $K_Z\sim0$.
Point factors are allowed.
\end{proposition}
\begin{proof}
By \cite[Theorem~1.3]{MW} there is a finite quasi-\'etale cover
$(F,H)\times Z\to(X,B)$, where $F$ is rationally connected and $Z$
is a product of an abelian variety, strict Calabi--Yau varieties and
singular holomorphic symplectic varieties. Hence $Z$ is canonical
with $K_Z\sim0$. Restriction to $F$ gives $K_F+H\sim_\Q0$.
\end{proof}

\paragraph*{Cyclic form covers in bounded families}
\label{ch:rc-covers}
\begin{proposition}\label{ch:bounded-covers}
Fix positive integers $r,m$. For every projective rationally connected
klt pair $(F,H)$ of dimension $r$, with $H\ge0$ and principal
degree $m$, consider the cyclic cover defined by a log generator
of degree $a\mid m$.
Then each connected component of that cover has a smooth projective birational
model $U$ satisfying
$$
 b_r(U)\le B_{\mathrm{rc}}(r,m)
$$
for an integer depending only on $r,m$.
For $r=1$ and $m\ge2$, one may take
$B_{\mathrm{rc}}(1,m)=2(m-1)^2$.
There is no rationally connected klt curve of principal degree one;
set $B_{\mathrm{rc}}(1,1)=1$ for the later maximum formulas.
\end{proposition}
\begin{proof}
For $r=1$, we write the boundary on $\PP^1$ in its minimal
principal degree $m_0\mid m$ as
$H=\sum_i(a_i/m_0)P_i$, where $0<a_i<m_0$ and
$\sum_i a_i=2m_0$. In particular, $m_0\ge2$.
By the Riemann--Hurwitz formula for the connected root cover, we have
$$
 2g(U)-2=-2m_0+\sum_i\bigl(m_0-\gcd(m_0,a_i)\bigr)
       \le -2m_0+2m_0(m_0-1).
$$
Hence $b_1(U)\le2(m_0-1)^2\le2(m-1)^2$.
The bound is sharp for $2m$ coefficients $1/m$. For $a=\ell m_0$,
a degree-$a$ generator is a scalar multiple of the $\ell$th power of
a degree-$m_0$ generator. Over $\C$ the normalized cover splits into
$\ell$ copies of the connected cover of degree $m_0$.

\smallskip\noindent
\emph{Step 1. Bounded representatives.}
Suppose $r\ge2$.
Pulling back the Cartier divisor $m(K_F+H)$, we see that every
log discrepancy satisfies
$$
 a(E,F,H)\in \tfrac1m\Z_{>0}.
$$
Hence $(F,H)$ is $1/m$-lc. Since $F$ is rationally connected
and $K_F+H\sim_\Q0$, by \cite[Theorem~1.7]{BirBeyond} with zero moduli
part there is a projective model $F'$ from a bounded family, isomorphic
to $F$ in codimension one.
Let $H'$ be the strict transform of $H$.
Fix a very ample Cartier divisor $A$ on $F'$ with $A^r$ uniformly
bounded. The log generator $\theta$ of degree $a$ has
$\Div_{F'}\theta=-aH'$ because the two varieties are isomorphic
in codimension one. The extension of function fields defining
a component of the cover is the same on both models.

\smallskip\noindent
\emph{Step 2. A linear system on the cover.}
For the construction by cyclic covers in families, see
\cite[Theorem~3.2]{JiangLiu}. Here we bound the degree of a
birational image of each component directly.
Take a finite linear projection $\pi:F'\to\PP^r$ defined by $A$
and let $A_\infty$ be the pullback of the hyperplane at infinity.
For the pullback $\omega$ of $dz_1\wedge\cdots\wedge dz_r$ on the
affine chart, the ramification formula in codimension one gives
$$
            \Div_{F'}\omega=R_\pi-(r+1)A_\infty,\qquad R_\pi\ge0 .
$$
Write $\theta=f\omega^{\otimes a}$ and let $p:V\to F'$ be the
normalization in $\C(F')(t)$ for a root $t^a=f$. Then
$$
 \Div_{F'}(f^{-1})+a(r+1)A_\infty=aR_\pi+aH'\ge0 .
$$
The left side is Cartier. Pulling back and dividing by $a$, we see
that $t^{-1}$ is a section of $(r+1)p^*A_\infty$. The pullbacks
of the sections of $(r+1)A_\infty$ have no common zero, include
$1$ and generate $\C(F')$ by their ratios. Adjoining $t^{-1}$
gives all of $\C(V)$. Thus $|(r+1)p^*A|$ defines a finite map
birational onto its image, of image degree
$$
               (\deg p)(r+1)^r A^r\le m(r+1)^r A^r .
$$

The images are nondegenerate, so their degrees bound the ambient
dimensions as well. They belong to finitely many projective
families parametrized by Chow varieties. Resolve the geometric generic
fibres and spread out, after generically finite base change if
necessary. Shrinking the bases, we obtain smooth projective
families with fibrewise birational maps to the images. Noetherian
induction on the complements gives finitely many such families.
Their middle Betti numbers are bounded.
\end{proof}

\paragraph*{Arbitrary B-birational characters}
\label{ch:arbitrary}
For curves, there is a direct bound on the scalar action. We follow
the argument of \cite[Theorem~3.3]{FujSlc} for B-representations of
curves, and keep track of the order of the scalars.

\begin{lemma}\label{ch:curve-character}
Let $(C,\Delta)$ be a connected projective effective klt curve
with $m(K_C+\Delta)\sim0$. Then every B-birational
selfmap acts trivially on its log canonical line in degree $mg(m)$,
where
$$
 g(1)=12,\qquad g(m)=\lcm(1,\ldots,2m-1)\quad(m\ge2).
$$
\end{lemma}
\begin{proof}
The curve is smooth. If it is elliptic, then $\Delta=0$.
Translations fix the differential, and the automorphisms fixing the
origin act on it by characters of orders $1,2,3,4,6$.
The $m$th powers of these characters have orders dividing $g(m)$.
This is easy to check for $m=1,2,3$, and for $m\ge4$ we use
$2m-1\ge7$.

Otherwise $C=\PP^1$. Since the boundary has at least three points,
the automorphism group of the pair is finite. We diagonalize an
element $g$ of order $e>1$ as $z\mapsto\zeta_ez$, and let $a_0/m$,
$a_\infty/m$ be the coefficients at the two fixed points (possibly
zero). The rest of the boundary is a union of orbits of
length $e$, so
$$
 e\mid 2m-a_0-a_\infty,\qquad e\le2m.
$$
A log generator has the form
$$
 \theta=\frac{(dz)^{\otimes m}}
 {z^{a_0}\prod_j(z^e-c_j)^{b_j}},
 \qquad g^*\theta=\zeta_e^{m-a_0}\theta.
$$
If $e<2m$, this scalar has order at most $2m-1$.
If $e=2m$, then $a_0=a_\infty=0$ and the scalar is $-1$.
Hence every character is killed by $g(m)$.
\end{proof}

Fix $n>0$. Suppose the canonical Hodge ranks in dimensions $1\le s\le n$
are bounded by $B_s$ as in Proposition~\ref{prop:hi-all-canonical-rank},
and set $B_0=1$.

\begin{theorem}\label{ch:character-theorem}
Let $(X,B)$ be a connected projective effective klt pair of dimension $n$
and principal degree $m>0$. Assume the canonical Hodge-rank bounds
$B_s$ for $1\le s\le n$ as in Proposition~\ref{prop:hi-all-canonical-rank}.
Then there is an integer $L(n,m)>0$ such that every B-birational
self-map acts trivially on
$$
 H^0\bigl(X,L(n,m)m(K_X+B)\bigr).
$$
One may take
$$
 \begin{aligned}
 R(n,m)&=\max_{0\le r\le n}
       B_{\mathrm{rc}}(r,m)B_{n-r},\\
 N_{n,m}&=\lcm\{e\ge1:\varphi(e)\le R(n,m)\},\\
 L(n,m)&=\frac{N_{n,m}}{\gcd(N_{n,m},m)},
 \end{aligned}
$$
where $B_{\mathrm{rc}}(0,m)=1$.
In dimension one, $L(1,m)=g(m)$ also works, without any rank
assumption, by Lemma~\ref{ch:curve-character}.
\end{theorem}
\begin{proof}
\smallskip\noindent
\emph{Step 1. The root form and the lifted map.}
Let $a\mid m$ be the smallest principal degree. We pick
$$
 \theta=f\eta^{\otimes a},
 \qquad \Div_X(\theta)=-aB,
$$
where $\eta$ is a rational canonical form and $f\in\C(X)^*$.
The equation $t^a=f$ is irreducible by minimality. Otherwise Kummer theory
would give $f=g^p$ for a prime $p\mid a$, and
$g\eta^{\otimes a/p}$ would be a log generator of degree $a/p$.

Let $\widehat X$ be the normalization of $X$ in this root field,
and let $V\to\widehat X$ be a smooth projective resolution.
The root form $\eta_V=t\eta$ is holomorphic on $V$. Indeed, for a
prime divisor $E$ over $\widehat X$ lying above a prime divisor $F$
over $X$ with ramification index $e$, the log discrepancy formula gives
$$
 \ord_E(\eta_V)=e\,a(F,X,B)-1>-1.
$$
Since the left-hand side is an integer, it is nonnegative.

Now let $g$ be an arbitrary B-birational selfmap. We write
$$
 g^*\theta=c\theta,\qquad g^*\eta=J_g\eta,
$$
and pick $\alpha\in\C^*$ with $\alpha^a=c$.
Since $g^*f\,J_g^a=cf$, the assignment
$$
 g^*t=\alpha J_g^{-1}t
$$
respects the root equation. Hence it lifts $g$ to a birational selfmap
of $\widehat X$, and the lift acts on $\eta_V$ by $\alpha$.

\smallskip\noindent
\emph{Step 2. Bounding the Hodge rank.}
Let $\theta_P$ be the pullback of $\theta$ to $(F,H)\times Z$ in
Proposition~\ref{ch:product-cover}, and let $\eta_Z$ generate $\omega_Z$.
Dividing by $\eta_Z^{\otimes a}$ and restricting to a general slice
$F\times\{z\}$, we obtain $\theta_F$ with $\Div_F\theta_F=-aH$.
The quotient of $\theta_P$ by $\theta_F\boxtimes\eta_Z^{\otimes a}$
has zero divisor on the normal projective product and equals one
on the slice. Let $r=\dim F$. By Proposition~\ref{ch:bounded-covers}
a component of the root cover on $F$ has a smooth model $U$ with
$b_r(U)\le B_{\mathrm{rc}}(r,m)$ and holomorphic root form $\eta_F$.
For $r=0$ we simply take a point and an $a$th root of $\theta_F$.
The product $\eta_F\boxtimes\eta_Z$ is an $a$th root of $\theta_P$,
hence induces a generically finite map $U\times\widetilde Z\dashrightarrow V$
pulling $\eta_V$ back to this form, where $\widetilde Z\to Z$ is a smooth
projective resolution. The K\"unneth summand
$H^r(U,\Q)\otimes T(\widetilde Z,\eta_Z)$ contains it. Resolving this map
and applying Lemma~\ref{ch:pullback} gives
$$
 \dim_\Q T(V,\eta_V)\le b_r(U)\,r_{\mathrm H}(Z)\le R(n,m).
$$

\smallskip\noindent
\emph{Step 3. The character order.}
Applying Lemma~\ref{ch:eigenvalue} to the lift, we see that
$\alpha^{N_{n,m}}=1$. Since a degree-$m$ log generator is a scalar
multiple of $\theta^{\otimes m/a}$, its character is $\alpha^m$.
Therefore the order of this character divides
$N_{n,m}/\gcd(N_{n,m},m)$. This completes the proof.
\end{proof}


\paragraph*{Normal indices from a cyclic cover}

We use the cyclic cover of a torsion divisor as in
\cite[Section~9.9]{PSComplements} and \cite[Proposition~4.8]{JiangLiu}.
For standard coefficients see \cite[Lemma~2.4]{IshiiGlobal}.

For a positive integer $q$ set
$$
 \Gamma_q=\left\{1-\frac{u}{qh}:h\in\N,\ u\in\{0,\ldots,q\}\right\}.
$$
This is the set $D(I)$ of \cite[Section~3.4]{HMXACC} for
$I=\{0,1/q,\ldots,1\}$. Hence the coefficients stay in $\Gamma_q$
under iterated dlt adjunction
\cite[Proposition~3.4.1(1) and Lemma~4.1]{HMXACC}.
For even $q$ and a nonnegative integer $c$ set
$$
                  M(c,q)=q\lcm_{0\le j\le c}L(j,q).
$$

\begin{proposition}\label{prop:normal-lc-index}\label{prop:nonklt}
Let $(X,B)$ be a projective lc pair of dimension $n>0$ with
$K_X+B\sim_\Q0$ and $\coeff B\subset\Gamma_q$ for an even positive
integer $q$. Let $c$ be an upper bound for the dimension of a minimal
source. Assume \eqref{slc:character} in degree $q$ for $0\le j\le c$.
Then $M(c,q)$ is a principal degree and every B-birational selfmap
of $(X,B)$ fixes the log generators in that degree. If $(X,B)$ is
klt, then \eqref{slc:character} in dimension $n$ alone suffices and
we can take $qL(n,q)$.
\end{proposition}

\begin{proof}
In the non-klt case we first pass to a crepant dlt modification.
This preserves principal degrees and characters by pullback and
pushforward. Let $s$ be the least positive integer such that
$sq(K_X+B)\sim0$. For $K_X=\Div\eta$ write a degree-$sq$ log generator
as $\theta=\psi\eta^{\otimes sq}$. Let $\pi:Y\to X$ be the
normalization in $t^s=\psi$. If $\psi$ were an $\ell$th power
for some prime $\ell\mid s$, then $(s/\ell)q$ would be a principal
degree. Thus the cyclic cover is connected of degree $s$.

At a prime of coefficient $\beta=1-u/(qh)$ we have
$\ord\psi=-sq(\ord\eta+\beta)$. Hence the ramification index
$e=s/\gcd(s,\ord\psi)$ is the denominator of $q\beta$.
In particular $e\mid h$, so the crepant coefficient $1-e(1-\beta)$
belongs to $[0,1]$. For $K_Y+B_Y=\pi^*(K_X+B)$ we have
$$
 \Theta=t(\pi^*\eta)^{\otimes q},\qquad
 \Theta^{\otimes s}=\pi^*\theta,\qquad \Div_Y\Theta=-qB_Y .
$$
If $(X,B)$ is klt, then so is $(Y,B_Y)$. By \eqref{slc:character}
all B-birational selfmaps of $(Y,B_Y)$ fix $\Theta^{\otimes L_*}$
for $L_*=L(n,q)$.
Otherwise the cover is \'etale at the generic point of a smallest
stratum, where $q(K_X+B)$ is Cartier. On a crepant dlt modification
of $Y$ preserving a lift of this point, the smallest strata
are of dimension at most $c$. Lemma~\ref{lem:central-residue-character}
over a point and \eqref{slc:character} give the same invariance for
$L_*=\lcm_{0\le j\le c}L(j,q)$.

The deck generator acts on $\Theta$ by a primitive $s$th root,
so $s\mid L_*$. For a B-birational selfmap $g$ write
$g^*\theta=\chi\theta$ and $g^*\eta=J_g\eta$. Since
$g^*\psi=\chi J_g^{-sq}\psi$, a lift is
$$
 t\longmapsto\alpha J_g^{-q}t,\qquad \alpha^s=\chi .
$$
Since the lift takes $\Theta$ to $\alpha\Theta$, comparison of
divisors on a common resolution shows that it is B-birational.
Hence $\chi^{L_*/s}=\alpha^{L_*}=1$, and $\theta^{\otimes (L_*/s)}$
is an invariant log generator of degree $qL_*$.
\end{proof}

Xu proved the normal lc index bound in dimension three
\cite[Theorem~1.13]{XuIndex}.

\begin{corollary}\label{cor:ind-normal-index}
Let $n>0$ be an integer and let $\Phi\subset[0,1]$ be a rational DCC set.
Then there is an integer
$c(n,\Phi)>0$ such that
$$
 c(n,\Phi)(K_X+B)\sim0
$$
for every projective lc
pair of dimension $n$ with effective boundary in $\Phi$ and
$K_X+B\sim_{\Q}0$.
\end{corollary}
\begin{proof}
By Theorem~\ref{thm:pre-global-acc} an even integer $q=q(n,\Phi)$
clears all boundary denominators. By Theorem~\ref{ch:character-theorem}
and Proposition~\ref{prop:normal-lc-index} we can take
$c(n,\Phi)=M(n,q)$.
\end{proof}


\paragraph*{The descent statement}
\label{slc:statement}
Xu deduced the slc index bound in dimension $d$ from the normal
lc index bound in dimension $d$ and bounded B-pluricanonical
representations in dimension $d-1$ \cite[Theorem~1.11]{XuIndex}.
We compute the descending degree using the conductor graph as in
\cite[Section~7]{OAIndex}.

On a projective dlt pair with an even-degree log generator $\theta$,
Koll\'ar's $\PP^1$-link comparison \cite[Proposition~14]{KollarSources}
relates the residues on any two minimal strata by a B-birational
map $\alpha:A\dashrightarrow A'$ satisfying
\begin{equation}\label{slc:within-pair}
 \alpha^*\theta_{A'}=\theta_A .
\end{equation}
Evenness removes the residue sign on each link.

\begin{theorem}\label{slc:descent}
Fix $d\ge1$ and an even positive integer $m$, and assume
\eqref{slc:character} for $0\le r\le d-1$.
Let $(X,B)$ be a projective slc pair of pure dimension $d$, with
$B\ge0$.
Write the normalization and its adjoint pairs as
$$
 \nu:\coprod_{i\in I}X_i\longrightarrow X,\qquad
 \nu^*(K_X+B)|_{X_i}=K_{X_i}+\Delta_i,
$$
where $\Delta_i$ includes the reduced conductor.
Suppose that
$$
 m(K_{X_i}+\Delta_i)\sim0
 \qquad(i\in I).
$$
Then
$$
 a(K_X+B)\sim0,\qquad
 a=m\,\lcm_{0\le r\le d-1}L(r,m),
$$
as a principal Cartier divisor on $X$.
\end{theorem}

For surfaces, the degree in the theorem is $m\lcm(1,\ldots,2m-1)$.

\paragraph*{Descent along the conductor}
\label{slc:gluing}
\begin{proof}[Proof of Theorem~\ref{slc:descent}]
Let $D=K_X+B$.  We fix log generators $\theta_i$ of degree $m$ on
the normal components, and projective crepant dlt modifications
$$
 (Y_i,\Gamma_i)\longrightarrow(X_i,\Delta_i).
$$
Let $f_i:Y_i\to X$ be the composites with the normalization.
The pulled-back generators satisfy
$\Div_{Y_i}(\theta_i)=-m\Gamma_i$.

\smallskip\noindent
\emph{Step 1. Conductor multipliers.}
Take the graph with vertices $i$ and one edge for each generic node of
$X$. Its branches define conductor strata $S\subset Y_i$, $T\subset Y_j$
and a birational identification $\tau:S\dashrightarrow T$. A nonsplit
node gives a loop with the quadratic conductor involution.
On a smooth common resolution $p:W\to S$, $q:W\to T$ the two maps
to $X$ coincide by separatedness. Denote this map by $h$.

We pick a positive multiple $N$ of $m$ such that $ND$ is
Cartier. If $s$ is a local generator of $\cO_X(ND)$ on an open set
$U\subset X$, then
$$
 f_i^*s=u_i\theta_i^{\otimes N/m},\qquad
 f_j^*s=u_j\theta_j^{\otimes N/m},
$$
where $u_i,u_j$ are regular units on the inverse images of this open set.
Since $N$ is even, the residue identity at the node implies
$$
 \left(\frac{q^*\theta_T}{p^*\theta_S}\right)^{N/m}
    =\frac{p^*(u_i|_S)}{q^*(u_j|_T)}.
$$
The right side is a unit on $h^{-1}U$, and these
sets cover $W$ as $U$ varies. Thus the ratio on the left has
zero divisor.
Since $W$ is normal and projective, the ratio is constant.
Therefore, for an oriented edge $e:i\to j$,
$$
 \tau^*\theta_T=r_e\theta_S,\qquad
 r_e\in\C^*,\qquad r_{\bar e}=r_e^{-1}.
$$
Comparing divisors shows that the adjoint pairs on $S,T$ are
B-birational. Argue in the same way for the involution at a
nonsplit node.

\smallskip\noindent
\emph{Step 2. Normalization of the residues.}
Work in a connected component of the graph containing an edge.
For each vertex $i$ fix a minimal stratum $A_i$ of $Y_i$, and write
$\eta_i$ for the residue of $\theta_i$ on $A_i$. For an edge
$e:i\to j$, Lemma~\ref{slc:birational-residue} compares minimal
strata of the two conductor branches with multiplier $r_e$.
They are minimal strata of $Y_i,Y_j$ by adjunction. Composing on
both sides with the maps in \eqref{slc:within-pair} gives
$$
 \psi_e:A_i\dashrightarrow A_j,\qquad \psi_e^*\eta_j=r_e\eta_i .
$$

Fix one of the $A_i$ and denote it by $A$. By connectedness there
are B-birational maps $\beta_i:A\dashrightarrow A_i$. Rescale
each $\theta_i$ so that all $\beta_i^*\eta_i$ equal one form $\eta$
on $A$, and let $r_e$ denote the multipliers after rescaling. Then
\begin{equation}\label{slc:edge-character}
  h_e=\beta_j^{-1}\circ\psi_e\circ\beta_i,\qquad
  h_e^*\eta=r_e\eta .
\end{equation}
Since $\dim A\le d-1$, \eqref{slc:character} gives
\begin{equation}\label{slc:edge-trivial}
 r_e^L=1\quad\text{for every edge},\qquad
 L=\lcm_{0\le r\le d-1}L(r,m).
\end{equation}
At an isolated vertex we keep the original generator.

\smallskip\noindent
\emph{Step 3. The Cartier generator.}
The forms $\theta_i^{\otimes L}$ define a rational form $\sigma$ of
degree $a=mL$ on $X$. It generates at normal codimension-one points.
At a generic node the boundary is absent. After a faithfully flat
splitting extension and completion the local rings are
$$
 R=F[[x,y]]/(xy),\qquad\overline R=F[[x]]\oplus F[[y]] .
$$
Dividing the two forms by the $a$th power of
$(dx/x,-dy/y)\wedge\eta$, with $\eta$ a tangential volume form,
gives units with equal constant terms by \eqref{slc:edge-trivial}
and evenness of $a$. They define a unit of $R$. Generation descends
by faithful flatness, including at nonsplit nodes.

Thus on a big Gorenstein open $j:U\hookrightarrow X$ where $aB$
is Cartier, $\sigma$ generates $\omega_U^{\otimes a}(aB|_U)$.
Since $X$ is $S_2$, its divisorial extension is
$j_*(\sigma\cO_U)=\sigma\cO_X$. This makes $aD$ principal Cartier
and recovers the given $\Q$-Cartier divisor after taking powers.
\end{proof}

\begin{corollary}\label{cor:slc-descent-automorphisms}
Under the hypotheses of Theorem~\ref{slc:descent}, suppose that $X$ is
connected and nonnormal. Then $\operatorname{Aut}(X,B)$ acts trivially
on the one-dimensional space $H^0(X,a(K_X+B))$ in the degree $a$ of
that theorem.
\end{corollary}

\begin{proof}
If the conductor graph were disconnected, removing the intersections
between distinct graph components would disconnect a big open subset
of $X$. By $S_2$, the corresponding nonconstant idempotent would
extend to $X$, contrary to connectedness. When the graph has one
vertex, $S_2$ and nonnormality give a node in codimension one and hence
a loop.
Thus each normalization component has conductor, and the minimal
strata on the dlt models have dimension at most $d-1$.

Use the normalized forms from Step~2 of Theorem~\ref{slc:descent}.
An automorphism taking $i$ to $j$ induces a B-birational map
$g_i:Y_i\dashrightarrow Y_j$ with $g_i^*\theta_j=r\theta_i$.
By Lemma~\ref{slc:birational-residue} and \eqref{slc:within-pair}
we obtain $\psi:A_i\dashrightarrow A_j$ with $\psi^*\eta_j=r\eta_i$.
As in \eqref{slc:edge-character}, the selfmap
$\beta_j^{-1}\circ\psi\circ\beta_i$ acts on $\eta$ by $r$, so $r^L=1$.
Thus the automorphism fixes the descended generator. It spans the
space of sections since $X$ is connected, reduced and projective.
\end{proof}


\begin{proof}[Proof of Corollary~\ref{cor:ind-character-slc}]
(i) By Theorem~\ref{thm:ind-normal}(i), the rank hypotheses of
Theorem~\ref{ch:character-theorem} are satisfied. We obtain the
exponents $L(n,m)$ for klt pairs. Let $(X,B)$ be lc and non-klt,
and let $g^*\theta=c\theta$ for a B-birational self-map $g$ and a
degree-$m$ log generator $\theta$. Set $a=\lcm(2,m)$. On a crepant
dlt model the induced self-map acts on the pullback of
$\theta^{\otimes(a/m)}$ by $c^{a/m}$. By
Lemma~\ref{lem:central-residue-character} over a point, this is the
character of a B-birational self-map of a klt adjoint pair of dimension
$r<n$ in degree $a$. Hence $c^{(a/m)L(r,a)}=1$, and we can take
$$
 L_{\mathrm{lc}}(n,m)
 =\lcm\left(L(n,m),\frac{a}{m}\lcm_{0\le r<n}L(r,a)\right).
$$

\textup{(ii)} By Theorem~\ref{thm:pre-global-acc} applied to the
normalization pairs with coefficients in $\Phi\cup\{1\}$, an even
integer $q=q(d,\Phi)$ clears their boundary denominators.
By Proposition~\ref{prop:normal-lc-index}, each component has
principal degree $M(d,q)$. We use Steps~1 and~2 of the proof of
Theorem~\ref{slc:descent} in this degree. The adjoint boundary on
$A$ has coefficients in $\Gamma_q$ by iterated adjunction.
If $A$ is a point, then $h_e$ fixes $\eta$. Otherwise the same
holds by Proposition~\ref{prop:normal-lc-index} since
$M(\dim A,q)\mid M(d,q)$. Thus $r_e=1$ in \eqref{slc:edge-character}.
Step~3 with $L=1$ proves descent with $c_{\mathrm{slc}}(d,\Phi)=M(d,q)$.
\end{proof}


\begin{remark}\label{rem:normal-nonzero-boundary-ranks}
In Proposition~\ref{prop:normal-lc-index}, suppose that $(X,B)$
is klt, $B\ne0$ and $qB$ is integral.
We only need the canonical Hodge-rank bounds in dimensions less
than $n$. Indeed, the cyclic cover is quasi-\'etale, so $B_Y\ne0$.
In the product decomposition in the proof of
Theorem~\ref{ch:character-theorem}, all the boundary comes from the
rationally connected factor.  Thus its dimension $r$ is
positive, and the same proof works with
$$
 \begin{aligned}
 R_+(n,q)&=\max_{1\le r\le n}
             B_{\mathrm{rc}}(r,q)B_{n-r},\\
 N_+(n,q)&=\lcm\{e\ge1:\varphi(e)\le R_+(n,q)\},\\
 L_+(n,q)&=\frac{N_+(n,q)}{\gcd(N_+(n,q),q)}.
 \end{aligned}
$$
Hence $qL_+(n,q)(K_X+B)\sim0$, and
only $B_0,\ldots,B_{n-1}$ occur in this formula.
\end{remark}

\begin{corollary}\label{slc:normal-to-slc}
Fix $d$ and a finite set $\Phi\subset[0,1]\cap\Q$. Assume a common
principal degree for normal projective lc pairs of dimension $d$ with
$K+B\sim_\Q0$ and coefficients in $\Phi\cup\{1\}$. Assume also the
character bounds \eqref{slc:character} in dimensions at most $d-1$.
Then projective slc pairs of dimension $d$ with $K+B\sim_\Q0$ and
coefficients in $\Phi$ have a common principal degree.
\end{corollary}
\begin{proof}
Apply Theorem~\ref{slc:descent} to the normalization with an even
common multiple of the normal degree and the denominators in $\Phi$.
\end{proof}


\paragraph*{Descent when the minimal strata have dimension at most one}
\label{slc:small-strata-subsection}

For low coregularity, descent in a degree independent of the ambient
dimension is known \cite[Theorems~4.9 and~4.11]{FFMPCoreg}.
Here the character calculation on curves leads to an explicit degree.

\begin{corollary}\label{slc:small-strata}
Let $(X,B)$ be a projective slc pair of pure dimension $d\ge1$,
with $B\ge0$, and let $(X_i,\Delta_i)$ be its normalization
pairs, including the reduced conductor. Suppose that
$$
 m(K_{X_i}+\Delta_i)\sim0\qquad(i\in I)
$$
for one integer $m>0$.
For every component meeting the conductor, assume that a projective
crepant dlt modification $(Y_i,\Gamma_i)$ has all its minimal
strata of dimension at most one. Set
$$
 q(1)=12,\qquad
 q(m)=m\lcm(1,\ldots,2m-1)\quad(m\ge2).
$$
Then $q(m)(K_X+B)\sim0$ as a principal Cartier divisor.
\end{corollary}

\begin{proof}
Set $g(m)=q(m)/m$, which is even, and take log generators $\alpha_i$
of degree $m$. Apply Steps~1 and~2 of Theorem~\ref{slc:descent}
to $\theta_i=\alpha_i^{\otimes2}$, taking square roots of the
rescaling constants for the $\alpha_i$. On the fixed minimal stratum
$A$ we can take $\eta=\alpha_A^{\otimes2}$, where $\alpha_A$ is an
ordered residue of degree $m$. By adjunction on a divisible even
power, $\Div_A\alpha_A=-m\Gamma_A$. In \eqref{slc:edge-character},
$r_e=1$ for a point and $r_e=\chi_m(h_e)^2$ for a curve, where
$h_e^*\alpha_A=\chi_m(h_e)\alpha_A$. By Lemma~\ref{ch:curve-character},
$r_e^{g(m)/2}=1$ in both cases. Step~3 gives descent in degree
$2m\cdot g(m)/2=q(m)$.
\end{proof}

\subsection{Denominators and torsion of the moduli part}\label{sec:log-applications}
The moduli bounds below will control the Iitaka degrees and volumes
of lc pairs in Corollary~\ref{cor:liv-lc}.
\paragraph*{Arbitrary principal degree}

Suppose that integers $L(r,a)$ satisfy the character bound
\eqref{slc:character}, and set $L(0,a)=1$.
For $d>0$ and $m>0$, we define
\begin{equation}\label{eq:logcbf-lc-denominator}
 \begin{aligned}
 a&=\lcm(m,2),\\
 p(d,m)&=a\lcm_{0\le r\le d}L(r,a),\\
 p_-(d,m)&=a\lcm_{0\le r<d}L(r,a).
 \end{aligned}
\end{equation}
In relative dimension zero, we set $p(0,m)=m$.

\begin{theorem}\label{thm:logcbf-lc-denominator}
Let $f:(X,B)\to Z$ be a contraction of relative dimension $d$ whose
geometric generic fibre is an effective lc pair. Fix a degree-$m$ presentation
as in \eqref{eq:logcbf-lc-presentation}.

Assume the character assertions \eqref{slc:character} in degree
$a=\lcm(m,2)$ for $0\le r\le d$.
Then the moduli b-divisor normalized by
\eqref{eq:logcbf-lc-presentation} satisfies
$$
 p(d,m)\bM_f\quad\text{is b-Cartier}.
$$
If $S$ is a minimal source of the geometric generic pair and
$\dim S\le c$, then the character assertions for $0\le r\le c$ suffice
and one can take
\begin{equation}\label{eq:logcbf-source-multiple}
 a\lcm_{0\le r\le c}L(r,a).
\end{equation}
In particular, if the geometric generic pair is not klt, then $d>0$,
only the assertions for $r<d$ are needed, and $p_-(d,m)$ suffices.

If $m=1$, the character hypotheses may instead be replaced by the
canonical Hodge-rank bounds $B_s$ for $1\le s\le d$. With the notation
\eqref{eq:canonical-moduli-denominators}, $Q_d\bM_f$ is b-Cartier.
For a minimal source of dimension at most $c$, only the
ranks for $1\le s\le c$ are needed and $Q_c$ suffices. In particular,
$Q_{d-1}$ suffices in the non-klt case. For $d=0$ the denominator is one.
\end{theorem}

\begin{proof}
For $d=0$ or $Z$ a point the claim follows directly from
\eqref{eq:logcbf-lc-presentation}. In the reduction to a curve in
Subsection~\ref{subsec:relative-residue-denominators}, take a dlt
modification over a dense open subset and mark a minimal horizontal
stratum of smallest relative dimension if the generic pair is not klt.
A general complete intersection preserves its relative dimension and
the simple normal crossings at its generic point. The geometric
generic pair over the curve thus has a minimal source of dimension
at most $c$. Apply Proposition~\ref{prop:inertia-weight} with $e=1$
and $w_u(\phi)=\coeff_P M_W$. Take $c=d$ in general and $c=d-1$
in the non-klt case.
\end{proof}

By Theorem~\ref{ch:character-theorem}, the canonical Hodge rank bounds
through dimension $d$ suffice for all the character bounds in
Theorem~\ref{thm:logcbf-lc-denominator}.

\paragraph*{Numerically trivial moduli}\label{subsec:glcbf-numerically-trivial}
Floris bounds the torsion in terms of the Betti numbers of root covers
\cite[Theorem~1.3]{FlorisInductive}.

\begin{theorem}\label{thm:glcbf-uniform-torsion}\label{cor:logcbf-lc-uniform-torsion}
Let $f:(X,B)\to Z$ and its degree-$m$ presentation be as in
Theorem~\ref{thm:logcbf-lc-denominator}, with $X$ and $Z$ projective.
If $d=0$, then $m\bM_f\sim0$. For $d>0$, let $r$ be the dimension
of a minimal source of the geometric generic pair and let $a=\lcm(m,2)$.
Suppose that $r=0$ or that $\bM_f$ is numerically trivial on a smooth
projective model where it descends. Then
$$
 aL(r,a)\bM_f\sim0,
$$
where $L(r,a)$ is the character bound in \eqref{slc:character}.
For $r\le c$, the multiple in \eqref{eq:logcbf-source-multiple} thus
annihilates $\bM_f$. This is $p(d,m)$ for $c=d$,
and $p_-(d,m)$ suffices for a non-klt geometric generic pair.
For a klt geometric generic pair the degree-$m$ character bound gives
$mL(d,m)\bM_f\sim0$.
\end{theorem}

\paragraph*{Comparison with a horizontal lc centre}

We compare the thresholds for a minimal horizontal lc centre with
those of the ambient fibration, allowing arbitrary vertical boundary
coefficients. See \cite[Section~4]{FG} and
\cite[Lemma~3.35 and Theorem~3.38]{Hu20}.

\begin{lemma}\label{lem:generic-lc-moduli-comparison}
Let $f:X\to Z$ be a contraction of projective varieties and $B$ a
$\Q$-divisor on $X$, possibly negative along vertical divisors.
Suppose the geometric generic pair is effective, lc and not klt, and fix
$$
 K_X+B+\frac1m\Div\psi=f^*D_Z,
 \qquad \psi\in\C(X)^*,\quad m>0,
 \quad D_Z\text{ $\Q$-Cartier}.
$$
Over a dense open $U\subset Z$ where the pair is effective lc,
take a crepant dlt modification and a minimal horizontal lc centre $W_U$.
Let $\nu:T\to Z$ be the normalization in the function field of the
Stein factor of $W_U\to U$, and let $g:W\to T$ be a normal
projective compactification of this fibration.
Let $\Theta_W$ be one iterated residue of the fixed rational
$m$-canonical form $\theta^{\otimes m}\psi$, where
$K_X=\Div\theta$, and define
\begin{equation}\label{eq:generic-lc-centre-boundary}
 B_W=g^*\nu^*D_Z-\frac1m\Div\Theta_W.
\end{equation}
Then the geometric generic pair of $g$ is effective klt, and its
moduli b-divisor for this presentation satisfies
$$
 \bM_g=\nu^*\bM_f.
$$
On any model of $T$, the discriminant of $g$ equals that of the
crepant base change of $f$ to this model, with the same base divisor.
\end{lemma}

\begin{proof}
By adjunction on the dlt open set, the geometric generic pair is
effective and klt.
Equation~\eqref{eq:generic-lc-centre-boundary} makes $K_W+B_W$
$\Q$-Cartier and defines its crepant pullback on each model.
The residue identity in degree $m$ follows by taking a divisible
power and dividing the divisor identity by that power
\cite[Definition~13]{KollarSources}.

Let $Q$ be a prime over $T$ restricting to $e\ord_P$ on $\C(Z)$.
Work on base models carrying these primes, and take the crepant
base change of the ambient fibration to the model of $T$. Use the
pullback $\Theta$ of $\theta^{\otimes m}\psi$ and the pullback
$D_T$ of $D_Z$. The inclusion $\C(T)\subset\C(W)$ singles out a
component of $W\times_Z T$ birational to $W$. The base change is
\'etale over a dense open subset. Hence the corresponding horizontal
stratum has residue $\Theta_W$ up to sign.

Write $t_P,t_Q$ for the thresholds of the ambient fibration before
and after base change. For parameters $p,q$ of $P,Q$ and valuations
with $\ord_{E'}|_{\C(X)}=r\ord_E$, Hurwitz gives
$$
 a(E',X_T,B_{X_T})=r a(E,X,B),\qquad
 e\ord_{E'}q=r\ord_E p .
$$
A valuation computing $t_P$ extends over the given $Q$. Indeed, pass
to a Galois closure of the base extension. By geometric integrality
of the generic fibre, the Galois group acts on the compositum over
$\C(X)$ and permutes the primes above $P$ transitively. Move an
extension to a prime over $Q$ and restrict back. Thus $t_Q=e t_P$.

Use Lemma~\ref{lem:semistable-threshold-model} near $\eta_Q$, keeping
the generic point of the horizontal stratum. On the dlt model
$\pi:(Y,\Gamma)\to T$ we have
$$
 \tfrac1m\Div_Y\Theta+\Gamma=\pi^*(D_T+t_Q Q),\qquad
 \Supp\pi^*Q\subset\lfloor\Gamma\rfloor .
$$
Let $S$ be the transform of the stratum and $B_S$ its adjoint boundary.
Taking residues along $S$ yields
$$
 \tfrac1m\Div_S\Theta_W+B_S=(\pi|_S)^*(D_T+t_Q Q).
$$
On a common resolution this is the crepant pullback of
\eqref{eq:generic-lc-centre-boundary} with $t_Qg^*Q$ added to the
boundary. The proper surjective map $S\to T$ has a nonempty fibre
over $\eta_Q$. Each component there is a stratum of the dlt pair
and has coefficient one in $B_S$. Its fibre multiplicity need only
be positive. The threshold on $S$ is zero, so the threshold on
$(W,B_W)$ is $t_Q$. Since
$$
 \coeff_Q K_T+1-t_Q=e(\coeff_P K_Z+1-t_P)
$$
for compatible base forms, subtraction from $D_T$ proves the
equality of moduli b-divisors.
\end{proof}

\begin{proof}[Proof of Theorem~\ref{thm:glcbf-uniform-torsion}]
For $Z$ a point or $d=0$ the conclusion follows from
\eqref{eq:logcbf-lc-presentation}. We can assume $d>0$ and replace
$Z$ by a smooth projective model determining $\bM_f$.

In the klt case let $g=f$, $T=Z$, $\nu=\operatorname{id}_Z$ and $r=d$.
Otherwise take a minimal horizontal lc centre of relative dimension $r$
with Stein factorization $W\xrightarrow{g}T\xrightarrow{\nu}Z$ as in
Lemma~\ref{lem:generic-lc-moduli-comparison}. In both cases $g$ has
klt geometric generic pair and $\bM_g=\nu^*\bM_f$.

After a generically finite base change $S\to T$ with $S$ smooth
projective, the family is a product with fibre $(F,\Delta_F)$ over a
dense open subset. For $r=0$ the map $g$ is birational, so a resolution
of $T$ suffices. For $r>0$, by \cite[Theorem~3.3]{AmbroModuli} the
family comes after base change from one with big moduli. Since
$\bM_g\equiv0$, its base is a point.

Let $\pi:S\to Z$ be the composite. We write $K_X=\Div\theta$ and
$K_Z=\Div\kappa_Z$ for the divisors defining $M_Z$, and let
$\kappa_S=\pi^*\kappa_Z$. For $\Phi=\theta^{\otimes a}\psi^{a/m}$
let $\Xi$ be the pullback of $\Phi$ in the klt case and of
the degree-$a$ residue of $\Phi$ on $W$ otherwise.
Dividing $\Xi$ by $\kappa_S^{\otimes a}$ and restricting to a general
fibre gives a degree-$a$ log generator $\vartheta$ on $(F,\Delta_F)$.
We have
\begin{equation}\label{eq:moduli-torsion-product-form}
 \Xi=c(s)(\vartheta\boxtimes\kappa_S^{\otimes a}),
 \qquad c\in\C(S)^*.
\end{equation}
Indeed, the ratio of the two forms has zero divisor on the proper
geometrically integral generic fibre. By \eqref{eq:moduli-torsion-product-form}, the crepant
boundary on $F\times S$ is
$\operatorname{pr}_F^*\Delta_F+\operatorname{pr}_S^*E$, where
$E=\pi^*D_Z-K_S-a^{-1}\Div c$ and $K_S=\Div\kappa_S$.
The sub-lc threshold over a prime $P$ on $S$ is $1-\coeff_P E$.
Thus $E$ is the discriminant, and moduli comparison and base change give
\begin{equation}\label{eq:moduli-torsion-product-divisor}
 \frac1a\Div c=\pi^*D_Z-K_S-E=\pi^*M_Z.
\end{equation}

Take any two points $s,s'$ over a general $z\in Z$, where $\pi$
is finite \'etale and the product description holds. In the
non-klt case, the two product identifications realize $(F,\Delta_F)$
on minimal lc centres of the same dlt fibre over $z$. After dividing
out the common base form $\kappa_Z^{\otimes a}$, the residues are
$c(s)\vartheta$ and $c(s')\vartheta$. Since $a$ is even, Koll\'ar's comparison
\cite[Proposition~14]{KollarSources} gives a B-birational selfmap $h$
of $(F,\Delta_F)$ with $h^*\vartheta=(c(s)/c(s'))\vartheta$.
In the klt case, the two identifications with the same fibre give
the same identity without any parity condition.

By \eqref{slc:character}, $c^L$ is constant on general fibres of $\pi$
for $L=L(r,a)$, with $L=1$ for $r=0$. By separability $c^L=\pi^*v$ for some
$v\in\C(Z)^*$. Equation~\eqref{eq:moduli-torsion-product-divisor}
then gives $\Div v=aL(r,a)M_Z$. In the klt case, the same argument
in degree $m$ gives $mL(d,m)M_Z\sim0$.
\end{proof}

\paragraph*{One degree for the fibre and the moduli part}
For the standard coefficients
$\Phi_{\mathrm{st}}=\Gamma_1=\{1\}\cup\{1-1/h:h\in\N\}$ we use
the canonical Hodge ranks directly. For bounds in terms of
source dimension see \cite[Theorem~6]{FFMPCoreg}.

\begin{corollary}\label{cor:standard-source-bounds}
Fix a nonnegative integer $c$. Suppose that one of the following holds.
\begin{enumerate}[label=\textup{(\alph*)}]
\item $q=1$ and the canonical Hodge rank bounds $B_j$ hold for
$1\le j\le c$. Set $N=Q_c$ as in \eqref{eq:canonical-moduli-denominators}.
\item $q$ is a positive even integer and \eqref{slc:character} holds
in degree $q$ for $0\le j\le c$. Set $N=M(c,q)$.
\end{enumerate}
Then the following hold.
\begin{enumerate}[label=\textup{(\roman*)}]
\item If $(F,B_F)$ is a projective lc pair with
$\coeff B_F\subset\Gamma_q$, $K_F+B_F\sim_\Q0$ and a minimal
source of dimension at most $c$, then $N(K_F+B_F)\sim0$.
\item Let $f:X\to Z$ be a contraction of projective varieties with
a degree-$m$ presentation \eqref{eq:logcbf-lc-presentation}
for $K_X+B$, where $B$ is a $\Q$-divisor.
If the geometric generic pair satisfies the hypotheses of \textup{(i)},
then for $p=\lcm(m,N)$ the b-divisor $p\bM_f$ is b-Cartier and b-nef.
If $\bM_f$ is numerically trivial on a projective determination,
then $p\bM_f\sim0$.
\end{enumerate}
\end{corollary}
\begin{proof}
\textup{(i)} For a point the claim is immediate. For even $q$ it follows
from Proposition~\ref{prop:normal-lc-index}. Suppose $q=1$.
For the least principal degree $s$, take the cyclic cover constructed
in that proof. A prime of coefficient $1-1/h$ has ramification
index $h$ and crepant coefficient zero. At a prime of coefficient
one the crepant coefficient is one. In the non-klt case the cover is
\'etale at the generic point of a smallest stratum on a dlt model.
Thus in both cases the cover has a minimal source of dimension $j\le c$.
The degree-one log generator gives a top form on the source as
explained after Lemma~\ref{lem:central-residue-character}. Hence the
source is canonical with principal canonical divisor.

The deck generator acts by a primitive $s$th root on the log generator.
In the klt case its order divides $Q_c$ by Lemma~\ref{ch:eigenvalue}.
Otherwise, by Lemma~\ref{lem:central-residue-character}, the square
of this character occurs on the square of the top form of the source.
For $j>0$ the order of the square divides $a_j/\gcd(a_j,2)$ by
Lemma~\ref{ch:eigenvalue}. For $j=0$ the square is trivial.
Thus $s\mid Q_c$.

\textup{(ii)} If $f$ is birational, then $m\bM_f\sim0$.
Otherwise let $s$ be the least positive integer for which $sq$
is a principal degree on the geometric generic fibre. By \textup{(i)}
and division with remainder, $s\mid N/q$. Take a degree-$sq$ presentation
with function $\psi_{sq}$ and base divisor $D_{sq}$, and let $\pi:Y\to X$
be the normalization in $t^s=\psi_{sq}$. On the geometric generic fibre
$\psi_{sq}$ is not an $\ell$th power for any prime $\ell\mid s$, by
minimality. Thus $f\pi$ has geometrically integral generic fibre.
As in \textup{(i)}, the geometric generic cover has effective lc
boundary and a minimal source of dimension at most $c$. For
$K_Y+B_Y=\pi^*(K_X+B)$ we have a degree-$q$ presentation
$$
 K_Y+B_Y+\tfrac1q\Div t=(f\pi)^*D_{sq}.
$$
Finite crepant pullback multiplies log discrepancies and fibre
multiplicities by the same ramification index. Thus the two
presentations give the same thresholds and moduli b-divisor $\bM_{sq}$.

By Theorem~\ref{thm:logcbf-lc-denominator}, $N\bM_{sq}$ is b-Cartier.
Suppose $\bM_{sq}$ is numerically trivial. For even $q$,
Theorem~\ref{thm:glcbf-uniform-torsion} in degree $q$ yields
$N\bM_{sq}\sim0$. For $q=1$, write $v$ for the function in
\eqref{eq:moduli-torsion-product-divisor} for the cover in degree two.
As in \textup{(i)}, every character on the square of the source form
has order dividing $Q_c/2$. Hence $v^{Q_c/2}$ descends to $Z$ and
$Q_c\bM_{sq}\sim0$.

Let $\psi_m$ be the function of the given presentation. Comparing the
two generators in degree $p$ on the generic fibre, we have
$$
 \psi_m^{p/m}/\psi_{sq}^{p/(sq)}=f^*b,\quad b\in\C(Z)^*,
 \qquad p(\bM_f-\bM_{sq})=\overline{\Div b}.
$$
Since $N\mid p$, this proves both claims for $p\bM_f$.
The b-nefness follows from the canonical bundle formula.
\end{proof}

\begin{corollary}\label{cor:glcbf-dcc-denominator}
Let $d>0$ and let $\Phi\subset[0,1]$ be a rational DCC set.
Let $f$ be an lc-trivial fibration of normal projective varieties
whose geometric generic pair is effective lc of dimension $d$ with
coefficients in $\Phi$. Then we can take $m=c(d,\Phi)$ as in
Corollary~\ref{cor:ind-normal-index} so that $m\bM_f$ is b-Cartier
for any degree-$m$ presentation.
\end{corollary}
\begin{proof}
For the even common denominator $q$ in the proof of
Corollary~\ref{cor:ind-normal-index} we have $m=M(d,q)$.
Now use Corollary~\ref{cor:standard-source-bounds} with $c=d$.
\end{proof}

\paragraph*{Rationally connected bases}

\begin{corollary}[{\cite[Proposition~2.4]{OAIndex}}]\label{cor:klt-comparison-bases}
Let $h:V\to Y$ be a
contraction of projective varieties with $V$ klt of dimension $n$,
$K_V\sim_\Q0$ and $0<\dim Y<n$. If a smooth resolution of $Y$ is
rationally connected, then $Y$ is isomorphic in codimension one to a
member of a bounded family depending only on $n$.
\end{corollary}
\begin{proof}
By Corollary~\ref{prop:hi-rank-to-index} there is a uniform $q$ for
which $K_V+q^{-1}\Div\psi=0$. For this presentation
$K_Y+B_Y+M_Y=0$, and Theorem~\dimthm{thm:ind-cbf}{n}\textup{(i)} gives a
uniform $p$ with $p\bM$ b-Cartier. By Lemma~\ref{lem:cb-cartier-discrepancy}
the base is generalized $1/p$-lc. The boundedness argument of
Theorem~\dimthm{thm:ind-cbf}{n}\textup{(ii)} proves the claim.
\end{proof}

\paragraph*{Weights over a curve}
Use the notation of Proposition~\ref{prop:inertia-weight} over a smooth
projective curve $C$. Write $d=\dim V$, denote the marked point by
$c$ and its parameter by $z$.

\begin{corollary}[{\cite[Theorem~4.2]{OALogIitaka}}]\label{cor:curve-form-weight}
Let $p(d,m)$ be as in \eqref{eq:logcbf-lc-denominator}, with
$p(0,m)=m$. Then $p(d,m)w_z(\phi)\in\Z$.
\end{corollary}
\begin{proof}
If $d=0$, the form is a rational function on $C$ and
$mw_z(\phi)=\ord_c\phi$. Otherwise take $e=1$ in
Proposition~\ref{prop:inertia-weight} and use
Theorem~\ref{ch:character-theorem} in dimensions at most $d$.
\end{proof}

\begin{corollary}[cf. {\cite[Proposition~4.5]{OALogIitaka}}]\label{cor:original-curve-dlt-weight}
Keep the notation of Proposition~\ref{prop:inertia-weight} and assume
$d>0$. Then there is a contraction $f:N\to C$ with generic fibre birational to $V$
and an effective horizontal boundary $H$ such that, for $T=(f^*c)_{\rm red}$,
the pair $(N,T+H)$ is $\Q$-factorial dlt, $K_N+T+H\sim_{\Q,C}0$, and
near $T$ one has
$$
 \tfrac1m\Div_N\Omega+T+H=w_z(\phi) f^*c .
$$
In particular, $\Div(\phi)=-mH_\eta$ on the generic fibre $N_\eta$.
If every coefficient of $H$ is less than one, $(N_\eta,H_\eta)$ is
geometrically klt.
\end{corollary}
\begin{proof}
Apply Lemma~\ref{lem:semistable-threshold-model} to $\Sigma=\{c\}$.
By \eqref{eq:threshold-model} the coefficient at $c$ is $w_z(\phi)$.
The generic pair is dlt and is klt if its round-down vanishes.
\end{proof}

\subsection{Iitaka fibrations and volumes of log canonical pairs}
\label{subsec:liv-semiample}

Let $D$ be a $\Q$-divisor on a normal projective variety $X$.
For each $j>0$ with $V_j(D)\ne0$, let $\mathcal F_j(D)$ be the
subfield of $k(X)$ generated by the ratios of nonzero sections in
$V_j(D)$. Let $K(D)$ be the field generated by all the $\mathcal F_j(D)$.
For $\kappa(D)\ge0$, we write
\begin{equation}\label{eq:log-iitaka-volume}
 \operatorname{Ivol}(D)=
 \limsup_{k\to\infty}
 \frac{h^0(X,\cO_X(\lfloor kD\rfloor))}{k^{\kappa(D)}/\kappa(D)!}.
\end{equation}

For conditional results assuming a uniform canonical bundle formula,
see \cite[Proposition~3.1 and Theorem~1.4]{CHJiL} and
\cite[Lemma~3.1]{CHWL}.

\begin{corollary}\label{cor:liv-lc}\label{thm:intro-log-iitaka}
Fix $n>0$ and a rational
DCC set $\Phi\subset[0,1]$. Consider projective lc pairs $(W,B_W)$ of
dimension $n$ with $B_W\ge0$, $\coeff(B_W)\subset\Phi$ and
pseudo-effective $D=K_W+B_W$. Then the following hold.
\begin{enumerate}[label=\textup{(\roman*)}]
\item There is an integer $N=N(n,\Phi)>0$ such that for every positive
multiple $k$ of $N$, the complete system $|\lfloor kD\rfloor|$
is nonempty and defines the Iitaka fibration of $D$.
\item The numbers $\operatorname{Ivol}(D)$ satisfy the DCC, and
$\operatorname{Ivol}(D)\ge N^{-\kappa(D)}$.
\end{enumerate}
Both assertions hold over any algebraically closed field of
characteristic zero.
\end{corollary}

\begin{theorem}\label{thm:liv-semiample}
Fix $n,\Phi$ as in Corollary~\ref{cor:liv-lc}. Consider projective lc
pairs $(X,B)$ of dimension $n$ over an algebraically closed field of
characteristic zero with $\coeff B\subset\Phi$ and $D=K_X+B$ semiample.
Then the following hold.
\begin{enumerate}[label=\textup{(\roman*)}]
\item The numbers $\operatorname{Ivol}(D)$ in \eqref{eq:log-iitaka-volume}
satisfy the DCC.
\item There is an integer $N(n,\Phi)>0$ such that $V_k(D)\ne0$ and
$\mathcal F_k(D)=K(D)$ for every positive multiple $k$ of $N(n,\Phi)$.
\end{enumerate}
\end{theorem}

\begin{proof}
Over $\C$, let $f:X\to Z$ be the contraction of $D=K_X+B$,
so $D\sim_\Q f^*L$ for an ample $\Q$-Cartier $L$ and
$b=\dim Z=\kappa(D)$. If $b=0$, Corollary~\ref{cor:ind-normal-index}
bounds a principal degree, and $\operatorname{Ivol}(D)=1$.
If $b=n$, both assertions follow from \cite[Theorem~1.3(1) and~(3)]{HMXACC}.
Suppose $0<b<n$.

\smallskip\noindent
\emph{Step 1. The normalized adjunction formula.}
By Corollary~\ref{cor:glcbf-dcc-denominator} we can take
$m=c(n-b,\Phi)$ in \eqref{eq:logcbf-lc-presentation} so that
$m\bM$ is b-Cartier. We have
$$
 D+\tfrac1m\Div\psi=f^*D_Z,\qquad D_Z=K_Z+B_Z+M_Z\sim_\Q L .
$$
The divisor $D_Z$ is ample. The canonical bundle formula defines a
generalized lc pair $(Z,B_Z,\bM)$ with b-nef moduli part.
By Lemma~\ref{lem:cb-discriminant-set} with $\Phi\cup\{0\}$,
the coefficients of $B_Z$ belong to a rational DCC set $\Lambda$
depending only on $m$ and $\Phi$.

\smallskip\noindent
\emph{Step 2. Complete rounded systems.}
We compare section ratios as in \cite[Section~8]{OALogIitaka}.
For each residue class modulo $m$ containing a positive degree with
sections, we fix one such degree $a$ and a nonzero $t_a\in V_a(D)$.
For $k\equiv a\pmod m$ we have
$$
 \lfloor kD\rfloor+(m-1)\lfloor aD\rfloor
 \le\lfloor(k+(m-1)a)D\rfloor .
$$
Hence multiplication by $t_a^{m-1}$ embeds $V_k(D)$ in
$V_{k+(m-1)a}(D)$ and preserves section ratios. The new degree is
divisible by $m$, so by \eqref{eq:liv-exact-sections} every ratio
belongs to $f^*\C(Z)$.

By Theorem~\ref{thm:pre-effective-birationality} on the generalized
lc base, $|\lfloor kD_Z\rfloor|$ is birational for every positive
multiple of a degree depending only on $b,m,\Lambda$. For every
positive common multiple $k$ of that degree and $m$,
\eqref{eq:liv-exact-sections} gives $\mathcal F_k(D)=f^*\C(Z)=K(D)$.
Taking a common multiple over $b$ proves \textup{(ii)}.

\smallskip\noindent
\emph{Step 3. The volume in all degrees.}
The shifts $(m-1)a$ in Step~2 take only finitely many values.
Hence in \eqref{eq:log-iitaka-volume} we can take the upper limit over
multiples of $m$. By \eqref{eq:liv-exact-sections} and homogeneity
of volume,
\begin{equation}\label{eq:liv-volume}
 \operatorname{Ivol}(D)
 =\limsup_{\ell\to\infty}\frac{b!\,\dim V_\ell(mD_Z)}{(m\ell)^b}
 =m^{-b}\vol(mD_Z)=\vol(D_Z).
\end{equation}
By \cite[Theorem~1.1]{BirVolumes}, these volumes satisfy the DCC
for generalized lc pairs $(Z,B_Z,\bM)$ with coefficients in
$\Lambda\cup\{1/m\}$ and nef Cartier divisor $mM_Y$ on a model
$Y$ where $\bM$ descends.

The field-extension observation in Section~\ref{sec:preliminaries}
preserves the degrees and the dimensions in the volume formula.
\end{proof}

\paragraph*{Passage to good minimal models}
\label{subsec:liv-good-models}

\begin{lemma}\label{lem:liv-birational-sections}
Let $D_W,D_X$ be $\Q$-Cartier divisors on birational normal
projective varieties $W,X$. Suppose that, on a common resolution with
maps $p:U\to W$ and $q:U\to X$,
$$
 p^*D_W=q^*D_X+E,\qquad E\ge0,
 \qquad E\text{ is exceptional over }X.
$$
Then, inside their common rational function field,
$$
 H^0(W,\cO_W(\lfloor kD_W\rfloor))
 =H^0(X,\cO_X(\lfloor kD_X\rfloor))
 \qquad(k>0).
$$
\end{lemma}
\begin{proof}
For a rational function $u$, membership in $V_k(D_W)$ means
$\Div u+kD_W\ge0$. Pulling back and pushing to $X$ gives
$\Div u+kD_X\ge0$ since $q_*E=0$. Conversely, pull back the latter
inequality, add $kE$ and push to $W$.
\end{proof}

\begin{proof}[Proof of Corollary~\ref{cor:liv-lc}]
We may work over $\C$ by Section~\ref{sec:preliminaries}.
Let $(X,B_X)$ be a good log minimal model of $(W,B_W)$. Its boundary coefficients
belong to $\Phi\cup\{1\}$. On a common resolution
$p:U\to W$, $q:U\to X$, we write
$E=p^*(K_W+B_W)-q^*(K_X+B_X)$. The discrepancy inequalities give
$p_*E\ge0$ and $-E$ is nef over $W$, so $E\ge0$ by negativity.
Let $F$ be a prime on $U$ whose image on $X$ is a prime divisor.
If $F$ also maps to a prime divisor on $W$, the boundary coefficients
are equal, so $\coeff_F E=0$. If $X$ extracts $F$, its boundary
coefficient on $X$ is one, and
$$
 \coeff_F E=a(F,X,B_X)-a(F,W,B_W)=-a(F,W,B_W)\le0 .
$$
Since $E\ge0$, we have $q_*E=0$. By Lemma~\ref{lem:liv-birational-sections}
the two pairs have the same rounded section spaces in all degrees.
In particular $\kappa(D)\ge0$. Theorem~\ref{thm:liv-semiample}
proves (i) and the DCC in (ii).

Let $q=\kappa(D)$. Since the dimension of the degree-$N$ image is $q$,
there are sections $s_0,\ldots,s_q\in V_N(D)$ with $s_0\ne0$ and
algebraically independent ratios $s_1/s_0,\ldots,s_q/s_0$.
The degree-$\ell$ monomials in these sections are linearly independent
in $V_{\ell N}(D)$. Hence $\dim V_{\ell N}(D)\ge\binom{\ell+q}{q}$
and $\operatorname{Ivol}(D)\ge N^{-q}$.
\end{proof}


\begin{corollary}[Iitaka fibrations with a bounded-dimensional stratum]
\label{cor:liv-bounded-source}
Fix an integer $s\ge1$ and a rational DCC set $\Phi\subset[0,1]$.
Consider projective lc pairs $(X,B)$ over $\C$ with coefficients in $\Phi$
and pseudo-effective $D=K_X+B$. Suppose that on some good dlt minimal
model a stratum of dimension at most $s$ dominates the Iitaka base.
We count the model itself as a stratum. Then there is an integer
$N=N(s,\Phi)>0$ such that the following hold.
\begin{enumerate}[label=\textup{(\roman*)}]
\item For every positive multiple $k$ of $N$, the system
$|\lfloor kD\rfloor|$ is nonempty and defines the Iitaka fibration of $D$.
\item The numbers $\operatorname{Ivol}(D)$ satisfy the DCC and
$\operatorname{Ivol}(D)\ge N^{-\kappa(D)}$.
\end{enumerate}
\end{corollary}

\begin{proof}
By Lemma~\ref{lem:liv-birational-sections}, we can work on the good dlt
model $(Y,\Delta)$ with Iitaka contraction $f:Y\to Z$. The coefficients of $\Delta$
belong to $\Phi'=\Phi\cup\{0,1\}$. Write $D_Y=K_Y+\Delta$ and $b=\dim Z$.
A stratum of dimension at most $s$ dominating $Z$ gives $b\le s$ and
a stratum of dimension at most $s-b$ on the geometric generic pair
$(F,\Delta_F)$. Thus for a minimal source $S$ of $(F,\Delta_F)$,
we have $\dim S\le s-b$.

Since $K_F+\Delta_F\sim_\Q0$, the coregularity of $(F,\Delta_F)$ is
the dimension of a smallest stratum on the dlt model. By
\cite[Definition~2.22 and Theorem~2]{FMPCoreg}, its coefficients belong
to a finite rational set depending only on $s,\Phi'$. Let $q$ be an even
common denominator of this set. Since $\coeff\Delta_F\subset\Gamma_q$,
by Corollary~\ref{cor:standard-source-bounds} we have
$$
              m(K_F+\Delta_F)\sim0,\qquad m=M(s-b,q).
$$
If $b=0$, every positive multiple of $m$ has a section and
$\operatorname{Ivol}(D)=1$.

For $b>0$ we take a degree-$m$ presentation as in
\eqref{eq:logcbf-lc-presentation}. The base $(Z,B_Z,\bM)$ is
generalized lc and $D_Z=K_Z+B_Z+M_Z$ is ample.
By Corollary~\ref{cor:standard-source-bounds}\textup{(ii)}
the b-divisor $m\bM$ is b-Cartier and b-nef.
By Lemma~\ref{lem:cb-discriminant-set}, the coefficients of $B_Z$
belong to a rational DCC set $\Lambda$ depending only on $m$ and
$\Phi'$. In Steps~2 and~3 of the proof of Theorem~\ref{thm:liv-semiample}
only $b,m,\Lambda$ enter the Iitaka degree and the volume DCC.
Taking a common multiple over $0\le b\le s$, including $m$ for $b=0$,
gives $N(s,\Phi)$. By the monomial count in the proof of
Corollary~\ref{cor:liv-lc}, $\operatorname{Ivol}(D)\ge N^{-\kappa(D)}$.
\end{proof}

More generally, let $f:X\to Z$ be the Iitaka contraction of a semiample
$K_X+B$ for a projective lc pair $(X,B)$ with a $\Q$-boundary $B$
and $\dim Z=b>0$. Suppose a degree-$p$
presentation has $p\bM_f$ b-nef and b-Cartier. If over each prime
divisor of $Z$ one component has boundary coefficient in a fixed
rational DCC set $\Phi$, then Lemma~\ref{lem:cb-discriminant-set}
and Steps~2 and~3 of the proof of Theorem~\ref{thm:liv-semiample} give a uniform Iitaka degree $N(b,p,\Phi)$
and the DCC for Iitaka volumes. We do not require the component to compute
the threshold.

\paragraph*{Iitaka fibrations over a curve}

\begin{corollary}\label{cor:source-curve-iitaka}
Fix $c\ge0$, assume the canonical Hodge-rank bounds through dimension
$c$ as in Corollary~\ref{cor:standard-source-bounds}, and set $p=Q_c$.
Let $(X,B)$ be a projective lc pair with a $\Q$-boundary $B$.
Suppose $D=K_X+B$ is semiample and $\kappa(D)=1$, and let $f:X\to C$
be the Iitaka contraction. Suppose
that the geometric generic pair has standard coefficients and a minimal
source of dimension at most $c$. Assume also that for each $P\in C$
there is a component $E$ of $f^*P$ with $\coeff_E B\in\Phi_{\mathrm{st}}$.
Then the positive numbers $\operatorname{Ivol}(D)$ satisfy the DCC,
and there is an integer $N=N(p)>0$ such that
$|\lfloor mD\rfloor|$ defines the Iitaka fibration for every positive
multiple $m$ of $N$.

Moreover, for any degree-$p$ presentation over $C$,
if $\operatorname{Ivol}(D)\le V$, then
$$
 p\lceil V+2\rceil M_C
 \quad\text{is an integral basepoint-free divisor}.
$$
\end{corollary}
\begin{proof}
By Corollary~\ref{cor:standard-source-bounds} we have a presentation $D+p^{-1}\Div\psi=f^*L$ with
$L=K_C+B_C+M_C$ ample and $pM_C$ integral nef. If $\deg M_C=0$ then
$pM_C\sim0$. By \eqref{eq:liv-exact-sections} and \eqref{eq:liv-volume}
the degree-$m$ systems for $p\mid m$ come from $\lfloor mL\rfloor$
and $\nu:=\operatorname{Ivol}(D)=\deg L$.

For $P\in C$ let $t_P=1-\coeff_P B_C$ and let $E$ be as above,
of multiplicity $e$ in $f^*P$. If $\coeff_E B=1-1/r$, then by
\eqref{eq:liv-bounded-source-discriminant}
$$
 t_P=\frac{p-rj}{pre},\qquad 0\le p-rj\le p .
$$
Here $j=p(1-\coeff_E B-et_P)$ is an integer by
Lemma~\ref{lem:cb-discriminant-set}.
If $\coeff_E B=1$, then $t_P=0$.
Hence the coefficients of $B_C$ belong to $\Gamma_p$.
Its nonzero elements are at least $1/p$, since $p\ge2$. Thus
$$
 \nu=2g(C)-2+\sum b_i+\frac qp>0,
 \qquad b_i\in\Gamma_p\setminus\{0\},\quad q\in\Z_{\ge0}.
$$
Under any fixed upper bound for $\nu$, the genus, $q$, and the
number of nonzero $b_i$ are bounded. A finite sum of DCC sets is DCC,
so the numerical set of all positive expressions of this form is DCC
and depends only on $p$. Denote its minimum by $\delta_p>0$.

For $p\mid m$, only $mB_C$ contributes to rounding, and its support
has at most $p(\nu+2)$ points. Therefore
$$
 \deg\lfloor mL\rfloor\ge(m-p)\nu-2p.
$$
If $m\ge p+1+(2p+3)/\delta_p$, this degree is at least
$\nu+3\ge2g(C)+1$, so $|\lfloor mL\rfloor|$ is very ample.
Take $N$ to be any multiple of $p$ satisfying this inequality. The
section comparison then proves the Iitaka fibration claim for each positive
multiple of $N$.

Finally, suppose that $\nu\le V$. If $\deg M_C=0$, the last
claim follows from $pM_C\sim0$. Otherwise, $\deg(pM_C)\ge1$
and $2g(C)\le\nu+2\le V+2$, so
$$
 \deg\bigl(p\lceil V+2\rceil M_C\bigr)\ge2g(C).
$$
A line bundle of degree at least $2g(C)$ is globally generated.
\end{proof}

\begin{corollary}\label{cor:source-curve-degree-42}
Under the hypotheses of Corollary~\ref{cor:source-curve-iitaka},
suppose that $c=0$.
Then $\operatorname{Ivol}(D)\ge 1/42$, and $|\lfloor mD\rfloor|$ defines
the Iitaka fibration for every positive multiple $m$ of $42$.
Both the volume bound and the degree $42$ are sharp for each positive
relative dimension.
\end{corollary}

\begin{proof}
Here $p=Q_0=2$ and $\Gamma_2=\Phi_{\mathrm{st}}$. Since a minimal source
is a point, $2M_C\sim0$ by Theorem~\ref{thm:glcbf-uniform-torsion}.
Let $g=g(C)$ and let $b_1,\ldots,b_k$ be the positive coefficients
of $B_C$. Then
$$
 \nu=\operatorname{Ivol}(D)=2g-2+\sum_{i=1}^k b_i>0,\qquad
 \deg\lfloor 42L\rfloor=42(2g-2)+\sum_{i=1}^k\lfloor42b_i\rfloor.
$$
Every positive term is at least $1/2$. If $g\ge2$,
then $\nu\ge2g-2$ and $\deg\lfloor42L\rfloor\ge42(2g-2)$.
If $g=1$, there is a positive term, so $\nu\ge1/2$ and
$\deg\lfloor42L\rfloor\ge21$.

Suppose $g=0$. If $k\ge5$, then $\nu\ge k/2-2$ and
$\deg\lfloor42L\rfloor>42(k/2-2)-k\ge16$. If $k=4$, positivity
of $\nu$ forces some $b_i\ge2/3$. Hence $\nu\ge1/6$ and
$\deg\lfloor42L\rfloor>42/6-4=3$. Since $k\le2$ gives $\nu\le0$, it remains to consider $k=3$.
Write $b_i=1-1/e_i$, with $2\le e_1\le e_2\le e_3\le\infty$ and
$1/\infty=0$. Since $\sum_i 1/e_i<1$, if $e_1\ge3$ then $e_3\ge4$.
If $e_1=2$, then $e_2=3$ and $e_3\ge7$, or $e_2\ge4$ and $e_3\ge5$.
Hence $(e_1,e_2,e_3)$ dominates one of $(2,3,7)$, $(2,4,5)$
and $(3,3,4)$ coordinatewise. For these three triples the pairs
$(\nu,\deg\lfloor42L\rfloor)$ are $(1/42,1)$, $(1/20,1)$ and
$(1/12,3)$, respectively. Both quantities are nondecreasing in each
$e_i$, so $\nu\ge1/42$ and $\deg\lfloor42L\rfloor\ge1$.

In all genera $\deg\lfloor42L\rfloor\ge2g+1$. By superadditivity of
rounding down, the same bound holds at each positive multiple of $42$. These systems on $C$ are very ample, so
\eqref{eq:liv-exact-sections} proves the claim on $X$.

For sharpness take $(\PP^1,\frac12 P_1+\frac23 P_2+\frac67 P_3)$,
with distinct points $P_i$, and form its product with $r$ copies
of $(\PP^1,[0]+[\infty])$, for any $r>0$. The Iitaka fibration is
projection to the first factor, and the geometric generic pair has
a point as a minimal stratum. The adjoint divisors on the fibre
factors are principal Cartier, so in any degree the rounded
sections come from the base. The adjoint divisor on the base has degree $1/42$. For $0<m<42$,
the rounded divisor has degree at most $\lfloor m/42\rfloor=0$, so
its sections do not define the projection.
\end{proof}

\subsection{Boundedness of semi-log-canonical stable minimal models}
\label{subsec:stable-model-application}

A stable minimal model $(X,B),A$ consists of a connected projective
slc pair with $D=K_X+B$ semiample and effective $\Q$-divisors $B,A$
such that $(X,B+tA)$ is slc and $D+tA$ is ample for all sufficiently
small rational numbers $t>0$ \cite[Definitions~1.1 and~1.8]{BirMod}.

For $d>0$, a DCC set $\Phi\subset\Q_{\ge0}$, and
$\sigma\in\Q[t]$, let $\mathcal S_{\mathrm{slc}}(d,\Phi,\sigma)$
be the set of these models with $X$ of pure dimension $d$,
$\coeff(B),\coeff(A)\subset\Phi$, and
$$
 \vol(D+tA)=\sigma(t)\qquad(0<t\ll1).
$$
We do not restrict the volumes of $A$ on the general
fibres of the contraction defined by $D$.
As in \cite[Section~2.9]{BirMod}, we say that a set of such models
is bounded if there is an integer $r>0$ such that every model in it
has a very ample Cartier divisor $H$ with
$$
 H^d\le r,\qquad (K_X+B+A)\cdot H^{d-1}\le r.
$$
Since the positive coefficients in $\Phi$ are bounded away from
zero, the supports of the two divisors are then also bounded.

\begin{corollary}\label{cor:stable-model-boundedness}\label{cor:intro-stable-models}
Let $d>0$, let $\Phi\subset\Q_{\ge0}$ be a DCC set and let
$\sigma\in\Q[t]$. Then $\mathcal S_{\mathrm{slc}}(d,\Phi,\sigma)$
is bounded.
Moreover, the coefficients of $B$ and $A$ belong to a fixed
finite subset of $\Phi$, and there is a rational number $\tau>0$,
depending only on $d,\Phi,\sigma$, such that
$(X,B+\tau A)$ is slc and $K_X+B+\tau A$ is ample for every
model in this set. The two divisors $B,A$ can be kept as
separate markings in a bounded family.
\end{corollary}

\begin{proof}
The difference of $D+tA$ and $D$ shows that $A$ is $\Q$-Cartier.

\smallskip\noindent
\emph{Step 1. A uniform ample perturbation.}
Let $\nu:\bigsqcup_jX_j\to X$ be the normalization. We write
$$
 K_{X_j}+B_j=\nu^*(K_X+B)|_{X_j},\qquad
 A_j=\nu^*A|_{X_j}.
$$
Then $B_j$ is the strict transform of $B$ plus the reduced conductor,
and each $(X_j,B_j),A_j$ is an lc stable minimal model.
Let $\Phi^+=\Phi\cup\{1\}$. The coefficients of $B_j$ belong to
$\Phi^+\cap[0,1]$, and those of $A_j$ belong to $\Phi$. By
Theorem~\ref{thm:liv-semiample}, all the numbers
$\operatorname{Ivol}(K_{X_j}+B_j)$ belong to a rational DCC set $\Psi$
depending only on $d,\Phi$.

Since volume is additive under normalization, we have
$$
 \sum_j\vol(K_{X_j}+B_j+tA_j)=\sigma(t)\qquad(0<t\ll1).
$$
Hence, with weight one on each component, the disjoint
union belongs to the set $\mathcal{WS}_{\mathrm{lc}}(d,\Phi^+,\Psi,\sigma)$
of \cite[Section~5.1]{BirMod}. By Proposition~5.3 of that paper,
the coefficients of all $B_j$ and $A_j$ belong to a finite set, and
there is a uniform rational number $\tau_0>0$ such that
$$
 (X_j,B_j+\tau_0A_j)\text{ is lc},\qquad
 K_{X_j}+B_j+\tau_0A_j\text{ is ample}
$$
for every $j$. By the
normalization criterion for slc singularities
and the descent of ampleness under finite surjective morphisms, we
deduce the same assertions for $(X,B+\tau_0A)$. In particular, the
coefficients of the original $B,A$ belong to a finite set
$\Phi_0\subset\Phi$.

\smallskip\noindent
\emph{Step 2. Retaining both divisors.}
Choose a rational number $0<\tau\le\tau_0$ so that $(b,a)\mapsto b+\tau a$
is injective on $(\Phi_0\cup\{0\})^2$. The pair $(X,\Delta)$,
$\Delta=B+\tau A$, remains slc, and $D+\tau A$ is ample by convexity
with $D$ nef. Its volume is $\sigma(\tau)$ by polynomial equality.
Thus \cite[Theorem~1.1]{HMXModuli} bounds $(X,\Delta)$, as in
\cite[proof of Theorem~1.12]{BirMod}. Each coefficient of $\Delta$
recovers the two coefficients of $B,A$. Stratifying and marking the
boundary components gives a bounded family with both divisors.
\end{proof}

For the moduli denominator bounds leading to Birkar's boundedness
conjecture see \cite[Theorems~2.1 and~4.2, Lemma~7.3]{OALogIitaka}.

\subsection{Fibrations, finite covers and Seshadri constants}\label{subsec:equivariant-fibrations}

For a covering family of integral subvarieties of $V$, let
$\xi:V\dashrightarrow M$ be the quotient defined by the functions
constant on general members. For the geometric quotient by chains,
see \cite[Theorem~1.1]{CampanaQuotients}.
On the incidence variety, $k(M)$ is the intersection of $k(V)$ with
the function field of the parameter space. The latter is algebraically
closed in the incidence field since the generic member is geometrically
integral. Thus $\xi$ is a rational fibration. For finitely many families,
take the intersection of the subfields. We call the general fibre
closures of $\xi$ the leaves.

\begin{corollary}\label{cor:chains-compatibility}
Let $\xi:V\dashrightarrow M$ be the quotient above.
\begin{enumerate}[label=(\roman*)]
\item If a dominant rational map $f:V\dashrightarrow W$ takes general
members into leaves of a quotient $\eta:W\dashrightarrow N$, then
there is a unique dominant rational map $\bar f:M\dashrightarrow N$
with $\eta\circ f=\bar f\circ\xi$.
\item If a finite group $G$ acts on $V$ and takes general members
into leaves, then $G$ permutes the leaves and the induced map
$V/G\dashrightarrow M/G$ is a rational fibration whose general fibre
closures are the images of the leaves.
\end{enumerate}
\end{corollary}
\begin{proof}
For (i) we have $f^*k(N)\subset k(M)$ by definition.
In (ii) apply (i) to each $g\in G$ and regularize the action on $M$.
Any element of $k(V)^G$ algebraic over $k(M)^G$ belongs to $k(M)$,
hence to $k(M)^G$. The fibres over a general $G$-orbit in $M$ have
the same image in $V/G$.
\end{proof}

For a projective variety $T$ and a big Cartier divisor $D$ on $T$,
recall from Subsection~\ref{subsec:section-orders} that at a very
general smooth point $x\in T$,
$$
 \gamma(D;T)=\sup\left\{\frac{\ord_x s}{m}:
        m\in\N,\ 0\ne s\in H^0(T,mD)\right\}.
$$

\begin{corollary}[Fibrations and orders of vanishing]\label{cor:hr-high-rank-fibration}
Let $T$ be a projective $\Q$-factorial terminal variety of dimension
$n\ge2$ with $K_T\equiv0$. Then the following conditions are equivalent.
\begin{enumerate}[label=\textup{(\roman*)}]
\item There is a projective $\Q$-factorial variety $T'$ with a small
      crepant map $T\dashrightarrow T'$ and a contraction $T'\to Y$
      onto a projective variety with $0<\dim Y<n$.
\item There is a Cartier divisor $J$ on $T$ with $0<\kappa(T,J)<n$.
\item As $D$ runs through the big Cartier divisors on $T$,
      the ratios $\gamma(D;T)/\vol(D)^{1/n}$ are unbounded.
\end{enumerate}
If \textup{(i)} fails, all the ratios are at most $C_n$ from
Lemma~\ref{lem:hr-low-orders}.
\end{corollary}
\begin{proof}
For \textup{(i)}$\Rightarrow$\textup{(ii)}, let $J$ be a positive
multiple of the strict transform of the pullback of a very ample
divisor on the base, with $J$ Cartier. For \textup{(ii)}$\Rightarrow$\textup{(iii)}
replace $J$ by a multiple with $h^0(T,J)\ge2$. For a very ample $A$
and $l\in\Z_{>0}$, a section of $J$ through a very general point
gives
$$
 \gamma(A+lJ;T)\ge l,\qquad
 l^{-n}\vol(A+lJ)=\vol(J+A/l)\longrightarrow0.
$$
Suppose \textup{(i)} fails. Since $K_T\sim_\Q0$, a big Cartier
divisor $D$ has an ample model $P$ on a canonical variety $V$,
as in \eqref{eq:hr-ample-model}. Indeed a trivialization of $mK_T$
for some $m>0$ has divisor zero on $V$ and no pole on a common
resolution. Thus $K_V\sim_\Q0$ and $V$ is canonical. Removing the
fixed part preserves orders at a very general point, so
$$
    \gamma(D;T)=\gamma(P;V),\qquad \vol(D)=P^n .
$$
If $\gamma(P;V)>C_n\epsilon(P)$, the fibration of
Lemma~\ref{lem:hr-low-orders} contradicts Lemma~\ref{lem:hr-realization}.
Now use $\epsilon(P)\le(P^n)^{1/n}$.
\end{proof}

In particular, if \textup{(i)} fails and $K_T\sim0$, take an
ample $\Q$-divisor $P$ on $T$ with $1<P^n<2$. Then
$\epsilon(P)\ge1/C_n$ by
\eqref{eq:gamma-volume} and Lemma~\ref{lem:hr-low-orders}.
Without the induction on Hodge ranks,
Proposition~\ref{prop:diagonal-rank} bounds $r_{\mathrm H}(T)$
in this case by $C(n,1/(2C_n))$.

\paragraph*{Equivariant fibrations and finite covers}

\begin{corollary}[{\cite[Lemma~4.7]{OAFourfold}, \cite[Lemma~5.3]{OAIitaka}}]\label{cor:moving-general-type}
Let $V$ be a projective $\Q$-factorial terminal variety with
$K_V\sim_\Q0$. Suppose that every effective Weil divisor on $V$ of
positive Iitaka dimension is big. Let $\pi:Y\to V$ be a finite Galois
quasi-\'etale cover with group $G$. If $Y\dashrightarrow T$ is a
$G$-equivariant rational fibration with $0<\dim T<\dim Y$, then a
smooth projective model of the geometric generic fibre is of general type.
\end{corollary}
\begin{proof}
By Corollary~\ref{cor:hr-high-rank-fibration}, no small crepant
$\Q$-factorial model of $V$ admits a contraction onto a base of
intermediate dimension. The rational fibration descends to
$V\dashrightarrow T/G$ by Corollary~\ref{cor:chains-compatibility}(ii),
after regularizing the action on $T$. By Lemma~\ref{lem:hr-realization}
its very general fibre is of general type. The same holds for a
very general fibre on $Y$, which maps generically finitely onto
it. Thus the smooth geometric generic fibre is of general type
as well, by base change over a countable field of definition.
\end{proof}

\begin{corollary}[cf. {\cite[Theorem~6.1]{OAFourfold}, \cite[Proposition~6.1]{OAIitaka}}]\label{cor:equivariant-scalar-estimates}
Let $V$ be a projective canonical variety of dimension $n$
with $K_V\sim_\Q0$, and let a finite group $G$ act on $V$.
Suppose that for every $G$-equivariant rational fibration
$V\dashrightarrow T$ with $0<\dim T<n$, a smooth projective model
of the geometric generic fibre is of general type. Then for every ample
$\Q$-divisor $P$ with $g^*P\equiv P$ for $g\in G$, we have
$$
             \gamma(P;V)\le C_n\epsilon(P).
$$
In particular $\gamma(P;V)\le C_n(P^n)^{1/n}$ and
$\epsilon(P)\ge C_n^{-1}(P^n)^{1/n}$, where $C_n$ depends only
on $n$. It suffices to check the fibre condition for quotients
of $G$-invariant covering families.
\end{corollary}
\begin{proof}
On a curve both invariants equal $\deg P$. Otherwise
Lemma~\ref{lem:hr-low-orders} proves the first inequality.
Indeed the fibration there is the quotient by its family of
fibre closures. General type of a smooth geometric generic fibre
would imply general type on a dense open subset by spreading out
a birational pluricanonical system. The remaining inequalities
follow from \eqref{eq:gamma-volume}.
\end{proof}

\begin{corollary}[Diagonal quotients]\label{cor:diagonal-quotient-seshadri}
Let $\pi:Y\to V$ be a finite Galois cover of normal projective
varieties of dimension $n$, with group $G$, and let $L$ be an ample $\Q$-divisor on $V$.
For $t\ge2$, let $\theta:Y^t/G_{\mathrm{diag}}\to V^t$ be the induced
map and let $P_t=\theta^*\sum_{i=1}^t\mathrm{pr}_i^*L$. Then at a very
general point we have
$$
 \epsilon(P_t)\le\epsilon(\pi^*L)\le(\deg\pi\, L^n)^{1/n}.
$$
In particular, for
canonical index covers of canonical varieties $V$ of dimension $n$ with $K_V\sim_\Q0$
and $L^n\le2$, the upper bound depends only on $n$, uniformly in $t$.
\end{corollary}
\begin{proof}
Lift a very general point to $(y_1,\ldots,y_t)$ and fix the last
$t-1$ coordinates. The slice $Y\times\{(y_2,\ldots,y_t)\}$ is
disjoint from its nontrivial translates, since $y_2$ has trivial
stabilizer. The quotient maps the slice isomorphically to its image and
$P_t$ restricts to $\pi^*L$. Curves in the slice yield the first
inequality. The second is the volume bound for a Seshadri constant.
For an index cover, Corollary~\ref{prop:hi-rank-to-index} bounds $\deg\pi$.
\end{proof}
For canonical covers, \cite[Proposition~7.1]{OAFourfold} and
\cite[Proposition~7.1]{OAIitaka} give an explicit quadratic bound in
$t$ in terms of an order bound for $L$ on $V$.

\raggedbottom
\makeatletter
\begingroup
\let\@tocwrite\@gobbletwo
\makeatother
\section*{Acknowledgments}
The papers by OpenAI on uniform Iitaka fibrations and semi-log-canonical
indices inspired this work \cite{OAIitaka,OALogIitaka,OAIndex}.
The first named author is supported by Overseas High-Level Young Talent
Recruitment Programs and is partially supported by the Chongqing Natural
Science Foundation Innovation and Development Joint Fund
(Grant No.\ CSTB2023NSCQ-LZX0031).
The second named author is partially supported by the National Key Research
and Development Program of China (Grant No.\ 2024YFA1013201),
the Natural Science Foundation of Chongqing (Grant No.\ CSTB2024NSCQ-LZX0040),
and the Special Project of Chongqing Municipal Science and Technology Bureau
(Grant No.\ 2025CCZ015).

\endgroup
\end{document}